\documentclass[]{article}
\usepackage{amsmath}
\usepackage{amsfonts}
\usepackage{amssymb}
\usepackage{amsthm}
\usepackage{enumerate}
\usepackage{mathtools}
\usepackage{footnote}

\usepackage{xcolor}
\usepackage{booktabs}
\usepackage{makecell}

\usepackage{hyperref}

\usepackage{geometry}
\newcommand{\cA}{\mathcal{A}}
\newcommand{\cB}{\mathcal{B}}
\newcommand{\cs}{\text{star}}
\newcommand{\cH}{\mathcal{H}}

\newcommand{\lk}{\text{lk}}

\newcommand{\tagarray}{%
	\refstepcounter{equation}%
	(\theequation)%
}

\newcommand{\refT}[1]{Theorem~\ref{#1}}
\newcommand{\refC}[1]{Corollary~\ref{#1}}
\newcommand{\refL}[1]{Lemma~\ref{#1}}
\newcommand{\refR}[1]{Remark~\ref{#1}}
\newcommand{\refS}[1]{Section~\ref{#1}}

\newcommand{\refCl}[1]{Claim~\ref{#1}}
\newcommand{\refProp}[1]{Proposition~\ref{#1}}
\newcommand{\refCon}[1]{Conjecture~\ref{#1}}

\newcommand{\refAss}[1]{Assertion~\ref{#1}}

\newtheorem{theorem}{Theorem}
\newtheorem{lemma}[theorem]{Lemma}
\newtheorem{remark}[theorem]{Remark}
\newtheorem{corollary}[theorem]{Corollary}

\newtheorem{conjecture}{Conjecture}[section]

\newtheorem{proposition}{Proposition}[subsection]
\newtheorem{claim}{Claim}[proposition]
\newtheorem{example}[conjecture]{Example}

\newtheorem{assertion}{Assertion}[theorem]

\let\OLDthebibliography\thebibliography
\renewcommand\thebibliography[1]{
	\OLDthebibliography{#1}
	\setlength{\parskip}{0pt}
	\setlength{\itemsep}{0pt plus 0.3ex}
}

\title{Looms of uniformity four}
\author{He Guo%
	\thanks{Academy of Mathematics and Systems Science, Chinese Academy of Sciences, Beijing 100190, China.  E-mail: {\tt he.guo@amss.ac.cn}. Research supported by the Startup Fund of the Chinese Academy of Sciences.
	}
}
\date{December, 2026}

\begin{document}
	\maketitle
	\begin{abstract}
		Aharoni et al. initiated the study of looms. A loom is a pair of hypergraphs~$(\mathcal{A},\mathcal{B})$
		such that each is the family of all minimum covers of the
		other and the two are orthogonal, i.e.,~$|A\cap B|=1$ for
		every~$A\in\mathcal{A}$ and every~$B\in\mathcal{B}$.
		Aharoni conjectured that if both hypergraphs in a loom have uniformity~$r$, then
		each has fractional matching number~$r$.
		The author, together with Aharoni, Berger, Briggs, and Zerbib, proved the conjecture when~$r=3$ by showing that the matching number of each hypergraph is~$3$.

		In this note, we prove a stronger form of the conjecture
		for~$r=4$. We show that every $(4,4)$-loom has exactly~$16$ vertices
		and that both components admit perfect half-integral fractional
		matchings. Furthermore, we determine all possible pairs of
		matching numbers of the two components. Up to interchanging
		the components, these are~$(4,4)$ and~$(2,4)$. In the latter
		case, the component with matching number~$2$ contains eight
		edges covering each vertex exactly twice, and the maximum
		size of the union of four edges of that component is~$14$.
		
		One motivation for studying looms is that they arise naturally in the context of a conjecture of Gy\'arf\'as  and Lehel on the covering number of cross-intersecting hypergraphs. If the loom conjecture is true for some uniformity~$r$, then the Gy\'arf\'as--Lehel conjecture is true for the same uniformity.

	\end{abstract}

	\section{Introduction}

	A \emph{hypergraph}~$\cH$ is a finite collection of non-empty finite sets. Let $$V(\cH):=\cup_{F\in \cH}F,$$
	which is called the \emph{vertex set} of~$\cH$. If~$F\in\cH$, we call~$F$ an~\emph{$\cH$-edge} or an \emph{edge} if the hypergraph is clear in the context. Given~$U\subseteq V(\cH)$, let $$\cH[U]:=\{F\in\cH\mid F\subseteq U\},$$
	which is called the \emph{induced subhypergraph of~$\cH$ on~$U$.}
	Given a vertex~$v\in V(\cH)$, let
	\[  \cs_\cH(v):=\{ F\in\cH\mid v\in F \} \]
	be the collection of all the~$\cH$-edges containing~$v$. Let~$\deg_\cH(v):=|\cs_\cH(v)|$ be the degree of the vertex~$v$ in~$\cH$.
	
	For a hypergraph~$\cH$,
	a \emph{cover} of~$\cH$ is a subset~$C$ of~$V(\cH)$ such that for every~$F\in\cH$,~$F\cap C\neq\emptyset$. The \emph{covering number}~$\tau(\cH)$ of~$\cH$ is defined as the minimum size of a cover of~$\cH$. 
	For an integer~$k$, let
	\begin{equation}\label{eq:def:CkcH}
		C_k(\cH):=\{ S\subseteq V(\cH)\mid  \text{$S$ is a cover of~$\cH$ and }|S|=k   \}.
	\end{equation}  
	A \emph{matching} in~$\cH$ is a collection of~$\cH$-edges that are mutually disjoint. A \emph{perfect matching} in~$\cH$ is a matching of~$\cH$ such that every vertex of~$\cH$ is in exactly one edge of the matching. The \emph{matching number}~$\nu(\cH)$ of~$\cH$ is defined as the maximum size of a matching in~$\cH$. 
	
	There are fractional versions of matchings and covers.
	For a function~$f: S\rightarrow\mathbb{R}$, we write
	\[ f[S]:=\sum_{s\in S}f(s). \]
	For a hypergraph~$\cH$, a \emph{fractional matching} in~$\cH$ is a function $f:\cH\rightarrow\mathbb{R}_{\ge 0}$ such that for every vertex~$v\in V(\cH)$,
	\[ \sum_{F\in\cH:v\in F}f(F)\le 1. \]
	A fractional matching~$f$ is \emph{perfect} if~$\sum_{F\in\cH:v\in F}f(F)=1$ for every~$v\in V(\cH)$. A fractional matching~$f$ is \emph{half-integral} if~$f(F)\in \{0,\frac{1}{2},1\}$ for every~$F\in \cH$.
	The \emph{fractional matching number $\nu^*(\cH)$} of~$\cH$ is the maximum~$f[\cH]$ over all the fractional matchings~$f$ in~$\cH$.

	A \emph{fractional cover} of~$\cH$ is a function $g:V(\cH)\rightarrow\mathbb{R}_{\ge 0}$ such that for every~$F\in\cH$,
	\[ \sum_{v\in F}g(v)\ge 1. \]
	The \emph{fractional covering number~$\tau^*(\cH)$} of~$\cH$ is the minimum~$g[V(\cH)]$ over all the fractional covers~$g$ of~$\cH$. Note that
	\[ \nu(\cH)\le \nu^*(\cH)=\tau^*(\cH)\le \tau(\cH),  \]
	where the equality is by the duality theorem in linear programming.

	A hypergraph~$\cH$ is called \emph{$r$-uniform} if each~$\cH$-edge has size~$r$. 
	
	A \emph{graph}~$G$ has a vertex set~$V(G)$ and an edge set~$E(G)\subseteq \binom{V(G)}{2}$ (see~\eqref{eq:binomMk} for the definition of this notion). Therefore~$G$ can be viewed as a 2-uniform hypergraph with some \emph{isolated} vertices that are not incident to any edge. A \emph{multigraph}~$G$ allows multiple edges between two distinct vertices. We often identify~$G$ with its edge set~$E(G)$ for brevity. 
	The definitions of covers and matchings for a (multi)graph are the same as for a hypergraph,
	and note that those additional isolated vertices (and multiple edges) do not affect the covering and matching numbers.

	Two hypergraphs~$\cA$ and~$\cB$ are \emph{cross-intersecting}, a notion introduced by Bollob\'as, if for every~$A\in\cA$ and~$B\in\cB$,
	\[ A\cap B\neq\emptyset. \]
	Cross-intersecting hypergraphs~$\cA$ and~$\cB$ are \emph{orthogonal}, denoted by~$\cA\perp \cB$, if for every~$A\in\cA$ and~$B\in\cB$, $|A\cap B|=1$, which we denote by~$A\perp B$.

	In~\cite{looms} the following concept is introduced by Aharoni et al. A pair of hypergraphs~$(\cA,\cB)$ is called an \emph{$(r,s)$-loom} if
	\begin{enumerate}[(a)]
		\item $\cA$ is $r$-uniform and~$\cB$ is~$s$-uniform,
		\item\label{eq:tauA=stauB=r} $\tau(\cA)=s$ and $C_s(\cA)=\cB$, and $\tau(\cB)=r$ and $C_r(\cB)=\cA$,
		\item $\cA$ and~$\cB$ are orthogonal.
	\end{enumerate}
	In this note, we focus on the $r=s$ case.
	Aharoni made the following conjecture about the fractional matching numbers of a loom.
	\begin{conjecture}[Conjecture 4.1 of~\cite{looms}]\label{conj:loom}
		If~$(\cA,\cB)$ is an $(r,r)$-loom, then $\nu^*(\cA)=r$ or $\nu^*(\cB)=r$.
	\end{conjecture}
	\begin{remark}
		The original Conjecture 4.1 of~\cite{looms} asserts that~$\tau^*(\cA\cup \cB)=r$, which is equivalent to the current form by Corollary 2.5 and Theorem 2.6 of~\cite{looms}.
	\end{remark}
	A strengthening of~\refCon{conj:loom} is the following.
	\begin{conjecture}[Conjecture 4.2 of~\cite{looms}]\label{conj:loom2}
		If~$(\cA,\cB)$ is an $(r,r)$-loom, then $\nu^*(\cA)=\nu^*(\cB)=r$.
	\end{conjecture}
	
	When~$r=3$, a stronger conclusion that~$\nu(\cA)=\nu(\cB)=3$ is proved in~\cite{looms}. In~\cite[Section 5 and Theorem~8.3]{looms}, the structures of $(3,3)$-looms are characterized. In this note, we prove the~$r=4$ case of Conjectures~\ref{conj:loom}--\ref{conj:loom2} by showing that $\max(\nu(\cA),\nu(\cB))=4$ and~$\nu^*(\cA)=\nu^*(\cB)=4$. 
	\begin{theorem}\label{thm:main4}
		If~$(\cA,\cB)$ is a $(4,4)$-loom, then $\max\Big(\nu(\cA),\;\nu(\cB)\Big)=4$ and~$\nu^*(\cA)=\nu^*(\cB)=4$.
	\end{theorem}
	In proving the theorem, we also obtain the following structural
	result for $(4,4)$-looms. In particular, both components admit
	perfect half-integral fractional matchings, and at least one
	admits a perfect matching.
	\begin{theorem}\label{thm:structures44}
		For a $(4,4)$-loom~$(\cA,\cB)$, $V=V(\cA)=V(\cB)$ is of order 16 and exactly one of the following occurs:
		\begin{enumerate}[(a)]
			\item \label{eq:caseaaa} $\nu(\cA)=\nu(\cB)=4$;
			\item\label{eq:casebbb} $\nu(\cA)=2$, $\nu^*(\cA)=\nu(\cB)=4$, the maximum number of vertices in the union of four~$\cA$-edges is 14, and there exist eight $\cA$-edges  covering each vertex of~$V$ exactly twice;
			\item \label{eq:caseccc} $\nu(\cA)=\nu^*(\cB)=4$, $\nu(\cB)=2$, the maximum number of vertices in the union of four~$\cB$-edges is 14, and there exist eight $\cB$-edges  covering each vertex of~$V$ exactly twice.
		\end{enumerate}
	\end{theorem}
	For a $(4,4)$-loom, it is false to expect~$\nu(\cA)=\nu(\cB)=4$.
	For general~$r$, it is false to strengthen the conclusion of~\refCon{conj:loom} (or~\refCon{conj:loom2}) from fractional matching numbers to matching numbers. (\cite[Example 6.7]{looms} already gives an example that neither component has a perfect matching, when the uniformities of the two parts are different.) 
	Here we give an example of a~$(4,4)$-loom~$(\cA,\cB)$ with $\nu(\cA)=2$ and~$\nu(\cB)=4$, and an example of an~$(8,8)$-loom~$(\mathcal{E},\mathcal{F})$ with~$\nu(\mathcal{E})=\nu(\mathcal{F})=6<8$.
	\begin{example}
		Consider two copies of~$K_4$ on disjoint vertex sets~$\{1,2,3,4\}$ and~$\{1',2',3',4'\}$. Let~$G$ be the union of these two copies of~$K_4$ together with edges~$\{11',22',33',44'\}$. Let~$\cA=\{\cs_G(v)\mid v\in V(G)\}$ and~$\cB=\{ \text{perfect matchings in~$G$} \}$. Then one can check that~$(\cA,\cB)$ is a $(4,4)$-loom with~$\nu(\cA)=2$ and~$\nu(\cB)=4$. 
		Let~$\mathcal{C}=\{C_1,\dots, C_4 \}$ be the collection of four disjoint~$8$-sets and let~$\mathcal{D}=\{v_1\dots v_4\mid v_i\in C_i \text{ for each $i\in [4]$}\}$. Assume that the vertex sets of~$\mathcal{C}$ and~$\mathcal{D}$ are disjoint from those of~$\cA$ and~$\cB$. Then one can check that~$(\mathcal{C},\mathcal{D})$ is an~$(8,4)$-loom.

		For two hypergraphs~$\cH_1,\cH_2$ on disjoint vertex sets, let
		\[  \cH_1*\cH_2:=\{H_1\cup H_2\mid H_1\in\cH_1,H_2\in\cH_2  \}. \]
		For two looms~$\mathbb{L}_1=(\cA_1,\cB_1)$ and~$\mathbb{L}_2=(\cA_2,\cB_2)$ on disjoint vertex sets, let
		\[  \mathbb{L}_1\boxtimes_1 \mathbb{L}_2=(\cA_1*\cA_2, \cB_1\cup\cB_2),   \]
		where~$\boxtimes_1$ applies~$*$ to the first components. Similarly for~$\boxtimes_2$. \cite[Lemma 5.1]{looms} proves that if~$\mathbb{L}_1$ is an $(a,b)$-loom and~$\mathbb{L}_2$ is a~$(c,b)$-loom, then~$\mathbb{L}_1\boxtimes_1\mathbb{L}_2$ is an~$(a+c,b)$-loom.
		
		Let~$(\cA',\cB')$ be another copy of~$(\cA,\cB)$ on disjoint vertex sets from~$(\cA,\cB)$ and~$(\mathcal{C},\mathcal{D})$. Then by the above result,~$(\mathcal{E},\mathcal{F})=   \Big((\cA,\cB)\boxtimes_1(\cB',\cA')\Big)\boxtimes_2 (\mathcal{C},\mathcal{D})    $ for~$\mathcal{E}=(\cA*\cB')\cup\mathcal{C}$ and~$\mathcal{F}=(\cB\cup\cA')*\mathcal{D}$ is an $(8,8)$-loom. One can check that~$\nu(\mathcal{E})=\nu(\mathcal{F})=6<8$.
	\end{example}

	One motivation for introducing looms is that they appear naturally in the context of a conjecture of Gy\'arf\'as and Lehel on the covering number of cross-intersecting hypergraphs. To state the conjecture, we need the following definition.

	A hypergraph~$\cH$ is called \emph{$r$-partite} if there exists a partition~$V(\cH)=V_1\sqcup\cdots\sqcup V_r$ such that for every~$F\in\cH$ and~$i\in [r]$ (in this note, for a positive integer~$n$, we denote $\{1,\dots, n\}$ by~$[n]$),
	\[  |F\cap V_i|\le 1. \]

	For a hypergraph~$\cH$, because a cover needs to have at least one vertex in each edge of a matching, it follows that
	\begin{equation}\label{eq:nuHletauH}
		\nu(\cH)\le \tau(\cH). 
	\end{equation}
	Because the union of the edges in a maximal matching is a cover, for an $r$-uniform hypergraph~$\cH$,
	\[  \tau(\cH)\le r\nu(\cH). \]
	A famous conjecture of Ryser is a sharpening when the~$r$-uniform~$\cH$ is $r$-partite.
	\begin{conjecture}[\cite{Henderson}]
		For $r\ge 2$ and an~$r$-uniform $r$-partite hypergraph~$\cH$, $\tau(\cH)\le (r-1)\nu(\cH)$.
	\end{conjecture}
	The~$r=2$ case is K\"onig's theorem (see~\refT{thm:Konig} below). The~$r=3$ case was proved by Aharoni in~\cite{Aharoni} via a topological method. When $\nu(\cH) = 1$, Gy\'arf\'as proved the case $r = 4$, and Tuza~\cite{Tuza} proved the case $r = 5$.
	The conjecture was open for $r\ge 4$ until recently, when OpenAI~\cite{OAI:Balanced-Counterexamples-to-Rysers-Conjecture-at-Prime-Orders-September-27-2026} announced counterexamples showing that for every sufficiently large prime~$q$, there is an intersecting $(q + 1)$-partite, $(q + 1)$-uniform hypergraph with $\nu = 1$ and $\tau = q + 1 > q$.\footnote{The author has not independently verified the proof of this result.}

	Note that for $r$-uniform non-empty cross-intersecting~$\cA$ and~$\cB$, the union of one~$\cA$-edge and one~$\cB$-edge forms a cover of~$\cA\cup \cB$ and these two edges intersect, therefore
	\[ \tau(\cA\cup \cB)\le 2r-1. \]
	Professedly motivated by Ryser's conjecture, Gy\'arf\'as and Lehel proposed the following conjecture when cross-intersecting $r$-uniform $r$-partite~$\cA,\cB$ share the same partition.
	\begin{conjecture}[\cite{Gyarfas,Lehel,chen2012around}]\label{conj:GL}
		For $r\ge 2$,  given two non-empty $r$-uniform hypergraphs~$\cA$ and $\cB$, if~$\cA$ and $\cB$ are both $r$-partite and share the same partition, i.e., there exist disjoint sets $V_1,\dots, V_r$ such that $V(\cA\cup \cB)=\cup_{1\le i\le r}V_i$ and for every~$A\in \cA$,~$B\in\cB$, and~$i\in [r]$, $$\max\Big( |A\cap V_i|,\;\; |B\cap V_i| \Big)\le 1.$$
		In addition if~$\cA,\cB$ are cross-intersecting, 
		then
		\[ \tau(\cA\cup\cB)\le 2r-2. \]
	\end{conjecture}
	\cite[Theorem 1]{chen2012around} proved this conjecture for $2\le r\le 5$ (See Section 2 and Conjecture 5 of~\cite{chen2012around}). 
	The following example shows that the proposed bound is sharp.
	\begin{example}
		Take the ground set to be the $r \times (2r-2)$ grid.  Let
		$\cA$ be the set of the first $r-1$ columns, and let~$\cB$ be the set of $r$-tuples meeting all edges of~$\cA$ and all rows of the grid. Then~$\cA$ and~$\cB$ are cross-intersecting and share the same partition where each row is a part. $\tau(\cA\cup\cB)\le 2r-2$ by taking a row as a cover and the equality holds: 
		suppose that~$T$ covers $\cA\cup\cB$ and $|T|\le 2r-3$. Since~$T$ covers~$\cA$,~$T$ contains at least one vertex in each of the first~$r-1$ columns.
		If we could choose~$r-1$ vertices outside~$T$, one in each of the first~$r-1$ columns and all in different rows, then we could add a vertex outside~$T$ from the remaining row. Such a vertex exists because the row has $2r-2>|T|$ vertices. These~$r$ vertices would form a~$\cB$-edge not covered by~$T$, a contradiction.
		Therefore, by Hall’s theorem, there are~$k$ of the first~$r-1$ columns, for some $1\le k\le r-1$, whose vertices outside~$T$ lie in at most~$k-1$ rows. In each of the other at least~$r-k+1$ rows, all~$k$ vertices in these columns belong to~$T$. Moreover,~$T$ contains at least one vertex in each of the other~$r-1-k$ columns. Hence
		\[
		|T|\ge k(r-k+1)+(r-1-k)=2r-2+(k-1)(r-k-1)\ge 2r-2,
		\]
		a contradiction to $|T|\le 2r-3$.
	\end{example}
	For more discussion on~\refCon{conj:GL}, we refer readers to~\cite{looms}.

	One motivation for studying~\refCon{conj:loom} about looms is that if it is true, then the Gy\'arf\'as--Lehel~\refCon{conj:GL} is true. Before showing this implication in~\refC{cor:loomsimpGL}, we need the following observations.

	\begin{lemma}[Lemma 1.7 in \cite{looms}]\label{lemma:V=VA=VB}
		For an~$(r,r)$-loom,~$V(\cA)=V(\cB)$.
	\end{lemma}
	\begin{proof}
		If, say, there exists~$x\in V(\cA)\setminus V(\cB)$, then there exists~$A\in\cs_\cA(x)$ such that~$(A\setminus\{x\})\cap V(\cB)$ still covers~$\cB$, a contradiction to~$\tau(\cB)=r$.    
	\end{proof}

	\begin{lemma}\label{lemma:fmriffpfm}
		In an $(r, r)$-loom~$(\cA,\cB)$,~$\cA$ has a perfect fractional matching
		if and only if $\nu^*(\cA)=r$.
	\end{lemma}
	\begin{proof}
		For any~$B\in\cB$ and fractional matching~$f$ of~$\cA$,
		\[  f[\cA]=\sum_{v\in B}\sum_{A\in\cA: v\in A}f(A). \]
		The RHS is~$r$ if and only if for each~$v\in B$,~$\sum_{A\in\cA:v\in A}f(A)=1$. Since~$V(\cB)=V$ by~\refL{lemma:V=VA=VB}, the result follows. 
	\end{proof}

	\begin{lemma}\label{lemma:V=r^2}
		If~\refCon{conj:loom} is true for an~$(r,r)$-loom~$(\cA,\cB)$, then~$|V|=r^2$.
	\end{lemma}
	\begin{proof}
		Without loss of generality, suppose~$\nu^*(\cA)=r$. Let~$f$ be a fractional matching of~$\cA$ of size~$r$. By~\refL{lemma:fmriffpfm},~$f$ is a perfect fractional matching. Therefore
		\[ |V|=\sum_{v\in V}1=\sum_{v\in V}\sum_{A\in\cA:v\in A}f(A)=\sum_{A\in\cA}\sum_{v\in V:v\in A}f(A)=\sum_{A\in\cA}rf(A)=r^2,   \]
		which completes the proof.
	\end{proof}

	\begin{corollary}\label{cor:loomsimpGL}
		If~\refCon{conj:loom} is true for a given~$r\ge 2$, then~\refCon{conj:GL} is true for that~$r$.
	\end{corollary}
	\begin{proof}
		Suppose $\cA_0,\cB_0$ are nonempty, cross-intersecting, $r$-uniform $r$-partite hypergraphs sharing the same partition
		\begin{equation}\label{eq:Vpart}
			V(\cA_0\cup \cB_0)=V_1\sqcup\cdots\sqcup V_r
		\end{equation}
		so every edge of either hypergraph contains exactly one vertex from each \(V_i\),
		but
		\begin{equation}\label{eq:2r-2}
			\tau(\cA_0\cup\cB_0)>2r-2.
		\end{equation}
		First, this counterexample must be orthogonal, i.e.,
		for every~$A\in\cA_0,\ B\in\cB_0$,
		\[|A\cap B|=1.\]
		Indeed, cross-intersection gives $|A\cap B|\ge 1$. If $|A\cap B|\ge 2$, then since~$A\cap B_0\neq\emptyset$ for every~$B_0\in\cB_0$ and~$B\cap A_0\neq\emptyset$ for every~$A_0\in\cA_0$, 
		$A\cup B$ covers $\cA_0\cup\cB_0$. While~$|A\cup B|=2r-|A\cap B|\le 2r-2$, a contradiction to~\eqref{eq:2r-2}.
		
		Second,
		\begin{equation}\label{eq:tauAtauB=r}
			\tau(\cA_0)=\tau(\cB_0)=r. 
		\end{equation}
		Because~$\cA_0,\cB_0$ are cross-intersecting, every edge of each hypergraph intersects with every edge of the other hypergraph. Thus~$\tau(\cA_0),\tau(\cB_0)\le r$.
		Without loss of generality, suppose $\tau(\cA_0)< r$. Let~$C$ be a cover of $\mathcal A_0$ of size at most~$r-1$. Take an arbitrary~$A\in\cA_0$. Since~$C$ covers~$\cA_0$, then~$|C\cap A|\ge 1$ and the size of~$C\cup A$ is $|C|+|A|-|C\cap A|$, which is at most~$r-1+r-1=2r-2$. Because of being cross-intersecting,~$A\cap V(\cB_0)\subseteq A\cup C$ covers~$\cB_0$. So~$C\cup A$ is a cover of~$\cA_0\cup\cB_0$ of size at most~$2r-2$, a contradiction to~\eqref{eq:2r-2}. 
		
		The equality~\eqref{eq:tauAtauB=r} also implies that~$V(\cA_0)=V(\cB_0)$ so
		\[ V(\cA_0)=V(\cB_0)=V(\cA_0\cup \cB_0)=:V. \]
		Suppose, for a contradiction, there exists~$v\in V(\cA_0)\setminus V(\cB_0)$, then there exists an~$\cA_0$-edge~$A$ containing~$v$. By cross-intersecting and the fact that~$v$ is not in any~$\cB_0$-edge, then~$(A\setminus\{v\})\cap V(\cB_0)$ is a cover of~$\cB_0$ of size at most~$r-1$, a contradiction to~\eqref{eq:tauAtauB=r}. Similarly~$V(\cB_0)\setminus V(\cA_0)=\emptyset$.

		Recall~\eqref{eq:def:CkcH} that for a hypergraph~$\cH$ with~$V(\cH)=V$,
		$$C_r(\cH)=\{S\subseteq V:|S|=r,S\cap F\neq\emptyset \text{ for every $F\in\cH$}\}.$$
		Define
		\[
		\cA=C_r(\cB_0).
		\]
		Then by cross-intersecting and~$V(\cA_0)=V(\cB_0)=V$, we have~$\cA_0\subseteq \cA$. It follows that
		\[ V=V(\cA_0)\subseteq V(\cA) \subseteq V(\cB_0)=V, \]
		therefore~$V(\cA)=V$.
		Define
		\[ \cB=C_r(\cA). \]
		Since~$\cA=C_r(\cB_0)$, every edge of~$\cA$ meets every edge of~$\cB_0$, and vice versa, then
		\[  \cB_0\subseteq C_r(\cA)=\cB,  \]
		which again implies that
		\[ V=V(\cB_0)\subseteq V(\cB)\subseteq V(\cA)=V, \]
		thus~$V(\cB)=V$.

		Then
		\[ \cA=C_r(\cB): \]
		recalling that~$\cB=C_r(\cA)$, then $\cA\subseteq C_r(\cB)= C_r(C_r(\cA))$ is because that every edge of~$C_r(\cA)$ meets every edge of~$\cA$ and vice versa, and because that~$\cA$ is $r$-uniform and~$V(\cA)=V(\cB)=V(C_r(\cA))=V$. For the reverse inclusion, we already have~$\cB_0\subseteq \cB$ and~$V(\cB_0)=V(\cB)=V$, then every cover of~$\cB$ (of size~$r$) is a cover of~$\cB_0$ (of size~$r$), therefore $C_r(\cB)\subseteq C_r(\cB_0)=\cA$.
		
		In summary, we have
		\[
		\cA=C_r(\cB)\quad\text{and}\quad
		\cB=C_r(\cA).
		\]
		Because~$\cA\cup\cB\supseteq \cA_0\cup \cB_0$ and they have the same vertex set~$V$,
		\[
		\tau(\cA\cup\cB)
		\ge
		\tau(\cA_0\cup\cB_0)
		>2r-2. 
		\]
		The same arguments as above show that
		\[
		\cA\perp\cB
		\qquad\text{and}\qquad
		\tau(\cA)=\tau(\cB)=r.
		\]
		Consequently, $(\cA,\cB)$ is an~$(r,r)$-loom. Then~\refL{lemma:V=r^2} shows that~$|V|=r^2$. By~\eqref{eq:Vpart}, there exists a part~$V_i$ of size at most~$r$, but that~$V_i$ is a cover of~$\cA_0\cup\cB_0$, a contradiction to~\eqref{eq:2r-2}.
	\end{proof}

	As a corollary of~\refT{thm:main4}, it gives an alternative proof of~\refCon{conj:GL} when $r=4$.
	\begin{corollary}
		\refCon{conj:GL} is true for $r=4$.
	\end{corollary}

	The aim of the following part is to prove~\refT{thm:main4}. In~\refS{sec:pre} we introduce some notions and preliminary results. In \refS{sec:proofofmain4}, we complete the proof of Theorem~\ref{thm:main4}, and the proof of~\refT{thm:structures44} follows immediately at the end of the paper. 
	
	The high-level idea of proving~\refT{thm:main4} is that we distinguish between~$\nu(\cA)$ and~$\nu(\cB)$: if one of them is 4, then in~\refS{subsec:nu=4}, we prove that~$|V|=16$ and settle the case~$\nu(\cA)=\nu(\cB)=4$. In~\refS{subsec:nu=3}, we exclude the possibility that one of them is 3 by assuming the contrary, in which case we are supposed to have some graph~$G$, but then all the possible numbers of the edges of~$G$ cannot occur (see~\refProp{prop:noG}), a contradiction.
	In~\refS{subsec:nu=2}, we deal with the remaining case that~$\nu(\cA)=2$ or~$\nu(\cB)=2$ and prove the theorem by distinguishing the maximum number of vertices covered by four~$\mathcal{C}$-edges for some~$\mathcal{C}\in\{\cA,\cB\}$. We settle the case~$\nu(\cA)=2$ and~$\nu(\cB)=4$ and the case~$\nu(\cA)=4$ and~$\nu(\cB)=2$, and we rule out all the other possibilities that are not listed in~\refT{thm:structures44} (see~\refProp{prop:threedisjointBedges} and Propositions~\ref{prop:32case1}--\ref{prop:222case3}).

	The proof ideas stem in part from Section 8 of~\cite{looms}, which treats the case of uniformity three. Because the uniformity is higher here, the arguments are more involved.
	
	By convention throughout this note, lemmas, theorems, and corollaries hold globally. To avoid clutter, a proposition holds only under the standing assumptions of its enclosing subsection (for example, \refProp{prop:Dside} holds only under the assumptions of~\refS{subsec:nu=3} that precede it), a claim holds only under the assumptions of the proposition immediately preceding it (for example,~\refCl{claim:nule1} holds only under the assumptions of~\refProp{prop:noG}), and an assertion holds only under the assumptions of the lemma immediately preceding it (for example,~\refAss{ass:propertyofthegraphG} holds only under the assumptions of \refL{lemma:nuA2nuB4thenGammaA14} that precede it).
	
	\section{Preliminaries}\label{sec:pre}

	\begin{lemma}[Lemma 1.9 in \cite{looms}]\label{lemma:star}
		For an~$(r,r)$-loom~$(\cA,\cB)$ and $x,y\in V$, if $\cs_\cA(x)\subseteq \cs_\cA(y)$, then $\cs_\cA(x)=\cs_\cA(y)$; if $\cs_\cB(x)\subseteq \cs_\cB(y)$, then $\cs_\cB(x)=\cs_\cB(y)$.
	\end{lemma}
	\begin{proof}
		Suppose~$\cs_\cA(x)\subsetneqq \cs_\cA(y)$, then by~\refL{lemma:V=VA=VB}, there exist~$\cA$-edges~$A_x$ and~$A_y$ such that~$\{x,y\}\subseteq A_x$, $y\in A_y$ and~$x\not\in A_y$. By~\refL{lemma:V=VA=VB}, there exists~$B_x\in\cs_\cB(x)$. By orthogonality,~$\{x\}=B_x\cap A_x$ and then~$y\not\in B_x$. Therefore there exists~$z\in B_x\cap A_y$ for some~$z\neq y$. Note that~$(B_x\setminus\{x\})\cup\{y\}$ is still an $r$-cover of~$\cA$, which is thus a $\cB$-edge. But~$y$ and~$z$ are both in the intersection of this~$\cB$-edge with~$A_y$, a contradiction to the orthogonality. The proof of the second part is similar.
	\end{proof}
	
	\begin{corollary}\label{cor:xysub}
		Given an $(r,r)$-loom $(\cA,\cB)$, for any $x\in V$ and~$A\in\cs_\cA(x)$, if there exists~$y\in V$ satisfying that~$\cs_\cB(x)\subseteq \cs_\cB(y)$ or $\cs_\cB(y)\subseteq \cs_\cB(x)$, then~$(A\setminus\{x\})\cup \{y\}\in\cA$; for any $x\in V$ and~$B\in\cs_\cB(x)$, if there exists~$y\in V$ satisfying that~$\cs_\cA(x)\subseteq \cs_\cA(y)$ or $\cs_\cA(y)\subseteq \cs_\cA(x)$, then~$(B\setminus\{x\})\cup \{y\}\in\cB$.
	\end{corollary}
	\begin{proof}
		If~$x=y$, the conclusion holds. If~$x\neq y$, by~\refL{lemma:star}, $\cs_\cB(x)=\cs_\cB(y)$. Because~$A$ is a minimum cover of~$\cB$ and~$x\in A$, then~$y\not\in A$, otherwise~$A\setminus\{y\}$ is still a cover of~$\cB$. Then because~$A$ is a cover of~$\cB$ of size~$r$, $(A\setminus\{x\})\cup \{y\}$ is also a cover of~$\cB$ of size~$r$, which is then in~$C_r(\cB)=\cA$. Symmetrically, the proof of the second part is similar.
	\end{proof}
	
	\begin{lemma}[Lemma 1.8 in \cite{looms}]\label{lemma:nu>1}
		Given an~$(r,r)$-loom~$(\cA,\cB)$ with~$r>1$, we have~$\nu(\cA)>1$ and~$\nu(\cB)>1$.
	\end{lemma}
	\begin{proof}    
		Suppose~$A\in\cA$ satisfies that every other~$\cA$-edge intersects with it. Then~$A\in C_r(\cA)=\cB$. But $A=A\cap A$ has size~$r>1$, a contradiction to the orthogonality.
	\end{proof}
	
	\begin{theorem}[K\"onig, see, e.g., Theorem 2.1.1 in \cite{diestel2017graph}]\label{thm:Konig}
		For a bipartite graph~$G$,~$\tau(G)=\nu(G)$.
	\end{theorem}

	Given a set~$M$, for elements~$d_1,\dots,d_i\in M$ and subsets~$M_1,\dots, M_j\subseteq M$, we write $d_1\dots d_iM_1\dots M_j$ as the shorthand of~$\{d_1,\dots, d_i\}\cup M_1\cup\cdots\cup M_j$. For an integer~$k$, we write
	\begin{equation}\label{eq:binomMk}
		\binom{M}{k}:=\{K\subseteq M\mid |K|=k\}.
	\end{equation}

	For a hypergraph~$\cH$ and~$S\subseteq V(\cH)$, the \emph{link} of~$S$ in~$\cH$ is $$\lk_\cH(S):=\{T\subseteq V(\cH)\setminus S: S\cup T\in\cH\}.$$ 
	For~$v\in V(\cH)$, we write~$\lk_\cH(v)$ for~$\lk_\cH(\{v\})$.
	For an integer~$s$, the \emph{$s$-shadow} of~$\cH$ is
	$$\partial_s(\cH):=\{S\subseteq V(\cH): |S|=s, S\subseteq F \text{ for some~$F\in\cH$} \}.$$

	\section{Proof of~\refT{thm:main4}}\label{sec:proofofmain4}
	Let~$(\cA,\cB)$ be a $(4,4)$-loom. By~\eqref{eq:nuHletauH},~\eqref{eq:tauA=stauB=r} in the definition of looms, and \refL{lemma:nu>1}, we have
	\begin{equation}\label{eq:possiblenuAnuB}
		1<\nu(\cA)\le \tau(\cA)=4 \quad \text{and}\quad 1<\nu(\cB)\le \tau(\cB)=4.   
	\end{equation}
	When $\nu(\cA)=\nu(\cB)=4$, we prove~\refT{thm:main4} of this case in~\refS{subsec:nu=4}. In~\refS{subsec:nu=3} we exclude the possibility that $\nu(\cA)=3$ or~$\nu(\cB)=3$. When~$\nu(\cA)=2$ or $\nu(\cB)=2$, we prove~\refT{thm:main4} of this case in~\refS{subsec:nu=2}.

	\subsection{\texorpdfstring{If $\nu(\cA)=4$ or $\nu(\cB)=4$}{If nu(A)=4 or nu(B)=4}}\label{subsec:nu=4}
	
	If $\nu(\cA)=4$, then $|V|\ge 4\times 4=16$ and we cannot have a vertex~$v$ out of the union of the four disjoint~$\cA$-edges, otherwise by~\refL{lemma:V=VA=VB}, an edge~$B\in\cs_\cB(v)$ cannot intersect with the four disjoint~$\cA$-edges, a contradiction to the fact that~$B$ covers~$\cA$. 
	Because $4=\nu(\cA)\le \nu^*(\cA)=\tau^*(\cA)\le \tau(\cA)=4$,  we prove the first part of~\refT{thm:main4}.
	By symmetry, similarly, if~$\nu(\cB)=4$, then 
	\begin{equation}\label{eq:|V|=16whennuB=4}
		|V|=16
	\end{equation}
	and~$\nu(\cB)=\nu^*(\cB)=\tau(\cB)=4$.
	Therefore, if~$\nu(\cA)=\nu(\cB)=4$, we have proved~\refT{thm:main4}. If $\min(\nu(\cA),\nu(\cB))<4$, we shall prove the second part of~\refT{thm:main4} in~\refS{subsec:nu=3} and~\refS{subsec:nu=2}.

	\subsection{\texorpdfstring{Neither $\nu(\cA)=3$ nor $\nu(\cB)=3$}{Neither nu(A)=3 nor nu(B)=3}}\label{subsec:nu=3}
	Suppose not and assume that~$\nu(\cA)=3$.
	
	Let $A_1,A_2,A_3\in\cA$ be arbitrary three disjoint edges of~$\cA$. Let 
	\begin{equation}
		D=D(A_1,A_2,A_3):=V\setminus (A_1\cup A_2\cup A_3).
	\end{equation}
	Then
	\begin{equation}\label{eq:def:Dc}
		D^c=V\setminus D=A_1\cup A_2\cup A_3.
	\end{equation}

	\begin{proposition}\label{prop:Dside}
		Every~$\cB$-edge $B$ satisfies~$|B\cap A_i|=|B\cap D|=1$ for each~$i\in [3]$.
	\end{proposition}
	\begin{proof}
		This is because~$\cA$ and~$\cB$ are orthogonal and~$\cB$ is 4-uniform.
	\end{proof}

	\begin{proposition}\label{prop:Dge5}
		$|D|\ge 5$.
	\end{proposition}
	\begin{proof}
		By~\refProp{prop:Dside},~$D$ is a cover of~$\cB$, which has size at least 4 by~$\tau(\cB)=4$. But if~$|D|=4$, since~$C_4(\cB)=\cA$, then~$D\in\cA$, which together with~$A_1,A_2,A_3$ forms a matching of size 4, contradicting the assumption~$\nu(\cA)=3$. Therefore $|D|\ge 5$. 
	\end{proof}

	\begin{proposition}\label{prop:atmost2inD}
		Every~$\cA$-edge~$A$ has at most two vertices in~$D$.
	\end{proposition}
	\begin{proof}
		For any~$\cA$-edge~$A$, which has size 4, we cannot have $A\subseteq D$, otherwise $A,A_1,A_2,A_3$ form a matching of size~$4$, contradictory to the assumption~$\nu(\cA)=3$. Therefore 
		\begin{equation}\label{eq:AcapDle3}
			|A\cap D|\le 3
		\end{equation}
		for all the~$\cA$-edges~$A$.
		Suppose there exists~$A\in\cA$ with $|A\cap D|=3$. Let~$p$ be the vertex in~$A\setminus D$. By~\refProp{prop:Dge5}, there exists~$d\in D\setminus A$.  For every~$B\in\cs_\cB(d)$ (noting that~$\cs_\cB(d)\neq\emptyset$ by~\refL{lemma:V=VA=VB}), by~\refProp{prop:Dside},~$B\cap D=\{d\}$. Since~$B\perp A$, to intersect with~$A=(A\cap D)\cup \{p\}$, we must have~$p\in B$. Therefore
		\[ \cs_\cB(d)\subseteq\cs_\cB(p), \]
		and then~\refC{cor:xysub} implies that
		$(A\setminus\{p\})\cup \{d\} \in\cA $, which has four vertices in~$D$, a contradiction to~\eqref{eq:AcapDle3}. Therefore~$|A\cap D|\le 2$.
	\end{proof}

	\begin{proposition}\label{prop:ABsetstructure}
		Suppose~$A=\{d_1,d_2,p,q\}\in\cA$ with~$d_1,d_2\in D$ and $p,q\in D^c$. Then for every~$d\in D\setminus\{d_1,d_2\}$ and every~$B\in\cs_\cB(d)$,
		\[ |B\cap A|=|B\cap\{p,q\}|=1. \]
		Furthermore,
		\begin{equation}\label{eq:VcscBDpq}
			V(\cs_\cB(d))\cap\{p,q\}=\{p,q\}. 
		\end{equation}
		For every~$A_*\in \cs_\cA(d)$, 
		\[A_*\cap\{p,q\}=\emptyset. \]
	\end{proposition}
	\begin{proof}
		By~\refProp{prop:Dside} and the orthogonality between~$\cA$ and~$\cB$, every edge~$B\in\cs_\cB(d)$ intersects with~$A$ at exactly one vertex of~$\{p,q\}$. Suppose all the edges~$B\in\cs_\cB(d)$ contain the same vertex of them, say~$p$, then
		\[  \cs_\cB(d)\subseteq \cs_\cB(p). \]
		Then by~\refC{cor:xysub},~$(A\setminus\{p\})\cup \{d\}$ is an~$\cA$-edge and has three vertices in~$D$, contradictory to~\refProp{prop:atmost2inD}. Thus there exist~$B_{d,p}\in \cB$ with~$\{d,p\}\subseteq B_{d,p}$ and $B_{d,q}\in\cB$ with~$\{d,q\}\subseteq B_{d,q}$. Then for any~$A_*\in\cs_\cA(d)$, $A_*\cap\{p,q\}=\emptyset$, otherwise either $\{d,p\}$ or~$\{d,q\}$ is contained in~$A_*$, a contradiction to~$A_*\perp B_{d,p}$ and~$A_*\perp B_{d,q}$.
	\end{proof}
	
	We construct a graph~$G$ with vertex set~$D$, and let distinct $d_1,d_2\in D$ be adjacent by an edge if there exists a 2-subset~$P$ of~$D^c$ such that
	\begin{equation}\label{eq:def:G}
		d_1d_2P\in\cA. 
	\end{equation}  
	For later analysis, for each edge~$d_1d_2$ of~$G$, we choose one such 2-subset~$P_{d_1d_2}$ as a representative, i.e.,
	\begin{equation}\label{eq:def:Pd1d2}
		\text{we choose } P_{d_1d_2}\in\lk_\cA(\{d_1,d_2\})\cap\binom{D^c}{2}.
	\end{equation}
	An immediate consequence of~\refProp{prop:ABsetstructure} is the following.
	\begin{proposition}\label{prop:2Asetnonintersect}
		For any two distinct edges~$d_1d_2,d_1'd_2'$ of~$G$, 
		\[ P_{d_1d_2}\cap P_{d_1'd_2'}=\emptyset.  \]
	\end{proposition}
	
	\begin{proposition}\label{prop:BminusdintersectPe}
		For any $d_1d_2\in E(G)$ and $d\in D$, for any~$B\in\cs_\cB(d)$,
		\begin{equation*}
			|(B\setminus\{d\})\cap P_{d_1d_2}| = |B\cap P_{d_1d_2}|=\begin{cases}
				1 & \text{ if $d\not\in \{d_1,d_2\}$,}\\
				0 & \text{ if $d\in\{d_1,d_2\}$.}
			\end{cases}
		\end{equation*}
	\end{proposition}
	\begin{proof}
		The proof is by~\refProp{prop:Dside} and the orthogonality between~$d_1d_2P_{d_1d_2}\in\cA$ and~$B$.
	\end{proof}

	\begin{proposition}\label{prop:crosslinear}
		For isolated vertices~$z_1,\dots,z_k\in D$ of~$G$, for any~$\cA$-edge~$A_{z_i}\in \cs_\cA(z_i)$ with~$i\in [k]$, it holds that 
		\begin{equation}\label{eq:AiminusziinDc}
			(A_{z_i}\setminus\{z_i\})\subseteq D^c
		\end{equation}
		for each~$i\in [k]$ and
		\begin{equation}\label{eq:crosslinear}
			|(A_{z_i}\setminus\{z_i\})\cap (A_{z_j}\setminus\{z_j\})|\le 1
		\end{equation}
		for any distinct~$i,j\in [k]$.
	\end{proposition}
	\begin{proof}
		By~\refProp{prop:atmost2inD},~$|A_{z_i}\cap D|\le 2$ for each~$i\in [k]$, and we cannot have~$|A_{z_i}\cap D|=2$, otherwise~$z_i$ would not be an isolated vertex by the construction of~$G$. Therefore~$A_{z_i}\cap D=\{z_i\}$ and $(A_{z_i}\setminus\{z_i\})\subseteq D^c$ for each~$i\in [k]$. 
		
		For distinct~$z_i$ and~$z_j$, for every~$A_{z_i}\in\cs_\cA(z_i)$ and~$A_{z_j}\in\cs_\cA(z_j)$, we cannot have~$A_{z_i}\setminus \{z_i\}=A_{z_j}\setminus\{z_j\}$. Otherwise, for~$B_{z_i}\in\cs_\cB(z_i)$, since~$z_i\in A_{z_i}\cap B_{z_i}$, then~$(A_{z_i}\setminus \{z_i\})\cap (B_{z_i}\setminus\{z_i\})=\emptyset$, which implies that~$A_{z_j}\cap B_{z_i}=\emptyset$, a contradiction to the orthogonality.    For $C=(A_{z_i}\setminus\{z_i\})\cap (A_{z_j}\setminus\{z_j\})$, we cannot have~$|C|= 2$. Otherwise, write~$A_{z_i}\setminus\{z_i\}=C\cup\{p_i\}$ and~$A_{z_j}\setminus\{z_j\}=C\cup\{p_j\}$. For any~$\cB$-edge~$B\in\cs_\cB(z_i)$, by orthogonality between~$B$ and~$A_{z_i}$, since~$B$ already contains~$z_i$, we have~$B\cap C=\emptyset$. By~\refProp{prop:Dside} and orthogonality between~$B$ and~$A_{z_j}$, we have~$p_j\in B$. Therefore
		\[ \cs_\cB(z_i)\subseteq\cs_\cB(p_j).  \]
		By~\refC{cor:xysub},~$(A_{z_j}\setminus\{p_j \})\cup\{z_i\}$ is an~$\cA$-edge with two vertices~$z_i,z_j\in D$, contradictory to the assumption that~$z_i,z_j$ are isolated in~$G$.
	\end{proof}

	\begin{proposition}\label{prop:noG}
		No such graph~$G$ defined as~\eqref{eq:def:G} can exist.
	\end{proposition}
	\begin{proof}
		We shall exclude all the possibilities of~$G$ based on its number of edges. Suppose the graph~$G$ as~\eqref{eq:def:G} exists.

		\begin{claim}\label{claim:nule1}
			$\nu(G)\le 1$.
		\end{claim}
		\begin{proof}[Proof of the claim]
			Suppose~$\nu(G)\ge 2$, then there are two disjoint edges $d_1d_1',d_2d_2'\in E(G)$. Then by~\refProp{prop:2Asetnonintersect}, $P_{d_1d_1'}\cup P_{d_2d_2'}$ is a set of size 4. We claim that this 4-set is a cover of~$\cB$: for any~$B\in \cB$, by~\refProp{prop:Dside} let~$d$ be the vertex in~$B\cap D$. Then~$d\not\in \{d_i,d_i'\}$ for some $i\in \{1,2\}$. Therefore by~\refProp{prop:BminusdintersectPe}, $B\cap P_{d_id_i'}\neq\emptyset$. By the loom assumption~$C_4(\cB)=\cA$, the 4-set $P_{d_1d_1'}\cup P_{d_2d_2'}$ is in~$\cA$. But by~\refProp{prop:Dge5}, $|D|\ge 5$ so there exists~$d\in D\setminus \{d_1,d_1',d_2,d_2' \}$ and for any~$B\in\cs_\cB(d)$, by~\refProp{prop:BminusdintersectPe}, $|B\cap (P_{d_1d_1'}\cup P_{d_2d_2'})|=|B\cap P_{d_1d_1'}|+|B\cap P_{d_2d_2'}|=1+1=2$, a contradiction to the orthogonality between~$\cA$ and~$\cB$.
		\end{proof}

		Then the following is an immediate consequence.
		\begin{claim}\label{claim:startriangle}
			If~$|E(G)|\ge 1$, after removing the isolated vertices from~$G$, it can only be a star or a triangle.
		\end{claim}

		\begin{claim}
			$|E(G)|\le 4$.
		\end{claim}
		\begin{proof}[Proof of the claim]
			By~\refCl{claim:startriangle}, if~$|E(G)|\ge 1$, and if removing the isolated vertices of~$G$ leaves a triangle, then~$|E(G)|=3\le 4$, otherwise it is a star.
			For any $d\in D$, fix some~$B\in\cs_\cB(d)$. Then for any edge $d_1d_2\in E(G)$, if such edge is not incident to~$d$, then by~\refProp{prop:BminusdintersectPe}, $|(B\setminus \{d\})\cap P_{d_1d_2}|=1$. By~\refProp{prop:2Asetnonintersect}, $P_{d_1d_2}\cap P_{d_1'd_2'}=\emptyset$ for distinct~$d_1d_2,d_1'd_2'\in E(G)$.
			Because~$|B\setminus\{d\}|=3$, it follows that the number of edges of~$G$ that are not incident to~$d$ is at most 3. Thus
			\begin{equation*}
				|E(G)|\le \deg_{G}(d)+3 
			\end{equation*}
			for every $d\in D$. If we take~$d$ to be a leaf of the star, it follows that~$|E(G)|\le 1+3=4$.
		\end{proof}

		\begin{claim}
			$|E(G)|\neq 4$.
		\end{claim}
		\begin{proof}[Proof of the claim]
			Suppose~$|E(G)|=4$,  by~\refCl{claim:startriangle}, removing the isolated vertices from~$G$ leaves a star~$K_{1,4}$. Assume for $i\in [4]$, the 4 edges are $d_id_i'$ and $c=d_i$ is the center of the star. $G$ cannot have an isolated vertex, named~$z$, otherwise for $B\in\cs_\cB(z)$, by~\refProp{prop:BminusdintersectPe}, $|(B\setminus\{z\})\cap P_{d_id_i'}|=1$ for each~$i\in [4]$, a contradiction since those~$P_{d_id_i'}$'s are disjoint by~\refProp{prop:2Asetnonintersect} and $|B\setminus\{z\}|=3$. Thus~$|D|=5$.
			Since~$|D^c\setminus (\cup_{i\in [4]}P_{d_id_i'} )|=12-4\times 2=4$, for any~$x\in D^c\setminus (\cup_{i\in [4]}P_{d_id_i'} )$ and any~$B\in\cs_\cB(x)$, by~\refProp{prop:Dside}, assume~$d$ is the vertex in~$B\cap D$. We claim that $d=c$: otherwise,~$d$ is a leaf vertex of the star, say~$d_i'$, which is not incident to the other three edges of the star, so by~\refProp{prop:BminusdintersectPe}, the 3-set $B\setminus\{d_i'\}$ is contained in~$\cup_{j:j\neq i}P_{d_jd_j'}$. It contradicts the choice that~$B$ contains~$x\in D^c\setminus (\cup_{i\in [4]}P_{d_id_i'} )$. Therefore
			\[   \cs_\cB(x)\subseteq \cs_\cB(c) \]
			for each~$x$ in the 4-set $D^c\setminus (\cup_{i\in [4]}P_{d_id_i'} )$. By~\refL{lemma:star}, the equalities hold. But a~$\cB$-edge has size 4, which cannot contain all the five vertices in~$\{c\}\cup D^c\setminus (\cup_{i\in [4]}P_{d_id_i'} )$, a contradiction. Therefore $|E(G)|\neq 4$.
		\end{proof}

		\begin{claim}
			$|E(G)|\neq 3$.
		\end{claim}
		\begin{proof}[Proof of the claim]
			Suppose~$|E(G)|=3$, then by~\refCl{claim:startriangle}, removing the isolated vertices from~$G$ leaves either a triangle or a star.
			
			We first exclude the possibility that it is a triangle. Suppose not and assume that the three edges of the triangle in~$G$ are $d_1d_1',d_2d_2',d_3d_3'$. By~\refProp{prop:Dge5}, $|D|\ge 5$ so there are at least two isolated vertices~$z_1,z_2$ of~$G$. Take an~$\cA$-edge~$A$ in~$\cs_{\cA}(z_1)$, then by~\refProp{prop:crosslinear}, $(A\setminus\{z_1\})\subseteq D^c$. By~\refProp{prop:ABsetstructure}, 
			\[ (A\setminus\{z_1\})\subseteq (D^c\setminus (\cup_{i\in [3]}P_{d_id_i'})). \]
			On the other hand, take a~$\cB$-edge~$B\in\cs_\cB(z_2)$ containing the other isolated vertex~$z_2$, by~\refProp{prop:2Asetnonintersect} and~\refProp{prop:BminusdintersectPe}, $(B\setminus\{z_2\})\subseteq \cup_{i\in [3]}P_{d_id_i'}$. Therefore
			\[A\cap B=\emptyset, \]
			contradictory to the orthogonality between~$\cA$ and~$\cB$. Therefore there cannot be a triangle in~$G$.
			
			Next we exclude the possibility that there is a star in~$G$. Suppose not and assume that the three edges of the star~$K_{1,3}$ in~$G$ are $cd_1,cd_2,cd_3$. If~$|D|\ge 6$, then~$G$ has at least two isolated vertices~$z_1,z_2$. Similarly to the above argument, we can get an~$\cA$-edge~$A\in\cs_\cA(z_1)$  and a~$\cB$-edge~$B\in\cs_\cB(z_2)$ that are not intersecting, contradictory to the orthogonality. Therefore by~\refProp{prop:Dge5}, $|D|=5$ and there is exactly one isolated vertex~$z$ of~$G$. For~an~$\cA$-edge~$A\in\cs_{\cA}(z)$, by the above argument, $(A\setminus\{z\})\subseteq (D^c\setminus (\cup_{i\in [3]}P_{cd_i}))$. Then the set
			\[ R:=( D^c\setminus (\cup_{i\in [3]}P_{cd_i}))\setminus (A\setminus\{z\}) \]
			is of size~$12-3\times 2-3=3$. For any~$x\in R$ and~$B\in\cs_\cB(x)$, by~\refProp{prop:Dside}, there is exactly one vertex~$d\in B\cap D$.
			$d$ cannot be the leaf vertex~$d_i$ for any~$i\in[3]$, otherwise by~\refProp{prop:BminusdintersectPe}, $B\setminus\{d_i\}$ intersects with both $P_{cd_j}$ for $j\neq i$ at one vertex, and intersects with~$A\setminus\{z\}$ at one vertex by orthogonality. Thus~$B$ cannot contain~$x\in ( D^c\setminus (\cup_{i\in [3]}P_{cd_i}))\setminus (A\setminus\{z\})$, a contradiction. And~$d$ cannot be the isolated vertex~$z$, because all the~$\cB$-edges containing~$z$ must intersect with each of the disjoint sets~$P_{cd_1},P_{cd_2},P_{cd_3}$ at one vertex by~\refProp{prop:2Asetnonintersect} and~\refProp{prop:BminusdintersectPe}, which have no room to contain the vertex~$x\in D^c\setminus (\cup_{i\in [3]}P_{cd_i})$. Therefore
			$d=c$, which implies
			\[\cs_\cB(x)\subseteq \cs_\cB(c) \]
			for each $x$ in the 3-set~$R$. By~\refL{lemma:star}, the equality holds so there is a~$\cB$-edge $R\cup \{c\}$. But this~$\cB$-edge does not intersect with the~$\cA$-edge~$A\in\cs_\cA(z)$ which is a subset of~$\{z\}\cup (D^c\setminus R)$, contradictory to orthogonality. Therefore there cannot be a star in~$G$.
		\end{proof}

		\begin{claim}
			$|E(G)|\neq 2$.
		\end{claim}
		\begin{proof}[Proof of the claim]
			Suppose~$|E(G)|=2$.
			By~\refCl{claim:startriangle}, removing the isolated vertices of~$G$ leaves a star with two edges~$cd_1,cd_2$.
			Assume~$z_1,\dots,z_k\in D$ are isolated vertices in~$G$.

			Since~\refProp{prop:Dge5} says~$|D|\ge 5$, we shall first exclude the possibility that~$|D|>5$, which means that~$G$ has at least three isolated vertices. Suppose there are three isolated vertices $z_1,z_2,z_3$. Let~$A_{z_i}\in\cs_\cA(z_i)$ for each~$i\in [3]$.
			By \refProp{prop:crosslinear}, 
			\begin{equation}\label{eq:claim22871}
				(A_{z_i}\setminus\{z_i\})\subseteq D^c
			\end{equation}
			and by~\refProp{prop:ABsetstructure},
			\begin{equation}\label{eq:emptyint}
				A_{z_i}\cap P_{cd_j}=\emptyset    
			\end{equation}
			for each $i\in [3], j\in [2]$.
			For any~$B\in\cs_\cB(z_1)$, by~\refProp{prop:BminusdintersectPe}, $B\setminus\{z_1\}$ intersects with the disjoint sets~$P_{cd_1},P_{cd_2}$ (the disjointness is by~\refProp{prop:2Asetnonintersect}) each at one vertex. By orthogonality,~$B$ also intersects with~$A_{z_2}$ and~$A_{z_3}$. By~\refProp{prop:crosslinear} and~\eqref{eq:emptyint}, the third vertex in~$B\setminus\{z_1\}$ must be the intersecting vertex~$p\in (A_{z_2}\setminus\{z_2\})\cap (A_{z_3}\setminus\{z_3\})$. Therefore
			\[ \cs_\cB(z_1)\subseteq\cs_\cB(p), \]
			which by~\refC{cor:xysub} implies that~$(A_{z_2}\setminus\{p\})\cup \{z_1\}$ is an~$\cA$-edge, which has two vertices~$z_1,z_2\in D$ and by~\eqref{eq:claim22871} has the other two vertices in~$D^c$, a contradiction to the assumption that~$z_1,z_2$ are isolated in~$G$ (see~\eqref{eq:def:G}).
			
			Therefore~$G$ has exactly two isolated vertices~$z_1,z_2$ and~$D$ has 5 vertices $c,d_1,d_2,z_1,z_2$. Take~$A_{z_i}\in\cs_{\cA}(z_i)$  and let
			\[ A_i'=A_{z_i}\setminus\{z_i\} \]
			for each~$i\in [2]$. By \refProp{prop:crosslinear}, $A_i'\subseteq D^c$ for each~$i\in [2]$ and 
			\begin{equation}\label{eq:A1'capA2'le1}
				|A_1'\cap A_2'|\le 1.
			\end{equation}
			Furthermore, writing~$P_j$ for $P_{cd_j}\subseteq D^c$ for~$j\in [2]$,
			then by~\refProp{prop:2Asetnonintersect},
			\begin{equation}\label{eq:P1capP2}
				P_1\cap P_2=\emptyset,
			\end{equation}
			and  by~\refProp{prop:ABsetstructure}, 
			\begin{equation}\label{eq:PjcapAi'}
				P_j\cap A_i'=\emptyset
			\end{equation}
			for $i,j\in [2]$.
			
			By~\refProp{prop:Dside}, for any~$d\in D$ and any~$B\in \cs_\cB(d)$, $$(B\setminus\{d\})\subseteq  D^c,$$
			therefore~$\cB$ can be partitioned into
			\begin{equation}\label{eq:Bpartition}
				\cB=\cs_{\cB}(c)\cup\cs_{\cB}(d_1)\cup \cs_{\cB}(d_2)\cup\cs_{\cB}(z_1)\cup\cs_{\cB}(z_2).
			\end{equation}

			For~$B'\in \lk_\cB(c)$, for each~$j\in [2]$, since $c\in (\{c\}\cup B')\cap (P_j\cup\{c,d_j\})\cap D$, by orthogonality, $|cB'\cap P_j|=|B'\cap P_j|=0$. For each~$i\in [2]$, again by orthogonality, since $A_i'\subseteq D^c$ and $(\{c\}\cup B')\cap (\{z_i\}\cup A_i')\cap D=\emptyset$, we have $|cB'\cap A_i'|=|B'\cap A_i'|=1$.
			
			For~$B'\in \lk_\cB(d_1)$, by orthogonality, since $d_1\in (\{d_1\}\cup B')\cap (P_1\cup\{c,d_1\})\cap D$ and~$c,d_2\not\in (\{d_1\}\cup B')\cap (P_2\cup\{c,d_2\})$, we have $|d_1B'\cap P_1|=|B'\cap P_1|=0$ and $|d_1B'\cap P_2|=|B'\cap P_2|=1$. For each~$i\in [2]$, again by orthogonality, since $A_i'\subseteq D^c$ and $(\{d_1\}\cup B')\cap (\{z_i\}\cup A_i')\cap D=\emptyset$, we have $|d_1B'\cap A_i'|=|B'\cap A_i'|=1$.
			A similar argument holds when~$B'\in \lk_\cB(d_2)$.
			
			For~$B'\in \lk_\cB(z_1)$, for each~$j\in [2]$, by orthogonality, since $(\{z_1\}\cup B')\cap (P_j\cup\{c,d_j\})\cap D=\emptyset$, we have $|z_1B'\cap P_j|=|B'\cap P_j|=1$. Again by orthogonality, since
			$z_1\in (\{z_1\}\cup B')\cap (\{z_1\}\cup A_1')$ and $(\{z_1\}\cup B')\cap (\{z_2\}\cup A_2')\cap D=\emptyset$, we have $|z_1B'\cap A_1'|=|B'\cap A_1'|=0$ and $|z_1B'\cap A_2'|=|B'\cap A_2'|=1$.
			A similar argument holds when~$B'\in \lk_\cB(z_2)$.
			
			In summary, the following hold.
			
			\begin{center}
				\begin{tabular}{cccccc}
					\hline
					$B^*\in \lk_\cB(d)\cup \cs_\cB(d)$ & $|B^*\cap P_1|$ & $|B^*\cap P_2|$ & $|B^*\cap A_1'|$ & $|B^*\cap A_2'|$ &   \\ \hline
					
					$d=c$ & $0$ & $0$ &$1$ &$1$ & \tagarray\label{eq:B'c} \\ \hline
					
					$d=d_1$ & $0$ & $1$ &$1$ &$1$ & \tagarray\label{eq:B'd1} \\ \hline
					
					$d=d_2$ & $1$ & $0$ &$1$ &$1$ & \tagarray\label{eq:B'd2} \\ \hline
					
					$d=z_1$ & $1$ & $1$ &$0$ &$1$ & \tagarray\label{eq:B'z1} \\ \hline
					$d=z_2$ & $1$ & $1$ &$1$ &$0$ & \tagarray\label{eq:B'z2} \\ \hline
				\end{tabular}
			\end{center}

			Recalling that $|A_1'\cap A_2'|\le 1$ in~\eqref{eq:A1'capA2'le1}, we first rule out the possibility that $A_1'\cap A_2'=\emptyset$: suppose not and $A_1'\cap A_2'=\emptyset$,
			by~\eqref{eq:P1capP2} and~\eqref{eq:PjcapAi'}, it follows that the set
			\begin{equation}\label{eq:choiceofx}
				D^c\setminus (P_1\cup P_2\cup A_1'\cup A_2')=(A_1\cup A_2\cup A_3)\setminus (P_1\cup P_2\cup A_1'\cup A_2')  
			\end{equation}
			has size $3\times 4-2\times 2-2\times 3=2$. Then take a vertex~$x$ in this 2-set, for every~$B\in \cs_\cB(x)$, we cannot have~$B\in \cs_\cB(d)$ with $d\in \{ d_1,d_2,z_1,z_2\}$, as for any edge~$B_d\in \cs_\cB(d)$ with $d\in \{ d_1,d_2,z_1,z_2\}$, by~\eqref{eq:B'd1}--\eqref{eq:B'z2}
			\[ |(B_d\setminus\{d\})\cap (P_1\cup P_2\cup A_1'\cup A_2')|=3  \]
			so~$B_d$ cannot contain the vertex~$x$ in~\eqref{eq:choiceofx}. Thus by the partition~\eqref{eq:Bpartition}, it follows that
			\[ \cs_\cB(x)\subseteq\cs_\cB(c). \]
			Then by~\refC{cor:xysub}, $\big((\{c,d_1 \}\cup P_1)\setminus\{c\}\big)\cup\{x\}=\{x,d_1\}\cup P_1, \{c,d_2\}\cup P_2,A_{z_1},A_{z_2}$ are four~$\cA$-edges that are disjoint, contradictory to the assumption~$\nu(\cA)=3$.
			Therefore the remaining possibility is that 
			\begin{equation}\label{eq:A1'capA2'=1}
				|A_1'\cap A_2'|=1.
			\end{equation}
			Let
			\begin{equation}\label{eq:def:w}
				\{w\}:=A_1'\cap A_2'.
			\end{equation}

			Recalling the definition~\eqref{eq:def:Dc} of~$D^c$, by~\eqref{eq:def:Pd1d2} and~\eqref{eq:P1capP2}, it holds that the two disjoint 2-sets~$P_{1},P_{2}\subseteq A_1\cup A_2\cup A_3$. For brevity, for $i,j,k,\ell\in [3]$, we write $(ij, k\ell)$ for the case that 
			\[|P_1\cap A_t|=\mathbf{1}_{\{t=i\}}+\mathbf{1}_{\{t=j\}}\quad \text{and}\quad |P_2\cap A_t|=\mathbf{1}_{\{t=k\}}+\mathbf{1}_{\{t=\ell\}} \]
			for every~$t\in [3]$.
			By renaming the indices of~$A_1,A_2,A_3,P_1,P_2$ if necessary, there are only six possible cases 
			\[\text{$(11,11)$,\quad $(11,22)$,\quad $(11,12)$,\quad $(11,23)$,\quad $(12,12)$,\quad $(12,13)$.}\]
			
			We may assume that 
			\[A_1=\{1,2,3,4\},\quad A_2=\{5,6,7,8\},\quad  A_3=\{9,10,11,12\}. \]
			\begin{itemize}
				\item We can first exclude $(11,11)$. In this case,~$P_1\subseteq A_1$ and~$P_2\subseteq A_1$. By~\eqref{eq:B'z1}, every~$B'\in\lk_\cB(z_1)$ satisfies~$|B'\cap P_{1}|=|B'\cap P_{2}|=1$, which together with~\eqref{eq:P1capP2} implies~$|B'\cap A_1|\ge |B'\cap P_1|+|B'\cap P_2| =1+1=2$, contradictory to the orthogonality between~$\cB$ and~$\cA$.
				
				\item Next we can exclude~$(11,12)$. Suppose $P_{1}=\{p_1,p_2 \}$ and $P_{2}=\{q_1,q_2\}$ with $p_1,p_2,q_1\in A_1$ and~$q_2\in A_2$. By~\eqref{eq:B'z1} and~\eqref{eq:B'z2}, every~$B\in\cs_\cB(z_1)\cup\cs_\cB(z_2)$ satisfies~$|B\cap P_{1}|=|B\cap P_{2}|=1$, and by orthogonality,~$|B\cap A_1|=1$. Since~$P_1\subseteq A_1$, then~$B\cap P_1=B\cap A_1$, which forces the intersection of~$B$ with~$P_{2}$ to be the vertex~$q_2\in A_2$, therefore
				\[ \cs_\cB(z_1),\cs_\cB(z_2)\subseteq \cs_\cB(q_2).  \]
				Then by~\refL{lemma:star}, the equalities hold so $\cs_\cB(z_1)=\cs_\cB(z_2)= \cs_\cB(q_2)$. But then each~$\cB$-edge containing~$q_2$ must contain two vertices~$z_1,z_2\in D$, contradictory to~\refProp{prop:Dside}.
				
				\item Then we exclude the cases~$(11,22)$ and~$(12,12)$. By symmetry, we may assume that
				\[  P_1\cup P_2=\{1,2,5,6\}. \]
				Recalling~\eqref{eq:A1'capA2'=1} and~\eqref{eq:def:w}, we have
				$A_1'\setminus\{w\}=A_1'\setminus A_2'$ and $A_2'\setminus\{w\}=A_2'\setminus A_1'$. 
				
				We
				must have
				\begin{equation}\label{eq:A_1'setminuswcapA3}
					(A_1'\setminus\{w\})\cap A_3 =(A_1'\setminus A_2')\cap A_3 \neq\emptyset.
				\end{equation}
				Otherwise, by~\eqref{eq:B'z2}, for every~$B\in\cs_\cB(z_2)$, 
				\[ 1=|B\cap A_1'|>|B\cap A_2'|=0, \]
				so~$B\cap A_1'= B\cap (A_1'\setminus A_2')$.
				Then by~\eqref{eq:PjcapAi'} and~\eqref{eq:B'z2}, 
				\[   |B\cap(A_1\cup A_2)|\ge |B\cap P_1|+|B\cap P_2|+|B\cap (A_1'\setminus A_2')|=1+1+1=3, \]
				a contradiction to the orthogonality~$B\perp A_1$ and~$B\perp A_2$.
				Similarly, by~\eqref{eq:B'z1}, we have
				\begin{equation}\label{eq:A_2'setminuswcapA3}
					(A_2'\setminus\{w\})\cap A_3\neq\emptyset.
				\end{equation}
				And we cannot have
				\begin{equation}\label{eq:A_1'A_2'setminuswcapA3}
					|(A_1'\setminus\{w\})\cap A_3|=|(A_2'\setminus\{w\})\cap A_3|=2.
				\end{equation}
				Otherwise, since $A_1'\setminus\{w\}$ and~$A_2'\setminus\{w\}$ are disjoint 2-subsets of~$A_3$, their union is~$A_3$. For every~$B\in\cs_\cB(c)$, since~$B\perp A_3$, then exactly one of~$B\cap (A_1'\setminus\{w\})$ and~$B\cap (A_2'\setminus\{w\})$ has size 1 and the other is empty, say~$|B\cap (A_j'\setminus\{w\})|=1$ and then~$B\cap (A_{3-j}'\setminus\{w\})=\emptyset$. By~\eqref{eq:B'c}, $|B\cap A_{3-j}'|=1$, which forces~$w\in B$, and then~$|B\cap A_j'|=1+1=2$, a contradiction to~\eqref{eq:B'c} (or the orthogonality).
				
				By~\eqref{eq:A_1'setminuswcapA3}--\eqref{eq:A_1'A_2'setminuswcapA3} and if it is necessary, swapping the indices between~$A_1'$ and~$A_2'$ and swapping the indices between~$A_1$ and~$A_2$,
				the possibilities of~$(\alpha_1\alpha_2\alpha_3,\beta_1\beta_2\beta_3)$,
				where for $i\in [3]$
				\[\alpha_i:=|(A_1'\setminus\{w\})\cap A_i|,\quad \beta_i:=|(A_2'\setminus\{w\})\cap A_i|, \]
				are
				\[\text{$(101,101),\quad (101,011),\quad (101,002)$.}\]
				We call these $\alpha_1\alpha_2\alpha_3$ and~$\beta_1\beta_2\beta_3$ the types of~$A_1'\setminus\{w\}$ and~$A_2'\setminus\{w\}$, respectively.
				\begin{enumerate}[(a)]
					\item The case $(101,101)$ cannot occur as there is no place in~$A_1\cup A_2\cup A_3$ for~$w$.
					
					Suppose the case occurs.
					First note that~$w$ cannot be in~$A_1$ as $(P_1\cup P_2\cup (A_1'\triangle A_2'))\cap A_1$ already has four vertices.
					
					Second, $w$ can neither be in~$A_2$ nor~$A_3$: to see this, by symmetry we may assume $A_1'\setminus A_2'=\{3,9\}$ and $A_2'\setminus A_1'=\{4,10\}$. 
					If~$w\in A_2\cup A_3$, then~$w\in \{7,8,11,12\}$, and then we claim that 
					$$K=\{d_1,d_2,9,10\}$$ 
					covers~$\cB$. To prove the claim, for every~$B\in\cB$, by~\refProp{prop:Dside},~$B\in\cup_{d\in D}\cs_\cB(d)$. 
					\begin{enumerate}[(i)]
						\item  If~$B\in\cs_\cB(d_1)\cup\cs_\cB(d_2)$, it intersects with~$K$. 
						\item If~$B\in\cs_\cB(c)$, it intersects with~$A_1$ at exactly one vertex. 
						Since~$A_1=(A_1\cap P_1)\cup (A_1\cap P_2)\cup(A_1\cap (A_1'\setminus A_2'))\cup (A_1\cap (A_2'\setminus A_1'))$,
						by~\eqref{eq:B'c}, the intersecting vertex is in~$A_1'\setminus A_2'$ or~$A_2'\setminus A_1'$. Without loss of generality, we may assume the intersecting vertex is~$3\in A_1'\setminus A_2'$. To satisfy~$|B\cap A_2'|=1$ without violating~$|B\cap A_1|=1$ and~$|B\cap A_1'|=1$, the vertex in~$B\cap A_2'$ cannot be~$4$ or~$w$ and then must be~$10 \in K$. 
						\item If~$B\in\cs_\cB(z_1)$, then by~\eqref{eq:B'z1}, $2\le |B\cap (P_1\cup P_2)|\le |B\cap (A_1\cup A_2)|=2 $. By~\eqref{eq:PjcapAi'}, to satisfy~$|B\cap A_2'|=1$ and $|B\cap A_1'|=0$ without violating~$|B\cap (A_1\cup A_2)|=2$, the intersecting vertex in~$B\cap A_2'$ cannot be~$4$ or~$w$ and then must be 10, which is in~$K$. 
						\item Similarly if~$B\in\cs_\cB(z_2)$, then~$9\in B\cap K$. 
					\end{enumerate}
					Thus by the loom assumption,~$K\in C_4(\cB)=\cA$, which by definition~\eqref{eq:def:G} of~$G$ implies that~$d_1d_2$ is an edge in~$G$. This contradicts the assumption that~$cd_1,cd_2$ are the only two edges of~$G$. 
					
					Therefore we exclude the case $(101,101)$.
					\item The case $(101,011)$ cannot occur. It is also because there is no place in~$A_1\cup A_2\cup A_3$ for~$w$.
					
					Turning to the details, suppose the case $(101,011)$ occurred. Without loss of generality, we may assume that $A_1'\setminus A_2'=\{3,9 \}$, $A_2'\setminus A_1'=\{7,10\}$.

					$w\not\in A_1$, otherwise $w=4$. We claim that $\cs_\cB(8)\subseteq\cs_\cB(c)$: 
					\begin{enumerate}[(i)]
						\item $\cs_\cB(8)\cap \cs_\cB(d_1)=\emptyset$. For~$B\in\cs_\cB(d_1)$, by~\eqref{eq:B'd1}, if~$4\in B$, since~$4\in A_1$, to have $|B\cap P_2|=1$, the intersecting vertex of~$B$ with~$P_2\subseteq A_1\cup A_2$ must be in~$A_2$, therefore by~$A_2\perp B$, it holds that $8\not \in B$. If~$4\not\in B$, by~\eqref{eq:B'd1} and~\eqref{eq:PjcapAi'},
						$$B\cap \Big(P_2\cup (A_1'\setminus\{w\})\cup (A_2'\setminus\{w\})\Big)=B\cap (P_2\cup A_1'\cup A_2')\subseteq B\cap(A_1\cup A_2\cup A_3)$$
						already has three vertices, therefore by orthogonality, $8\not\in B$.
						\item $\cs_\cB(8)\cap \cs_\cB(d_2)=\emptyset$. For $B\in \cs_\cB(d_2)$, by symmetry, it similarly holds that $8\not\in B$.
						\item $\cs_\cB(8)\cap \cs_\cB(z_1)=\emptyset$. For $B\in\cs_\cB(z_1)$, by~\eqref{eq:B'z1}, $B\cap(P_1\cup P_2)\subseteq B\cap (A_1\cup A_2)$ already has two vertices, therefore for $8\in A_2$, by~$B\perp A_2$, $8\not\in B$.
						\item  Similarly $\cs_\cB(8)\cap \cs_\cB(z_2)=\emptyset$, as for $B\in\cs_\cB(z_2)$, $8\not\in B$.
					\end{enumerate}
					By~\refProp{prop:Dside} and $D=\{c,d_1,d_2,z_1,z_2 \}$, it follows that $\cs_\cB(8)\subseteq \cs_\cB(c)$. By~\refL{lemma:star}, it implies
					\begin{equation}\label{eq:csB8=csBc}
						\cs_\cB(8)= \cs_\cB(c).
					\end{equation}
					Next we claim that $K=\{4,8,9,10\}$ is a cover of~$\cB$. By~\refProp{prop:Dside}, $\cB=\cup_{d\in D}\cs_\cB(d)$.
					\begin{enumerate}[(i)]
						\item If $B\in\cs_\cB(c)$, then by~\eqref{eq:csB8=csBc}, $8\in B$.
						\item For $B\in \cs_\cB(d_1)$, to satisfy~\eqref{eq:B'd1}, if $4\in B$, we are done as~$4\in K\cap B$; otherwise for the vertex~$z\in B\cap P_2$, if~$z\in A_1$, since $B\perp A_1$ and $|B\cap A_1'|=1$, the vertex in~$B\cap A_1'$ cannot be 3 or 4, so it must be~9 and we are done. If~$z\in A_2$, since~$B\perp A_2$ and $|B\cap A_2'|=1$, the vertex in~$B\cap A_2'$ cannot be 4 or~7, so it must be 10 and we are done.
						\item By symmetry, similarly if $B\in \cs_\cB(d_2)$, then~$K\cap B\neq \emptyset$.
						\item If $B\in\cs_\cB(z_1)$, by~\eqref{eq:B'z1}, since $B\cap(P_1\cup P_2)\subseteq B\cap (A_1\cup A_2)$ already has two vertices, to satisfy~$|B\cap A_2'|=1$, by orthogonality $B\perp A_1,B\perp A_2$, it follows that $10\in B$.
						\item If $B\in\cs_\cB(z_2)$, by symmetry, it similarly holds that $9\in K\cap B$.
					\end{enumerate}
					Therefore $K=\{4,8,9,10\}\in C_4(\cB)=\cA$ by the loom property.
					But for every $B\in\cs_\cB(c)$, by~\eqref{eq:csB8=csBc}, $8\in B$. On the other hand, by $B\perp A_2$ and~$8\in A_2$, the vertex in~$B\cap A_2'$ as~\eqref{eq:B'c} cannot be 7, so it must be 4 or 10, which implies~$|B\cap K|\ge |B\cap\{8,4,10\}|\ge 2$, contradictory to the orthogonality assumption. We prove that $w\not\in A_1$.
					
					$w\not\in A_2$ by the symmetry between~$A_1$ and~$A_2$ (otherwise similarly we can show that~$\cs_\cB(4)\subseteq \cs_\cB(c)$ and then~$K=\{4,8,9,10\}\in C_4(\cB)=\cA$, while for~$B\in\cs_\cB(c)$,~$|B\cap K|\ge 2$, a contradiction to the orthogonality.)

					$w\not\in A_3$, otherwise without loss of generality, we may assume that $A_1'\setminus A_2'=\{3,9\}$, $A_2'\setminus A_1'=\{7,10\}$, and~$w=11$. We claim that $\cs_\cB(12)\subseteq \cs_\cB(c)$:
					\begin{enumerate}[(i)]
						\item $\cs_\cB(12)\cap \cs_\cB(d_1)=\emptyset$. For $B\in\cs_\cB(d_1)$, if~$11\in B$, then by~$B\perp A_3$,~$12\not\in B$. If $11\not\in B$, by~\eqref{eq:B'd1}, there is one vertex in $B\cap P_2$, and then this vertex is in~$A_1\cup A_2$. By~$B\perp A_1$ and~$B\perp A_2$, to satisfy~$|B\cap A_1'|=|B\cap A_2'|=1$ and~$w=11\not\in B$, one of~$\big((A_1'\cup A_2')\setminus\{w\}\big)\cap A_3=\{9,10\}$ must be in~$B$. Then by~$B\perp A_3$,~$12\not\in B$.
						\item $\cs_\cB(12)\cap \cs_\cB(d_2)=\emptyset$. For~$B\in \cs_\cB(d_2)$, by symmetry, it holds similarly that~$12\not\in B$.
						\item $\cs_\cB(12)\cap \cs_\cB(z_1)=\emptyset$. For~$B\in \cs_\cB(z_1)$, by~\eqref{eq:B'z1}, since~$B\cap (P_1\cup P_2)\subseteq B\cap (A_1\cup A_2)$ already has two vertices, by orthogonality between~$\cA$ and~$\cB$, the vertex in~$B\cap A_2'$ cannot be~$7$ and must be~$10$ or~$11$ in~$A_3$, which by~$B\perp A_3$ implies~$12\not\in B$.
						\item $\cs_\cB(12)\cap \cs_\cB(z_2)=\emptyset$. For~$B\in\cs_\cB(z_2)$, by symmetry, it holds similarly that~$12\not\in B$.
					\end{enumerate}
					Therefore by~\refProp{prop:Dside}, it implies that~$\cs_\cB(12)\subseteq \cs_\cB(c)$, and by~\refL{lemma:star}, the equality holds.
					Then for every~$B\in\cs_\cB(c)$, $12\in B$. To satisfy~$|B\cap A_1'|=1$ in~\eqref{eq:B'c}, since~$B\perp A_3$ and $12\in B$,~$9$ and~$11$ cannot be in~$B$. Therefore~$3\in B$, which implies
					$$\cs_\cB(c)\subseteq \cs_\cB(3).$$
					Then by~\refC{cor:xysub}, for the~$\cA$-edge~$A_1'\cup\{z_1\}=\{z_1,3,9,11\}$, it holds that
					\[\{z_1,3,9,11\}\setminus\{3\}\cup \{c\}=\{z_1,c,9,11\}\in \cA. \]
					But it contradicts the assumption that~$z_1$ is an isolated vertex in~$G$ defined in~\eqref{eq:def:G}.
					
					At this point, we exclude the case~$(101,011)$.
					
					\item The case $(101,002)$ cannot occur as there is no place for~$w$ in~$A_1\cup A_2\cup A_3$.
					
					Suppose the case occurs. Without loss of generality, we may assume that~$A_1'\setminus A_2'=\{3,9\}$ and $A_2'\setminus A_1'=\{10,11 \}$.
					
					$w\not\in A_1$: Suppose not. Then without loss of generality, we may assume that~$w=4$. Then $\cs_\cB(7)\subseteq \cs_\cB(c)$:
					\begin{enumerate}[(i)]
						\item $\cs_\cB(7)\cap\cs_\cB(d_1)=\emptyset$.  For $B\in \cs_\cB(d_1)$, if $w=4\in B$, then by~\eqref{eq:B'd1} and~$B\perp A_i$ for~$i\in\{1,2\}$, the vertex in~$B\cap P_2$ is in~$\{5,6\}$, so by~$B\perp A_2$,~$7\not\in B$. If~$4\not\in B$, by~\eqref{eq:B'd1}, to satisfy~$|B\cap A_2'|=1$, the vertex in~$B\cap A_2'$ is in~$A_3$, so by orthogonality, the vertex in~$B\cap A_1'$ must be~$3\in A_1$, and then the vertex in~$B\cap P_2$ is in~$A_2$. So~$7\not\in B$.
						\item $\cs_\cB(7)\cap\cs_\cB(d_2)=\emptyset$.  For~$B\in\cs_\cB(d_2)$, by symmetry it similarly holds that~$7\not \in B$.
						\item $\cs_\cB(7)\cap\Big(\cs_\cB(z_1)\cup\cs_\cB(z_2)\Big)=\emptyset$. For~$B\in\cs_\cB(z_1)\cup \cs_\cB(z_2)$, the requirement of~$|B\cap P_1|=|B\cap P_2|=1$ in~\eqref{eq:B'z1} and~\eqref{eq:B'z2} already occupies the vertex of~$B\cap A_2$. So~$7\not\in B$.
					\end{enumerate}
					By~\refProp{prop:Dside}, it follows that~$\cs_\cB(7)\subseteq \cs_\cB(c)$.
					
					By symmetry between 7 and 8, it similarly holds that $\cs_\cB(8)\subseteq \cs_\cB(c)$. Then by~\refL{lemma:star}, it follows that
					\[ \cs_\cB(7)=\cs_\cB(8)=\cs_\cB(c).  \]
					But then every~$\cB$-edge containing~$c$ also contains~$7$ and~$8$, which has two vertices in~$A_2$, contradictory to the orthogonality.

					$w\not\in A_2$: Suppose not. Without loss of generality, we may assume that~$w=7$. Then 
					\begin{equation}\label{eq:cscB4=cscBc}
						\cs_\cB(4)\subseteq \cs_\cB(c):
					\end{equation}
					\begin{enumerate}[(i)]
						\item $\cs_\cB(4)\cap\cs_\cB(d_1)=\emptyset$. For~$B\in\cs_\cB(d_1)$, if~$w=7\in B$, to satisfy~$|B\cap P_2|=1$ in~\eqref{eq:B'd1} and $B\perp A_2$, the vertex of $B\cap P_2$ is in~$A_1$, which by~$B\perp A_1$ forces~$4\not \in B$. If~$w=7\not\in B$, by~\eqref{eq:B'd1}, the vertex in~$B\cap A_2'$ is in~$A_3$, which forces the vertex of~$B\cap A_1'$ to be~$3\in A_1$. Then by~$B\perp A_1$,~$4\not\in B$.
						\item $\cs_\cB(4)\cap\cs_\cB(d_2)=\emptyset$. For~$B\in\cs_\cB(d_2)$, by symmetry, it similarly holds that~$4\not\in B$.
						\item $\cs_\cB(4)\cap\Big(\cs_\cB(z_1)\cup\cs_\cB(z_2)\Big)=\emptyset$. For~$B\in\cs_\cB(z_1)\cup \cs_\cB(z_2)$, $B\cap (P_1\cup P_2)\subseteq B\cap (A_1\cup A_2)$ already has two vertices, therefore~$4\not\in B$.
					\end{enumerate}
					By~\refProp{prop:Dside}, it follows that~$\cs_\cB(4)\subseteq \cs_\cB(c)$.
					
					It also holds that
					\begin{equation}\label{eq:cscB8=cscBc}
						\cs_\cB(8)\subseteq \cs_\cB(c):
					\end{equation}
					\begin{enumerate}[(i)]
						\item $\cs_\cB(8)\cap\cs_\cB(d_1)=\emptyset$. For~$B\in\cs_\cB(d_1)$, if~$w=7\in B$, since $B\perp A_2$, then~$8\not\in B$. If~$w=7\not\in B$, by~\eqref{eq:B'd1}, the vertex in~$B\cap A_2'$ is in~$A_3$, which forces the vertex of~$B\cap A_1'$ to be~$3\in A_1$. Then it forces the vertex in~$B\cap P_2$ to be in~$A_2$. By~$B\perp A_2$,~$8\not\in B$.
						\item $\cs_\cB(8)\cap\cs_\cB(d_2)=\emptyset$. For~$B\in\cs_\cB(d_2)$, by symmetry, it similarly holds that~$8\not\in B$.
						\item $\cs_\cB(8)\cap\Big(\cs_\cB(z_1)\cup\cs_\cB(z_2)\Big)=\emptyset$. For~$B\in\cs_\cB(z_1)\cup \cs_\cB(z_2)$, $B\cap (P_1\cup P_2)\subseteq B\cap (A_1\cup A_2)$ already has two vertices, therefore~$8\not\in B$.
					\end{enumerate}
					By~\refProp{prop:Dside}, it follows that~$\cs_\cB(8)\subseteq \cs_\cB(c)$.
					
					Combining~\eqref{eq:cscB4=cscBc},~\eqref{eq:cscB8=cscBc}, and~\refL{lemma:star}, it follows that
					\[\cs_\cB(4)=\cs_\cB(8)=\cs_\cB(c). \]
					But then for every~$B\in\cs_\cB(c)$, by~\eqref{eq:B'c} and orthogonality and~$4\in B\cap A_1$ and~$8\in B\cap A_2$, it forces the vertex in~$B\cap A_1'$ to be~$9\in A_3$ (since~$A_1'=\{3,7,9\}$), but then  there does not exist a vertex in~$A_2'=\{7,10,11 \}\subseteq A_2\cup A_3$ to be in~$B$ without violating the orthogonality condition or~\eqref{eq:B'c}, a contradiction.

					$w\not\in A_3$: Suppose not. Without loss of generality, we may assume that~$w=12$. Then~$\cs_\cB(9)\subseteq \cs_\cB(z_2)$:  For~$B\in\cup_{d\in\{c,d_1,d_2,z_1\}}\cs_\cB(d)$,~$9\not\in B$, otherwise by~$B\perp A_3$, none of~$A_2'=\{10,11,12\}\subseteq A_3$ can be in~$B$ to satisfy~$|B\cap A_2'|=1$ as in~\eqref{eq:B'c}--\eqref{eq:B'z1}.
					Therefore by~\refProp{prop:Dside},~$\cs_\cB(9)\subseteq \cs_\cB(z_2)$.
					Then for the~$\cA$-edge~$A_1'\cup\{z_1\}=\{3,9,12,z_1\}$, by~\refC{cor:xysub},
					\[  (\{3,9,12,z_1\}\setminus \{9\})\cup \{z_2\}=\{3,12,z_1,z_2\} \]
					is in~$\cA$. But this contradicts the assumption that~$z_1,z_2$ are isolated vertices in~$G$ by the construction~\eqref{eq:def:G}.

				\end{enumerate}
				Therefore for~$P_1,P_2$, we exclude the cases~$(11,22)$ and~$(12,12)$.
				
				\item In the last, we shall exclude the cases~$(11,23)$ and~$(12,13)$. We consider these two remaining cases separately.
				First by~\eqref{eq:VcscBDpq} in~\refProp{prop:ABsetstructure}, we observe that
				\begin{gather}
					P_1\cap V(\cs_\cB(d))=P_1 \quad \text{for $d\in\{d_2,z_1,z_2\} $.} \label{eq:P1two}\\
					P_2\cap V( \cs_\cB(d))=P_2 \quad \text{for $d\in\{d_1,z_1,z_2\} $.}\label{eq:P2two}
				\end{gather}

				For the case~$(11,23)$, without loss of generality, we may assume that~$P_1=\{1,2\}$ and~$P_2=\{5,9\}$. For~$B\in\cs_\cB(z_1)$, by~\eqref{eq:B'z1}, the vertex in~$B\cap P_1$ is in~$A_1$. If the vertex in~$B\cap P_2$ is~$5$, then by orthogonality, the vertex in~$B\cap A_2'$, which is not in~$A_1'$, is in~$A_3$. If the vertex in~$B\cap P_2$ is~$9$, then the vertex in~$B\cap A_2'$, which is not in~$A_1'$, is in~$A_2$. And by~\eqref{eq:P2two}, both cases occur. Therefore the type of~$A_2'\setminus\{w\}$ is $011$.
				Similarly~\eqref{eq:P2two} for~$d=z_2$ and~\eqref{eq:B'z2} imply that the type of~$A_1'\setminus\{w\}$ is $011$.
				Without loss of generality, we may assume that
				$$A_1'\setminus\{w\}=\{6,10\}\quad \text{and}\quad  A_2'\setminus\{w\}=\{7,11\}.$$ 
				Take any $B\in\cs_\cB(d_1)$. By~\eqref{eq:B'd1},~$B$ intersects with $P_2,A'_1,A'_2$. If $w\not\in B$, it must therefore meet all three pairs
				\[
				\{5,9\},\qquad \{6,10\},\qquad \{7,11\}.
				\]
				These pairs are disjoint and are contained in $A_2\cup A_3$, whereas~$B$ has exactly two vertices in~$A_2\cup A_3$, a contradiction. Thus every~$B\in\cs_\cB(d_1)$ contains~$w$, giving
				\[
				\cs_\cB(d_1)\subseteq \cs_\cB(w).
				\]
				\refC{cor:xysub} now implies that for the~$\cA$-edge~$z_1A_1'=\{z_1,w,6,10\}$,~$(z_1A_1'\setminus \{w\})\cup\{d_1\}=\{z_1,d_1,6,10\}\in\cA$, contradicting that~$z_1$ is isolated in the graph~$G$ as~\eqref{eq:def:G}.

				For the case~$(12,13)$, without loss of generality, we may assume that
				\[\text{$P_1=\{1,5\}$\quad and\quad $P_2=\{2,9\}$.}\] By~\eqref{eq:P1two}, there exists a~$\cB$-edge~$B\in\cs_\cB(z_1)$ containing~$1\in P_1$. By~\eqref{eq:B'z1}, the vertex in~$B\cap P_1$ is~$1\in A_1$. Then by orthogonality, the vertex in~$B\cap P_2$ is~9, and thus the vertex in~$B\cap A_2'$, which is not in~$A_1'$, is in~$A_2$. Again by~\eqref{eq:P2two}, there exists a~$\cB$-edge~$B\in\cs_\cB(z_1)$ containing~$2\in P_2$. By~\eqref{eq:B'z1}, the vertex in~$B\cap P_2$ is~$2\in A_1$. Then by orthogonality, the vertex in~$B\cap P_1$ is~5, and thus the vertex in~$B\cap A_2'$, which is not in~$A_1'$, is in~$A_3$. Therefore~$A_2'\setminus\{w\}$ has type 011.
				By symmetry, it similarly holds that~$A_1'\setminus\{w\}$ has type 011. Without loss of generality, we may assume that
				$$A_1'\setminus\{w\}=\{6,10\}\quad \text{and}\quad A_2'\setminus\{w\}=\{7,11\}.$$
				
				For the placement of~$w$, it holds that~$w\not\in A_2\cup A_3$; otherwise if~$w\in A_2$, by~\eqref{eq:P1two}, there exists an edge~$B\in\cs_\cB(d_2)$ such that~$5\in P_1\cap B$, so by~$B\perp A_2$,~$w\not\in B$. But then it is impossible to satisfy~$|B\cap A_1'|=|B\cap A_2'|=1$ as in~\eqref{eq:B'd2} and the orthogonality~$B\perp A_2$ and~$B\perp A_3$, because the two disjoint sets~$A_1'\setminus (\{w\}\cup A_2), A_2'\setminus(\{w\}\cup A_2)$ are both in~$A_3$. If~$w\in A_3$, by~\eqref{eq:P2two}, there exists an edge~$B\in\cs_\cB(d_1)$ such that~$9\in B\cap P_2$. Since~$B\perp A_3$, then~$w\not\in B$. But again by orthogonality, it is impossible to choose one vertex in~$A_2$ to satisfy both~$|B\cap A_1'|=|B\cap A_2'|=1$ required by~\eqref{eq:B'd1}.

				Therefore~$w\in A_1$ and without loss of generality, we may assume~$w=3$. We claim that
				\begin{equation}\label{eq:cscB4=cscBc3}
					\cs_\cB(4)=\cs_\cB(c).
				\end{equation}
				\begin{enumerate}[(i)]
					\item For~$B\in\cs_\cB(d_i)$ with~$i\in\{1,2\}$,~$4\not\in B$, otherwise~$w=3\not\in B$ by~$B\perp A_1$, and then it is impossible to satisfy~$|B\cap P_{3-i}|=|B\cap (A_1'\setminus\{w\})|=|B\cap (A_2'\setminus\{w\})|=1$ in~\eqref{eq:B'd1} and~\eqref{eq:B'd2}, as $P_{3-i}\setminus A_1, A_1'\setminus\{w\}, A_2'\setminus\{w\}$ are disjoint and are all contained in~$A_2\cup A_3$, while~$B\perp A_2,B\perp A_3$.
					\item  For~$B\in\cs_\cB(z_i)$ with~$i\in\{1,2\}$,~$4\not\in B$, otherwise by~$B\perp A_1$,~$1,2,3\not\in B$, and then by~\eqref{eq:B'z1} and~\eqref{eq:B'z2}, to satisfy~$|B\cap P_1|=|B\cap P_2|=1$, it follows that~$5,9\in B$. Then since~$A_1'\setminus\{w\}, A_2'\setminus\{w\}\subseteq A_2\cup A_3$,~$B\perp A_2$, and~$B\perp A_3$, it is impossible to satisfy~$|B\cap A_{3-i}'|=1$. 
				\end{enumerate}
				Therefore by~\refProp{prop:Dside}, $\cs_\cB(4)\subseteq \cs_\cB(c)$. By~\refL{lemma:star}, the equality holds.
				
				Next we claim that
				\begin{equation}\label{eq:cscB8=cscBd12}
					\cs_\cB(8)=\cs_\cB(d_1).
				\end{equation}
				\begin{enumerate}[(i)]
					\item For~$B\in\cs_\cB(c)$, by~\eqref{eq:cscB4=cscBc3},~$4\in B$. Then by~$B\perp A_1$,~$w=3\not\in B$. Therefore to satisfy~$|B\cap A_1'|=|B\cap A_2'|=1$ in~\eqref{eq:B'c}, the two vertices in~$B\cap (A_2\cup A_3)$ are in~$(A_1'\setminus\{w\})\cup (A_2'\setminus\{w\})=\{6,7,10,11\}$. Thus~$8\not\in B$.
					\item For~$B\in\cs_\cB(d_2)$, by~\eqref{eq:B'd2}, if the vertex in~$B\cap P_1$ is in~$A_2$, then by~$B\perp A_2$,~$8\not\in B$. If the vertex in~$B\cap P_1$ is in~$A_1$, then~$w=3\not\in B$. Since~$A_1'\setminus\{w\}, A_2'\setminus\{w\}\subseteq A_2\cup A_3$, to satisfy~$|B\cap A_1'|=|B\cap A_2'|=1$ and orthogonality $B\perp A_2$ and~$B\perp A_3$, it requires~$8\not\in B$.
					\item  For~$B\in\cs_\cB(z_i)$ with~$i\in\{1,2\}$, by~\eqref{eq:B'z1} and~\eqref{eq:B'z2}, since~$|B\cap A_i'|=0$, the vertex in~$B\cap A_{3-i}'$ is in~$A_{3-i}'\setminus\{w\}$. Because~$A_{3-i}'\setminus\{w\}\subseteq A_2\cup A_3$, if the vertex in~$B\cap A_{3-i}'$ is in~$A_2$, then by~$B\perp A_2$,~$8\not\in B$. If the vertex in~$B\cap A_{3-i}'$ is in~$A_3$, then by~$B\perp A_3$, the vertex in~$B\cap P_2$ is~$2\in A_1$. Then by~$B\perp A_1$, the vertex in~$B\cap P_1$ is~$5\in A_2$. Then by~$B\perp A_2$,~$8\not \in B$.
				\end{enumerate}
				Then by~\refProp{prop:Dside},~$\cs_\cB(8)\subseteq \cs_\cB(d_1)$ and by~\refL{lemma:star}, the equality holds.
				
				Last we claim that $$\cs_\cB(d_1)\subseteq \cs_\cB(w):$$ for any~$B\in\cs_\cB(d_1)$, by~\eqref{eq:cscB8=cscBd12},~$8\in B$. To satisfy~$|B\cap P_2|=|B\cap A_1'|=|B\cap A_2'|=1$ in~\eqref{eq:B'd1}, we have~$w\in B$, otherwise $8\in B$ and~$B\perp A_2$ imply that~$B$ has no other vertex in~$A_2$. But~$A_1'\setminus (\{w\}\cup A_2)$ and~$A_2'\setminus (\{w\}\cup A_2)$ are two disjoint sets in~$A_3$, it is impossible to satisfy~$|B\cap A_1'|=|B\cap A_2'|=1$ and~$B\perp A_3$.
				
				Then by~\refC{cor:xysub}, for the~$\cA$-edge~$\{z_1\}\cup A_1'=\{z_1,w,6,10\}$, 
				\[ (\{z_1\}\cup A_1'\setminus\{ w\})\cup \{d_1\}=\{z_1,d_1,6,10\} \]
				is an edge in~$\cA$, contradictory to the assumption that~$z_1$ is an isolated vertex in~$G$ as in~\eqref{eq:def:G}.
			\end{itemize}
			Therefore we exclude the possibility that~$|E(G)|=2$.
		\end{proof}
		
		\begin{claim}
			$|E(G)|\neq 1$.
		\end{claim}
		\begin{proof}[Proof of the claim]
			Suppose $\{c,d\}$ is the edge in~$G$, and by~\refProp{prop:Dge5} that~$|D|\ge 5$, there are at least three isolated vertices~$z_1,z_2,z_3\in D$.
			By construction, there is a 2-element set~$P\subseteq D^c$ and there are 3-element sets~$A_1',A_2',A_3'\subseteq D^c$ such that
			$\{c,d\}\cup P\in\cA$ and~$\{z_i\}\cup A_i'\in \cA$ for~$i\in [3]$.
			By~\refProp{prop:ABsetstructure} and~\refProp{prop:crosslinear},
			\begin{equation}\label{eq:Ai'Pint}
				A_i'\cap P=\varnothing\qquad\text{and}\qquad
				|A_i'\cap A_j'|\le 1\quad\text{when }i\neq j.
			\end{equation}

			We first observe that for any~$j\in [3]$, there does not exist~$t\in P\cup A_j'$ such that
			\begin{equation}\label{eq:avoid}
				\cs_\cB(z_i)\subseteq \cs_\cB(t) 
			\end{equation}
			for some~$i\neq j$.
			
			Suppose otherwise. If there exists such~$t$ that is in~$A_j'$, then by~\refC{cor:xysub}, $\big((\{z_j\}\cup A_j')\setminus\{t\}\big)\cup \{z_i\}\in\cA$, which implies that~$z_iz_j\in E(G)$ by~\eqref{eq:def:G}, contradicting the assumption that~$z_i,z_j$ are isolated in~$G$; if there exists such~$t$ that is in~$P$, then by~\refC{cor:xysub},~$\big((P\cup \{c,d\})\setminus\{t\}\big)\cup\{z_i\}\in\cA$, which has three vertices in~$D$, contradicting~\refProp{prop:atmost2inD}.

			By~\eqref{eq:Ai'Pint}, we now exclude all the three possible intersection patterns of $A_1',A_2',A_3'$.
			\begin{enumerate}[(i)]
				\item It cannot occur that  $A_1',A_2',A_3'$ share a common vertex~$w$, i.e., $A_1'\cap A_2'\cap A_3'=\{w\}$.
				
				Suppose not.
				In this case, by~\eqref{eq:def:Dc} and~\eqref{eq:Ai'Pint},
				\[
				X:=D^c\setminus(P\cup A_1'\cup A_2'\cup A_3')
				\]
				has $4\times 3-2-(2\times 3+1)=3$ vertices. Then for every~$x\in X$ and~$\cB$-edge~$B\in\cs_\cB(x)$,~$w\in B$, otherwise by orthogonality the intersections of~$B$ with the four~$\cA$-edges
				\[
				P\cup\{c,d\},\quad A_1'\cup \{z_1\},\quad A_2'\cup\{z_2\},\quad A_3'\cup\{z_3\}
				\]
				would be four distinct vertices, in addition to~$x$, contradicting its uniformity four assumption.
				Therefore for every~$x\in X$,~$\cs_\cB(x)\subseteq \cs_\cB(w)$ and then by~\refL{lemma:star},
				\[ \cs_\cB(x)=\cs_\cB(w). \]
				Thus every $\cB$-edge through~$w$ would consequently contain
				\[\{w\}\cup X,\]
				a four-element subset of~$D^c=A_1\cup A_2\cup A_3$, contradictory to the orthogonality condition (\refProp{prop:Dside}).

				\item It cannot occur that $|A_i'\cap A_j'|=1$ for every~$i\neq j$, but~$A_1',A_2',A_3'$ have no common vertex.
				
				Suppose not.
				It is simple to see that in this case, the three triples form a linear triangle: assume~$A_1'\cap A_2'=\{1\},A_2'\cap A_3'=\{2\}$, and~$A_3'\cap A_1'=\{3\}$. Then these intersections are distinct, otherwise the triples have a common vertex, a contradiction. Then for each triple~$A_i'$, besides the two vertices in the two intersections with the other two triples, the third vertex in~$A_i'$ is a distinct vertex, otherwise some two triples intersect at more than one vertex, a contradiction. Therefore we may assume that
				\[ A_1'=134, \quad A_2'=125, \quad A_3'=236  \]
				and all the vertices in the above are distinct.
				On the one hand, for every~$\cB$-edge~$B\in\cs_\cB(z_1)$, by orthogonality,~$B\cap A_1'=\emptyset$. On the other hand, by~\eqref{eq:avoid}, there exists a~$\cB$-edge~$B_1\in\cs_\cB(z_1)$ such that~$2\not\in B_1$. Therefore by~$B_1\cap A_1'=\emptyset$ and $B_1\perp (A_3'\cup \{z_3\})$, we have~$6\in B_1$, and by $B_1\cap A_1'=\emptyset$, $B_1\perp (A_3'\cup\{z_3\})$, and~$B_1\perp (A_2'\cup\{z_2\})$, we have~$5\in B_1$. And by~$B_1\perp (P\cup\{c,d\})$, there exists~$p_1\in B_1\cap P$.
				Therefore
				\[ \{p_1,5,6\}\subseteq B_1.  \]
				By symmetry, there exist~$B_2\in\cs_\cB(z_2)$ and~$B_3\in\cs_\cB(z_3)$ such that for some~$p_2\in P$ and~$p_3\in P$,
				\[\{p_2,4,6 \}\subseteq B_2\quad  \text{and}\quad \{p_3,4,5\}\subseteq B_3.\] 
				But recalling~$D^c=A_1\cup A_2\cup A_3\supseteq (P\cup \{1,2,3,4,5,6\})$ and the orthogonality~\refProp{prop:Dside}, vertices~$4,5,6$ are in distinct~$\cA$-edges~$A_1,A_2,A_3$ (otherwise~$|A_i\cap B_j|\ge 2$ for some $i,j\in [3]$), which forces~$p_1,p_2,p_3$ to lie in distinct members of~$\{A_1,A_2,A_3\}$ (since~$p_1$ should be in the~$A_i$ that does not contain~$5$ or~$6$, otherwise the~$\cA$-edge containing~$p_1$ has two vertices in~$B_1$, a contradiction to the orthogonality. Similarly for~$p_2$ and~$p_3$), a contradiction to~$|P|=2$.

				\item It cannot occur that there exist two triples out of~$A_1',A_2',A_3'$ that are disjoint. 
				
				Suppose not. Without loss of generality, we may assume that~$A_1'\cap A_2'=\emptyset$.
				
				Let
				\begin{equation}\label{eq:def:L}
					L:=D^c\setminus (P\cup A_1'\cup A_2').
				\end{equation}
				Then~$|L|=12-(2+3+3)=4$. By orthogonality, every~$\cB$-edge~$B$ needs three vertices to meet the three disjoint~$\cA$-edges~$P\cup\{c,d\}, A_1'\cup\{z_1\}$, and~$A_2'\cup\{z_2\}$.
				Therefore for every~$B\in\cB$,
				\begin{equation}\label{eq:BLint}
					|B\cap L|\le 1.
				\end{equation}
				Let
				\[ W=A_3'\cap (A_1'\cup A_2') \quad \text{and}\quad X=L\setminus A_3'.  \]
				Then by~\eqref{eq:Ai'Pint},
				\begin{equation}\label{eq:sizeWX}
					|W|\le 2, \quad \text{and}\quad |X|=|L|-(|A_3'|-|W|)=4-(3-|W|)=1+|W|.
				\end{equation}

				Then for every~$x\in X$ and for every~$\cB$-edge~$B\in\cs_\cB(x)$, by orthogonality requirement,~$B$ uses the other three vertices than~$x$ to meet with disjoint~$\cA$-edges~$P\cup\{c,d\}$, $A_1'\cup\{z_1\}$, and~$A_2'\cup \{z_2\}$. While~$B\perp (A_3'\cup\{z_3\})$, therefore the intersection of~$B\cap (A_3'\cup \{z_3\})$, which is of size one, is in~$W$. Therefore
				\begin{equation}\label{eq:BincsBxcapWnonmempty}
					\text{For every~$x\in X$ and~$B\in\cs_\cB(x)$, $B\cap W\neq\emptyset$.}
				\end{equation}
				It also shows that~$W\neq\emptyset$.

				If~$W=\{w\}$, then by~\eqref{eq:sizeWX},~$X=\{x_1,x_2\}$ is of size two, and the above argument implies~$\cs_\cB(x_i)\subseteq \cs_\cB(w)$ for each~$i\in[2]$, and by~\refL{lemma:star}, the equalities hold. But then for any~$\cB$-edge~$B\in\cs_\cB(w)$,~$\{x_1,x_2\}\subseteq B\cap L$, contradicting~\eqref{eq:BLint}.

				Hence~$W=\{w_1,w_2\}$ has size two with~$\{w_i\}= A_i'\cap A_3'$ for each~$i\in [2]$. Then we may assume that~$A_3'=\{w_1,w_2,u\}$,~$X=\{x_1,x_2,x_3\}$ has size 3 by~\eqref{eq:sizeWX}, and~$L=\{u\}\cup X$.

				For every~$\cB$-edge~$B\in\cs_\cB(z_3)$, by orthogonality,~$|(B\setminus\{z_3\})\cap A_i'|=1$ for~$i\in \{1,2\}$,~$|(B\setminus\{z_3\})\cap P|=1$, and~$(B\setminus\{z_3\})\cap A_3'=\emptyset$. In particular,~$B\cap \{w_1,w_2\}=\emptyset$. Therefore
				\begin{equation}\label{eq:linkBz3}
					(B\setminus\{z_3\})\subseteq (P\cup_{i\in[2]}( A_i'\setminus\{w_i\} ) ).  
				\end{equation}
				On the other hand, by~\refProp{prop:Dside},~$B\setminus\{z_3\}$ intersects with~$A_1,A_2,A_3$ each at once, so~$(P\cup_{i\in[2]}( A_i'\setminus\{w_i\} ) )$ intersects with~$A_1,A_2,A_3$ each at least once. But it cannot intersect with some~$A_k$ exactly once, otherwise let~$y$ be the intersecting vertex, then~$(B\setminus\{z_3\})\cap A_k=\{y\}$, and it follows that~$\cs_\cB(z_3)\subseteq \cs_\cB(y)$, which contradicts~\eqref{eq:avoid}.
				Thus for each~$k\in [3]$, noting that $ |P\cup_{i\in[2]}( A_i'\setminus\{w_i\} ) |=6$, we have
				\begin{equation}\label{eq:inttwice}
					\left|\Big(P\cup_{i\in[2]}( A_i'\setminus\{w_i\} )\Big) \cap A_k\right|=2.
				\end{equation}

				Then observe that for every~$x_j\in X\subseteq L$, 
				\begin{equation}\label{eq:xjwi}
					V(\cs_\cB(x_j))\cap W=W,
				\end{equation}
				which together with~\eqref{eq:BincsBxcapWnonmempty} is equivalent to that there is no~$i\in [2]$ such that
				\begin{equation*}
					\cs_\cB(x_j)\subseteq \cs_\cB(w_i).
				\end{equation*}
				Otherwise without loss of generality, suppose~$\cs_\cB(x_1)\subseteq \cs_\cB(w_1)$, then by~\refL{lemma:star}, the equality holds. Then by~\eqref{eq:BLint}, for every~$\cB$-edge~$B\in\cs_{\cB}(x_j)$ with~$j\neq 1$,~$x_1\not\in B$ so~$w_1\not\in B$. But by the argument~\eqref{eq:BincsBxcapWnonmempty} above,~$B$ contains a vertex in~$W$, which must then be~$w_2$. So~$\cs_\cB(x_j)\subseteq \cs_\cB(w_2)$ for each~$j\in \{2,3\}$, and by~\refL{lemma:star}, the equalities hold. It follows that for every~$B\in\cs_\cB(w_2)$,~$\{x_2,x_3\}\subseteq B\cap L$, which contradicts~\eqref{eq:BLint}.
				
				Since~$w_1,w_2\in \cup_{i\in [3]}A_i$, we cannot have~$w_1\in A_i$ and~$w_2\in A_j$ with~$i\neq j$. Otherwise,
				because by~\eqref{eq:xjwi}, for every~$x\in X\subseteq D^c=A_1\cup A_2\cup A_3$, there exist~$B_{x,w_1},B_{x,w_2}\in\cs_\cB(x)$ such that~$\{x,w_1\}\subseteq B_{x,w_1}$ and~$\{x,w_2\}\subseteq B_{x,w_2}$. Then by~\refProp{prop:Dside},~$x$ cannot be in~$A_i\cup A_j$ where~$w_1$ and~$w_2$ are in. Therefore, 
				\[  X=\{x_1,x_2,x_3\}\subseteq A_k  \]
				for~$k\in [3]\setminus\{i,j\}$. But by~\eqref{eq:inttwice} there are two more vertices out of~$X$ contained in~$A_k$, contradicting~$|A_k|=4$.
				Therefore~$w_1,w_2$ are in the same~$A_i$, say~$A_1$. Then by~\eqref{eq:inttwice},
				\[ A_1=\{w_1,w_2\}\cup \left(\Big(P\cup_{i\in [2]} (A_i'\setminus\{w_i\})\Big)\cap A_1   \right). \]
				Then combining with~\eqref{eq:def:L} that
				\[ D^c=L\sqcup (P\cup A_1'\cup A_2'), \]
				it follows that
				\[ D^c\setminus A_1=A_2\cup A_3=  (L\setminus A_1)\sqcup \left(\Big(P\cup A_1'\cup A_2'\Big)\setminus A_1\right)=L\sqcup \left(\Big(P\cup (A_1'\setminus\{w_1\})\cup (A_2'\setminus\{w_2\})\Big)\setminus A_1\right),  \]
				in which~$|L|=4$ and then $\left|\Big(P\cup (A_1'\setminus\{w_1\})\cup (A_2'\setminus\{w_2\})\Big)\setminus A_1\right|=4$.
				By~\refProp{prop:Dside}, every~$\cB$-edge~$B$ has two vertices in~$A_2\cup A_3$, and by~\eqref{eq:BLint} at most one in~$L$, therefore~$B$ has at least one vertex in the 4-set~$\Big(P\cup (A_1'\setminus\{w_1\})\cup (A_2'\setminus\{w_2\})\Big)\setminus A_1$, which means that the 4-set is a cover of~$\cB$, and by the loom property, it is in~$\cA$. But by~\eqref{eq:linkBz3} and~\refProp{prop:Dside}, for every~$B\in\cs_\cB(z_3)$,~$B\setminus\{z_3\}$ has all its three vertices in~$P\cup (A_1'\setminus\{w_1\})\cup (A_2'\setminus\{w_2\})$, and thus by~$B\perp A_1$,~$B\setminus\{z_3\}$ intersects with~$\Big(P\cup (A_1'\setminus\{w_1\})\cup (A_2'\setminus\{w_2\})\Big)\setminus A_1$ at exactly two vertices, contradictory to the orthogonality. 
			\end{enumerate}
			We thus exclude the possibility that~$|E(G)|=1$.
		\end{proof}

		\begin{claim}\label{claim:excludeEG=0}
			$|E(G)|\neq 0$.
		\end{claim}
		\begin{proof}[Proof of the claim]
			Let~$D=\{z_1,\dots, z_{|D|}\}$ be the vertex set of~$G$, each of which is isolated.    By~\refProp{prop:Dge5},~$|D|\ge 5$. 
			For each~$z_i\in D$, by the construction of~$G$ as~\eqref{eq:def:G},~$V(\lk_\cA(z_i))\subseteq D^c$, and
			by~\refProp{prop:Dside},~$V(\lk_\cB(z_i))\subseteq D^c$. By orthogonality, for every~$i\neq j$, ~$B_i'\in\lk_\cB(z_i)$, $A_i'\in\lk_\cA(z_i)$, and~$A_j'\in\lk_\cA(z_j)$,
			\begin{equation}\label{eq:Bi'Aj'}
				|B_i'\cap A_i'|=0\quad \text{and}\quad    |B_i'\cap A_j'|=1.
			\end{equation}
			
			The first observation is that there do not exist~$z_i\in D$ and some~$x\in V(\lk_\cA(z_j))$ with~$j\neq i$ such that
			\begin{equation}\label{eq:difullinu}
				\cs_\cB(z_i)\subseteq \cs_\cB(x).
			\end{equation}
			Suppose not, and assume that~$x\in A'\in\lk_\cA(z_j)$. Then by~\refC{cor:xysub}, $\big((\{z_j\}\cup A')\setminus\{x\}\big)\cup \{z_i\}\in\cA$, which produces an edge~$z_iz_j$ in~$G$ as~\eqref{eq:def:G}, contradictory to the assumption that~$z_i,z_j$ are isolated in~$G$.
			
			The second observation is that for every~$i\neq j$,~$A_j'\in \lk_\cA(z_j)$,
			\begin{equation}\label{eq:lkAzilkAzj}
				|A_j'\cap V(\lk_\cA(z_i))|\le 1.
			\end{equation}
			To see this, suppose not. For every~$B_i'\in\lk_\cB(z_i)$, by orthogonality,~$|B_i'\cap A_j'|=1$ and~$|B_i'\cap V(\lk_\cA(z_i))|=0$. Thus it cannot happen that~$A_j'\subseteq V(\lk_\cA(z_i))$, so~$|A_j'\cap V(\lk_\cA(z_i))|=2$. But then for the vertex~$x\in A_j'\setminus V(\lk_\cA(z_i))$,~$x\in B_i'$ so that~$\cs_\cB(z_i)\subseteq \cs_\cB(x)$ for~$x\in A_j'\subseteq V(\lk_\cA(z_j))$, a contradiction to the observation~\eqref{eq:difullinu}.

			The third observation is that for every~$i$,
			\begin{equation}\label{eq:intempty}
				\cap_{A'\in\lk_\cA(z_i)}A' = \emptyset.
			\end{equation}
			Otherwise, suppose~$x$ is in the common intersection, then for any~$B_i'\in\lk_\cB(z_i)$, by~\eqref{eq:Bi'Aj'},~$x\not\in B_i'$, and we claim that the 4-set~$B_i'\cup\{x\}$ is a cover of~$\cA$: for every~$A\in\cA$, if~$z_i\in A$, i.e.,~$A\in\cs_\cA(z_i)$, we have~$x\in A$; if~$z_i\not\in A$, by orthogonality~$z_i B_i'\perp A$, we have~$A\cap B_i'\neq \emptyset$. Thus by the loom property,~$B_i'\cup\{x\}\in C_4(\cA)=\cB$. But~$B_i'\cup\{x\}\subseteq D^c$, which is contradictory to~\refProp{prop:Dside}.
			
			Then~\eqref{eq:intempty} and~\eqref{eq:Bi'Aj'} imply that for every~$i\neq j$ and~$B_j'\in\lk_\cB(z_j)$,
			\begin{equation}\label{eq:lkBzjlkAzi}
				|B_j'\cap V(\lk_\cA(z_i))|\ge 2.
			\end{equation}
			To see this,~\eqref{eq:Bi'Aj'} implies that the intersection is of size at least one, while if it were one, the single vertex~$x$ in the intersection is the intersecting vertex of~$B_j'$ with every~$A_i'\in\lk_\cA(z_i)$, then~$x\in \cap_{A'\in\lk_\cA(z_i)}A'$, which contradicts~\eqref{eq:intempty}.

			For every~$x\in D^c$, let
			\[ D_\cA(x):= V(\cs_\cA(x))\cap D= \{z_j\in D\mid  x\in V(\lk_\cA(z_j)) \}. \]
			Then for every~$x\in D^c$, 
			\begin{equation}\label{eq:Axatmost3}
				|D_\cA(x)|\le 3.
			\end{equation}
			Suppose not. For some~$x\in D^c$,  without loss of generality, we may assume that there are four distinct vertices~$z_1,z_2,z_3,z_4\in D_\cA(x)$. For each~$i\in [4]$, take~$A_i^*\in\cs_\cA(z_i)$ with~$x\in A_i^*$. Then by~\eqref{eq:lkAzilkAzj},~$A_i^*\setminus\{z_i,x\}$'s are pairwise disjoint. Take~$B\in\cs_\cB(x)$. Then by~\refProp{prop:Dside}, there exists a unique~$z_k\in D\cap B$. Then~$z_k\not\in D_\cA(x)$, otherwise there exists~$A\in\cA$ such that~$\{x,z_k\}\subseteq A\cap B$, a contradiction to the orthogonality. Since~$x\in V(\lk_\cA(z_1))$ and~$1\neq k$, applying~\eqref{eq:difullinu} infers that there exists an edge~$B_k\in\cs_\cB(z_k)$ such that~$x\not\in B_k$. But for every~$i\in [4]$,~\eqref{eq:Bi'Aj'} implies that~$B_k\setminus\{z_k\}$ intersects with each~$A_i^*\setminus\{z_i\}$, and then~$B_k\setminus\{z_k\}$ should intersect with the four pairwise disjoint~$A_i^*\setminus\{z_i,x\}$, a contradiction to~$|B_k\setminus\{z_k\}|=3$.

			Then take an arbitrary~$z_i\in D$ and~$B_i'\in \lk_\cB(z_i)$,
			\begin{align*}
				2(|D|-1)&\stackrel{\text{by }\eqref{eq:lkBzjlkAzi}}{\le} \sum_{1\le j\le |D|:j\neq i}|B_i'\cap V(\lk_\cA(z_j))| \stackrel{\text{by } \eqref{eq:Bi'Aj'}}{=}\sum_{1\le j\le |D|}|B_i'\cap V(\lk_\cA(z_j))|\\
				&= \sum_{1\le j\le |D|}\sum_{x\in B_i'}\mathbf{1}_{\{x\in V(\lk_\cA(z_j)) \}  } =\sum_{x\in B_i'}\sum_{1\le j\le |D|}\mathbf{1}_{\{x\in V(\lk_\cA(z_j)) \}  } =\sum_{x\in B_i'}|D_\cA(x)|\stackrel{\text{by }\eqref{eq:Axatmost3}}{\le } 3\times 3=9. 
			\end{align*}
			It together with~$|D|\ge 5$ implies that 
			$$|D|=5.$$ 
			Furthermore, for~$B_i'=\{x_1,x_2,x_3\}$, the patterns of $\{ |D_\cA(x_1)|, |D_\cA(x_2)|, |D_\cA(x_3)|   \}$ (viewed as a multiset) should then satisfy~\eqref{eq:Axatmost3} and
			\[  2\cdot (5-1)=8\le   |D_\cA(x_1)|+|D_\cA(x_2)|+ |D_\cA(x_3)|\le 9  \]
			and thus can only be
			\begin{equation}\label{eq:patternDA}
				\{2,3,3\} \quad \text{or} \quad\{3,3,3\}.
			\end{equation}
			Since~$V(\cB)=V$, it follows that for every~$x\in D^c$,
			\begin{equation}\label{eq:DAxrange}
				2\le |D_\cA(x)|\le 3.
			\end{equation}

			Let
			\[T:=\{x\in D^c\mid  |D_\cA(x)|=3 \}.  \]
			We claim that~$|T|\ge 5$: otherwise for any~$v\in T$,~$T\setminus\{v\}$ is a cover of~$\cB$ because for every~$z_i\in D$ and~$B_i'\in\lk_\cB(z_i)$,~$B_i'$ contains at least two vertices in~$T$ by the above pattern argument~\eqref{eq:patternDA}. By~\refProp{prop:Dside}, we get a cover of~$\cB$ with size less than 4, a contradiction.
			
			Recalling that~$|D^c|=12$, then
			\begin{equation}\label{eq:sizeofT}
				|T|\ge 5 \quad \text{so} \quad |\{x\in D^c\mid  |D_\cA(x)|=2\}|\le 7.
			\end{equation}

			Take an arbitrary~$t_0\in T$, then~$|D_\cA(t_0)|\ge 3$ and~$|D\setminus D_\cA(t_0)|=2$. Without loss of generality, we may assume that $D_\cA(t_0)=\{z_1,z_2,z_3\}$. For each~$z_i\in D_\cA(t_0)$, take~$\{t_0,a_i,b_i\}\in\lk_\cA(z_i)$. By~\eqref{eq:DAxrange}, the two sets~$D_\cA(a_i)\setminus\{z_i\}$ and~$D_\cA(b_i)\setminus\{z_i\}$ are non-empty, and by~\eqref{eq:lkAzilkAzj}, both sets are contained in~$D\setminus D_\cA(t_0)$  and are disjoint (otherwise $|\{t_0,a_i,b_i\}\cap V(\lk_\cA(z_j))|\ge 2$ for some~$z_j\neq z_i$). Therefore both sets are singletons. As~$z_i$ varies, for~$i\in [3]$, the six 2-sets~$D_\cA(a_i)$ and~$D_\cA(b_i)$ have the form $D_\cA(t_0)\times (D\setminus D_\cA(t_0))$, ignoring the orders.
			
			For~$z_1\in D_\cA(t_0)$, choose~$B_1'\in \lk_\cB(z_1)$, and by~\eqref{eq:patternDA}, we can take~$t_1\in B_1'\cap T$. Then by~\eqref{eq:Bi'Aj'}, $z_1\not\in D_\cA(t_1)$. Thus~$\{z_1,z_2,z_3\}=D_\cA(t_0)\neq D_\cA(t_1)$ and these two 3-sets are contained in the 5-set~$D$.
			Therefore~$|D_\cA(t_1)\cap D_\cA(t_0)|\cdot|D_\cA(t_0)\setminus D_\cA(t_1)|=2$ and similarly as the above argument for~$t_0$, there exist~$a',a''\in D^c\setminus T$ such that~$D_\cA(a')$ and~$D_\cA(a'')$ are distinct 2-sets and each has one vertex in $D_\cA(t_1)\cap D_\cA(t_0)$ and the other in $D_\cA(t_0)\setminus D_\cA(t_1)$. Note that these two 2-sets are distinct from all the six 2-sets~$D_\cA(a_i)$ and~$D_\cA(b_i)$ with~$i\in [3]$ in the above. Therefore~$D^c\setminus T$ has at least $6+2=8$ vertices, a contradiction to~\eqref{eq:sizeofT}.
			Thus we have excluded the possibility that~$|E(G)|=0$.
		\end{proof}
		We have excluded all the possibilities of~$G$.
	\end{proof}
	We get a contradiction when we assume~$\nu(\cA)=3$.
	
	By symmetry between~$\cA$ and~$\cB$, assuming that~$\nu(\cB)=3$ also leads to a contradiction.

	\subsection{\texorpdfstring{If~$\nu(\cA)=2$ or~$\nu(\cB)=2$}{If nu(A)=2 or nu(B)=2}}\label{subsec:nu=2}
	By~\eqref{eq:possiblenuAnuB} and the above arguments, the remaining case to prove~\refT{thm:main4} is when~$\nu(\cA)=2$ or $\nu(\cB)=2$.
	
	By symmetry, we first assume that~$\nu(\cA)=2$. Then by~\refL{lemma:nu>1} and the arguments in~\refS{subsec:nu=3}, 
	\begin{equation}\label{eq:nuB24}
		\nu(\cB)\in\{2,4\}.
	\end{equation}
	In the following, we fix disjoint~$B_1,B_2\in\cB$.
	Since~$\cA\perp\cB$, every~$\cA$-edge intersects with~$B_1$ at one vertex and intersects with~$B_2$ at one vertex.
	Therefore~$(\partial_2(\cA))[B_1\cup B_2]$ is a bipartite graph with two sides~$B_1,B_2$ and~$uv$ is an edge if they are contained in an~$\cA$-edge.
	
	\begin{proposition}\label{prop:extendtopm}
		Every edge of~$(\partial_2(\cA))[B_1\cup B_2]$ is contained in a perfect matching of~$(\partial_2(\cA))[B_1\cup B_2]$.
	\end{proposition}
	\begin{proof}
		Let~$R_\cA=(\partial_2(\cA))[B_1\cup B_2]$.
		A cover of~$R_\cA$ also covers~$\cA$, so~$\tau(R_\cA)\ge \tau(\cA)=4$. Then K\"onig's theorem implies that~$R_\cA$ has a perfect matching. Suppose an edge~$uv$ of~$R_\cA$ is not in any perfect matching, then the matching number of~$R_\cA[(B_1\cup B_2)\setminus \{u,v\}]$ is at most two, and by K\"onig's theorem it has a cover~$C$ of size at most two. So~$C\cup\{u,v\}$ is a cover of~$R_\cA$ and then it is also a cover of~$\cA$, which should have size exactly $4=\tau(\cA)$. Thus~$C\cup\{u,v\}\in C_4(\cA)=\cB$. While~$uv\in E(R_\cA)$ means that there exists an~$\cA$-edge~$A$ such that~$\{u,v\}\subseteq A$, which implies that $\{u,v\}\subseteq A\cap (C\cup\{u,v\})$, a contradiction to the orthogonality between~$\cA$ and~$\cB$.
	\end{proof}

	A \emph{representative 4-tuple of~$\cA$ (with respect to the fixed~$B_1,B_2$)} is a collection~$\cA_4$ of four distinct~$\cA$-edges such that the induced subgraph of the 2-shadow of them on~$B_1\cup B_2$ is a perfect matching.
	
	Let
	\begin{equation}\label{eq:def:W}
		W:=V\setminus (B_1\cup B_2). 
	\end{equation} 
	Then for every~$A\in\cA$,
	\begin{equation}\label{eq:AcapB1B2W=2}
		|A\cap (B_1\cup B_2)|=|A\cap W|=2.
	\end{equation}

	Given a representative 4-tuple~$\cA_4$ of~$\cA$, for~$v\in V$, let
	\begin{equation}\label{eq:def:aw}
		a_v= a_v(\cA_4)=|\{A\in\cA_4: v\in A\}|=\sum_{A\in \cA_4}\mathbf{1}_{\{v\in A \}  }. 
	\end{equation}
	
	\begin{proposition}\label{prop:propertyofaw}
		For any representative 4-tuple~$\cA_4$ of~$\cA$, it holds that for any~$B\in\cB$,
		\begin{equation}\label{eq:sumaw}
			\sum_{w\in B\cap W}a_w=|B\cap W| \quad \text{and}\quad \sum_{w\in W}a_w=8.
		\end{equation}
		Furthermore, for any~$w\in W$, there exists a representative 4-tuple~$\cA_4^*$ of~$\cA$ such that~$a_w(\cA_4^*)>0$.
	\end{proposition}
	\begin{proof}
		For any~$B\in\cB$, by orthogonality, we have
		\begin{equation}\label{eq:sumA4capB}
			\sum_{A\in\cA_4}|A\cap B|=\sum_{A\in\cA_4}1=4=|B|. 
		\end{equation}
		On the other hand, by~\eqref{eq:def:W} it holds that
		\begin{equation}\label{eq:reA4capB}
			\sum_{A\in\cA_4}|A\cap B|=\sum_{A\in\cA_4}|A\cap B\cap (B_1\cup B_2)|+ \sum_{A\in\cA_4}|A\cap B\cap W|.
		\end{equation}
		Since~$(\partial_2(\cA_4))[B_1\cup B_2]$ is a perfect matching, the first term on the RHS of~\eqref{eq:reA4capB} is equal to~$|B\cap (B_1\cup B_2)|$. Therefore
		\begin{equation}\label{eq:|B|secondrep}
			\sum_{A\in\cA_4}|A\cap B|=|B|= |B\cap (B_1\cup B_2)|+ \sum_{A\in\cA_4}|A\cap B\cap W|.
		\end{equation}
		
		By~\eqref{eq:def:W} we also have
		$$|B|=|B\cap (B_1\cup B_2)|+|B\cap W|.$$ 
		Combining this with~\eqref{eq:|B|secondrep}, it follows that
		\begin{equation}\label{eq:BcapWsecondrep}
			\sum_{A\in\cA_4}|A\cap B\cap W| =|B\cap W|.
		\end{equation}
		On the other hand,
		\[  \sum_{w\in B\cap W}a_w=\sum_{w\in B\cap W}\sum_{A\in\cA_4}\mathbf{1}_{\{  w\in A   \} } =\sum_{A\in\cA_4}\sum_{w\in B\cap W}\mathbf{1}_{\{  w\in A   \} }=\sum_{A\in\cA_4}|A\cap B\cap W| \stackrel{\text{by~\eqref{eq:BcapWsecondrep}}}{=}|B\cap W|, \]
		which proves the first equality in~\eqref{eq:sumaw}. 
		
		For the second equality in~\eqref{eq:sumaw}, a double-counting argument implies that
		\[ \sum_{w\in W}a_w=\sum_{w\in W}\sum_{A\in\cA_4}\mathbf{1}_{ \{w\in A \}  }=\sum_{A\in\cA_4}|W\cap A|\stackrel{\text{by~\eqref{eq:AcapB1B2W=2}}}{=}4\times 2=8.  \]

		For any $w\in W\subseteq V=V(\cA)$, there exists an~$\cA$-edge~$A$ containing~$w$. By~\refProp{prop:extendtopm},~$A\cap (B_1\cup B_2)$ can be extended to a perfect matching in~$(\partial_2(\cA))[B_1\cup B_2]$. As that perfect matching is in the 2-shadow of~$\cA$, they can be extended to a representative 4-tuple~$\cA_4^*$ of~$\cA$ such that~$A\in \cA_4^*$ and then $a_w(\cA_4^*)\ge 1>0$.
	\end{proof}

	\begin{proposition}\label{prop:|V|ge16}
		$|V|\ge 16$.
	\end{proposition}
	\begin{proof}
		If~$\nu(\cB)=4$, then we have proved the result. Therefore in the following we assume that~$\nu(\cB)=2$.
		Let~$G=(\partial_2\cA)[W]$. Then a cover of~$G$ is a cover of~$\cA$.  Therefore~$\tau(G)\ge\tau(\cA)=4$. Suppose there exists a cover~$C$ of~$G$ of size 4, then~$C\in C_4(\cA)=\cB$. While~$C\subseteq W= V\setminus (B_1\cup B_2)$, which is disjoint from~$B_1,B_2$, a contradiction to~$\nu(\cB)=2$. Therefore~$\tau(G)\ge 5$. 
		
		Suppose~$|V|\le 15$ so~$|W|\le 15-4\cdot 2=7$.
		Then the independence number~$\alpha(G)=|W|-\tau(G)\le 2$. By orthogonality, for every~$B\in\cB$, no pair in $B\cap W$ belongs to~$\partial_2(\cA)$, therefore~$B\cap W$ is an independent set of~$G$, which implies that~$|B\cap W|\le 2$.
		Then consider the graph~$H$ on~$W$ whose edge set is~$\{B\cap W: |B\cap W|=2, B\in\cB\}$. 
		We call a vertex~$w\in W$ \emph{special} if~$\{w\}=W\cap B$ for some~$B\in\cs_\cB(w)$.

		For the fixed disjoint~$\cB$-edges~$B_1$ and~$B_2$, note that the structure of~$W,G,H$ and whether~$w\in W$ is special only depend on~$(\cA,\cB)$ and do not depend on the choice of a representative~$4$-tuple of~$\cA$.
		
		Given a representative 4-tuple~$\cA_4$ of~$\cA$, for a vertex~$w$ that is an isolated vertex in~$H$ or is a special vertex, there exists~$B\in\cs_\cB(w)$ with~$B\cap W=\{w\}$, by~\eqref{eq:sumaw}, we have~$a_w(\cA_4)=1$, and for an edge~$uv$ of~$H$, by the construction of~$H$, there exists~$B\in\cB$ with~$\{u,v\}=B\cap W$, therefore by~\eqref{eq:sumaw}, $a_u+a_v=2$.
		Therefore for a path~$w_1w_2\dots w_k$ in~$H$, the values~$a_{w_i}$ alternate between~$t$ and~$2-t$ for~$t=a_{w_1}\in\mathbb{Z}_{\ge 0}$. In particular, for an odd cycle, it follows that $t=2-t$ so~$t=1$, and the $a$-value of any vertex in the same connected component of~$H$ as the odd cycle is 1. Therefore for any connected component~$C$ that is an isolated vertex or contains a special vertex or is non-bipartite (which contains an odd cycle), for every~$w\in C$,~$a_w=1$,
		which implies that
		\begin{equation}\label{eq:sumawC}
			\sum_{w\in C}a_w=|C|.
		\end{equation}
		For a bipartite connected component that is balanced, i.e., the two sides~$X,Y$ have equal size $|X|=|Y|$, assume~$X=\{x_1,\dots, x_k\}$ and~$Y=\{y_1,\dots, y_k \}$. Then
		\begin{equation}\label{eq:sumawbb}
			\sum_{w\in X\cup Y}a_w=|X|+|Y|.
		\end{equation}
		To see this, for any~$i,j\in [k]$, there exist a path of even length connecting~$x_i$ and~$x_j$ and a path of odd length connecting~$x_i$ and~$y_j$, therefore by the above argument,~$a_{x_i}=t$ for every~$i\in[k]$ and~$a_{y_j}=2-t$ for every~$j\in [k]$. Therefore $\sum_{w\in X\cup Y}a_w=t|X|+(2-t)|Y|=|X|+|Y|$.

		If there exists a degree one non-special vertex~$x$ in~$H$, let~$y$ be its neighbor in~$H$. By definition of a non-special vertex and the definition of~$H$, we have
		\[\cs_\cB(x)\subseteq \cs_\cB(y) \]
		and~\refL{lemma:star} implies that the equality holds. So any connected component containing a degree one non-special vertex is a single edge.
		Therefore for a non-trivial (with at least one edge) bipartite connected component~$C$ that contains no special vertex and is not balanced, we must have~$|C|\ge 2+3=5$ as all of its vertices have degree at least two.
		
		We claim that~$H$ has a non-trivial bipartite connected component that contains no special vertex and is not balanced, otherwise by~\eqref{eq:sumawC}--\eqref{eq:sumawbb},
		\[ \sum_{w\in W}a_w =|W|\le 7, \]
		while by~\eqref{eq:sumaw}, $\sum_{w\in W}a_w=8$, a contradiction.
		Since~$|W|\le 7$ and such a component has at least~$5$ vertices,~$H$ can have at most one such connected component~$C$ and we name its two sides by~$X$ and~$Y$ with~$|X|>|Y|$.
		By the similar argument for the balanced bipartite case, for every~$x\in X$ we have~$a_x=t$ and for every~$y\in Y$, we have~$a_{y}=2-t$.
		By~\eqref{eq:sumawC}--\eqref{eq:sumawbb}, $\sum_{w\in W\setminus C}a_w=|W|-|C|$. Since~$|W|<8$, to satisfy~\eqref{eq:sumaw} that~$\sum_{w\in W}a_w=8>|W|$, we must have~$\sum_{w\in C=X\cup Y}a_w>|C|$. Therefore~$t=2$ (for~$t\in\{0,1\}$, we have~$\sum_{w\in X\cup Y}a_w\le |X|+|Y|=|C|$).
		So~$a_y=0$ for every~$y\in Y$ and~$|Y|\ge 2$. Since the structure of~$H$ depends only on~$(\cA,\cB)$ and does not depend on the choice of the representative 4-tuple~$\cA_4$ of~$\cA$, it follows that for any representative 4-tuple~$\cA_4$ of~$\cA$,
		\[  a_y(\cA_4)=0 \]
		for every~$y$ in the non-empty set~$Y$. It is a contradiction to~\refProp{prop:propertyofaw}.
	\end{proof}

	The following result states that for~$\cH\in\{\cA,\cB\}$, if we can show~$|V|=16$ and find eight $\cH$-edges such that every vertex of~$V$ is in exactly two of them, then~$\nu^*(\cH)=4$.
	
	\begin{lemma}\label{lemma:fractionalmatching4}
		For a hypergraph~$\cH$ with~$\tau(\cH)=4$ and~$|V(\cH)|=16$, if there are eight $\cH$-edges such that every vertex of~$V(\cH)$ is in exactly two of them, then \[ \nu^*(\cH)=4. \]
	\end{lemma}
	\begin{proof}
		For each of the eight edges, we put weight 1/2, and we put weight 0 on the remaining edges. It forms a fractional matching of total weight $8\cdot\frac{1}{2}=4$. Therefore~$4\le \nu^*(\cH)=\tau^*(\cH)\le \tau(\cH)=4$.
	\end{proof}

	Let
	\begin{equation}\label{eq:def:Gamma}
		\Gamma_\cA:=\max_{A_1,A_2,A_3,A_4\in\cA}|\cup_{1\le i\le 4} A_i|
	\end{equation}
	be the maximum size of the union of four (distinct)~$\cA$-edges. Similarly we define~$\Gamma_\cB$ as the maximum size of the union of four~$\cB$-edges. 
	
	In the following, we shall distinguish between the values of~$\Gamma$. Note that when~$\nu(\cA)=2$, we have~$\Gamma_\cA\le 14$. ($\Gamma=16$ implies~$\nu=4$, and~$\Gamma=15$ implies there are three disjoint edges and the fourth edge shares one vertex with one of the three edges, so~$\nu=3$.)

	From now on, as a convention, 
	for any four~$\cA$-edges~$A_1,\dots,A_4$, 
	we set
	\begin{equation}\label{eq:def:D}
		D:=D(A_1,A_2,A_3,A_4)=V\setminus \cup_{1\le i\le 4}A_i.
	\end{equation}

	\begin{itemize}
		\item We shall first deal with the case that~$\Gamma_\cA=14$.
		
		In the proof of this case, we do not use the concept of representative 4-tuple of~$\cA$.
		We shall prove that $|V|=16$ (see~\refProp{prop:|V|=16}) and find three disjoint $\cB$-edges (see~\refProp{prop:threedisjointBedges}), which together with~\eqref{eq:nuB24} implies that~$\nu(\cB)=4$. Then  we shall find eight~$\cA$-edges such that every vertex of~$V$ is in exactly two of them (see~\refProp{prop:keyeightAedges}). Then \refL{lemma:fractionalmatching4} proves that~$\nu^*(\cA)=4$. This completes the proof of~\refT{thm:main4} in the case~$\Gamma_\cA=14$, and after we exclude all the other possible values of~$\Gamma_\cA$, this also proves the second part of~\refT{thm:main4} when~$\nu(\cA)<4$ and~$\nu(\cB)=4$ as we promised in~\refS{subsec:nu=4}.

		We start with the following structural results.
		\begin{proposition}\label{prop:fourAedges}
			Suppose~$\Gamma_\cA=14$ and let~$A_1,A_2,A_3,A_4$ be four~$\cA$-edges whose union has size 14.
			Then after relabelling the indices of these four edges if needed,
			\begin{equation}\label{eq:Aiform}
				A_1=xP,\quad A_2=xQ,\quad A_3=yR,\quad A_4=yS,
			\end{equation}
			where~$P,Q,R,S$ are disjoint subsets of~$V$ (each of size 3) and~$x,y$ are distinct vertices in~$V\setminus (P\cup Q\cup R\cup S)$. Then $\cup_{1\le i\le 4}A_i=\{x,y\}\cup P\cup Q\cup R\cup S$.
			Furthermore, for~$D=D(A_1,A_2,A_3,A_4)$ as in~\eqref{eq:def:D}, we have $D=V\setminus (\{x,y\}\cup P\cup Q\cup R\cup S)$ and
			$$|D|\ge 2.$$ 
			$\cB$ can be partitioned into the following four subsets:
			\begin{equation}\label{eq:typeofB}
				\begin{split}
					\cB_0&=\{ pqrs\in \cB\mid p\in P, q\in Q,r\in R,s\in S  \},\\
					\cB_x&=\{xdrs\in\cB\mid d\in D, r\in R, s\in S  \},\\
					\cB_y&=\{ydpq\in\cB\mid d\in D, p\in P,q\in Q \},\\
					\cB_{xy}&=\{xyd_1d_2\in \cB\mid d_1,d_2\in D,d_1\neq d_2 \},
				\end{split}
			\end{equation}
			with
			\begin{equation}\label{eq:tauB0}
				\tau(\cB_0)\ge 2.
			\end{equation}
			Let
			\begin{equation}\label{eq:def:U}
				U:=P\cup Q\cup R\cup S = V\setminus(\{x,y\}\cup D).
			\end{equation}
			For any~$u\in U$,
			\begin{equation}\label{eq:csB0u}
				\cs_{\cB_0}(u)\neq\emptyset.
			\end{equation}
			For any~$d\in D$,
			\begin{equation}\label{eq:csBxdcsByd}
				\cs_{\cB_x}(d)\neq\emptyset\quad \text{and}\quad \cs_{\cB_y}(d)\neq\emptyset.
			\end{equation}
			For any~$d\in D$ and~$A\in\cs_\cA(d)$,
			\begin{equation}\label{eq:csAdxy}
				\{x,y\}\cap A=\emptyset.
			\end{equation}
		\end{proposition}
		\begin{proof}
			For each~$v\in \cup_{1\le i\le 4}A_i=:K$, let~$\alpha_v=\sum_{1\le i\le 4}\mathbf{1}_{\{v\in A_i\}}$. Then
			\begin{equation}\label{eq:GammaA14}
				\sum_{v\in K}(\alpha_v-1)=16-14=2. 
			\end{equation}
			Since~$\alpha_v-1\in\mathbb{Z}_{\ge 0}$, either there is one vertex belonging to three edges of~$A_1,\dots,A_4$, or two vertices each belong to a pair of edges. In the latter case, the two index sets of the pairs of edges must be disjoint, since otherwise, say~$v_1\in A_1\cap A_2$, and~$v_2\in A_1\cap A_2$ or~$v_2\in A_1\cap A_3$, then~$A_2,A_3,A_4$ are disjoint, contradictory to~$\nu(\cA)=2$. This case gives~\eqref{eq:Aiform}. In the former case, we may assume that the four~$\cA$-edges have the form~$xP_*,xQ_*,xR_*,A_*$ where~$P_*,Q_*,R_*,A_*$ are disjoint. By~\refProp{prop:|V|ge16}, there exists~$d\in V\setminus K$. To cover the four~$\cA$-edges, every~$B\in\cs_\cB(d)$ contains~$x$ (since~$|B\setminus\{d\}|=3$), so~$\cs_\cB(d)\subseteq \cs_\cB(x)$. Then by~\refC{cor:xysub},~$(xP_*\setminus\{x\})\cup\{d\}=dP_*\in\cA$, which is disjoint from~$xQ_*$ and~$A_*$, a contradiction to~$\nu(\cA)=2$.

			By~\refProp{prop:|V|ge16},~$|D|=|V|-|K|\ge 16-14=2$.
			By the orthogonality between~$\cA$ and~$\cB$, the~$\cB$-edges can be categorized into the types in~\eqref{eq:typeofB} by distinguishing whether~$x$ or~$y$ is in a~$\cB$-edge. For~\eqref{eq:tauB0}, suppose~$C$ covers~$\cB_0$ and~$|C|\le 1$. Then~$xyC$ covers~$\cB$, a contradiction to~$\tau(\cB)=4$. 
			
			For~\eqref{eq:csB0u}, suppose for some~$u\in P\cup Q\cup R\cup S$,~$\cs_{\cB_0}(u)= \emptyset$. By symmetry, we may assume that~$u\in P$. Then by~\eqref{eq:typeofB},~$\cs_\cB(u)\subseteq \cs_\cB(y)$. Therefore by~\refC{cor:xysub},~$(yR\setminus\{y\})\cup\{u\}=uR\in\cA$, which is disjoint from~$yS=A_4$ and~$xQ=A_2$, a contradiction to~$\nu(\cA)=2$.

			For~\eqref{eq:csBxdcsByd}, without loss of generality, suppose for some~$d\in D$,~$\cs_{\cB_x}(d)=\emptyset$. Then by~\eqref{eq:typeofB},~$\cs_{\cB}(d)\subseteq\cs_{\cB}(y)$. Then by~\refC{cor:xysub},~$(yR\setminus \{y\})\cup\{d\}=dR\in\cA$, which is disjoint from~$xP=A_1,yS=A_4$, a contradiction to~$\nu(\cA)=2$.
			
			For~\eqref{eq:csAdxy}, without loss of generality, suppose for some~$d\in D$ and~$A\in\cs_\cA(d)$,~$x\in A$. By~\eqref{eq:csBxdcsByd}, there exists a~$\cB_x$-edge of the form~$xdrs$. Then~$xd\subseteq  xdrs\cap A$, a contradiction to the orthogonality.
		\end{proof}

		\begin{proposition}\label{prop:pedal}
			With the notation of~\refProp{prop:fourAedges}, the following hold:
			\begin{enumerate}[(a)]
				\item \label{eq:onepedal} For every~$d\in D$ and~$A'\in\lk_\cA(d)$ with~$A'\subseteq V\setminus D$,~$A'$ is contained in~$U$ and  intersects with three sets of~$P,Q,R,S$. 
				\item  \label{eq:twopedals} For distinct~$d_1,d_2\in D$, for any~$A'_1\in\lk_\cA(d_1)$ and~$A_2'\in\lk_\cA(d_2)$ such that~$A_1',A_2'\subseteq U$, 
				\begin{equation*}
					A_1'\cap A_2'=\emptyset.
				\end{equation*}
			\end{enumerate}
		\end{proposition}
		\begin{proof}
			For any~$d_1\in D$ and~$A_1'\in\lk_\cA(d_1)$ with~$A_1'\subseteq V\setminus D$, by~\eqref{eq:csBxdcsByd},~$\cs_{\cB_x}(d_1)$ and~$\cs_{\cB_y}(d_1)$ are non-empty. Then by orthogonality, since~$d_1$ is already in the~$\cA$-edge~$d_1A_1'$, then~$x,y\not\in A_1'$. Thus~$A_1'\subseteq V\setminus (D\cup\{x,y\})=U$.
			Since~$|D|\ge 2$, there exists~$d_2\in D$ and~$d_2\neq d_1$.
			By~\eqref{eq:csBxdcsByd}, there exist~$xd_2rs\in \cs_{\cB_x}(d_2)$ and~$yd_2pq\in\cs_{\cB_y}(d_2)$. By orthogonality, for~$d_1A_1'\in\cA$ to intersect with these two $\cB$-edges, we have
			\[ A_1'\cap(P\cup Q)\neq\emptyset \quad \text{and}\quad A_1'\cap (R\cup S)\neq\emptyset. \]
			Suppose~$A_1'$ only intersects with two of~$P,Q,R,S$, say~$P$ and~$R$. Then~$xQ,yS$ and~$d_1A_1'$ are three disjoint~$\cA$-edges, a contradiction to~$\nu(\cA)=2$.
			Therefore we have proved~\eqref{eq:onepedal}.
			
			To prove~\eqref{eq:twopedals}, for any distinct~$d_1,d_2\in D$ and~$A_i'\in \lk_\cA(d_i)$ with~$A_i'\subseteq U$ for~$i\in [2]$, suppose~$z\in A_1'\cap A_2'$. Without loss of generality, we may assume that~$z\in R$.

			By~\eqref{eq:csBxdcsByd}, take one edge in~$\cs_{\cB_x}(d_2)$ of the form $xd_2rs$. It already intersects with the~$
			\cA$-edge~$d_2A_2'$ at~$d_2$, therefore~$rs\cap A_2'=\emptyset$. In particular,~$r\neq z$.
			On the other hand, the~$\cB$-edge~$xd_2rs$ intersects with the~$\cA$-edge~$d_1A_1'$ at one vertex and~$(xd_2rs)\cap (d_1A_1')=\{r,s\}\cap A_1'$. Then by part~\eqref{eq:onepedal} of the proposition, since~$z\in R\cap A_1'$, thus the $R$-vertex~$r$, which is not equal to~$z$, is not in~$A_1'$, and the only possibility is~$s\in A_1'$.
			Call this vertex~$s_{d_1}\in S$. 
			Since the~$\cB$-edge~$xd_2rs_{d_1}$ already contains~$d_2$, therefore in the~$\cA$-edge~$d_2A_2'$,~$s_{d_1}\not\in A_2'$.
			By symmetry, taking a~$\cB$-edge in~$\cs_{\cB_x}(d_1)$ forces that there exists~$s_{d_2}\in S\cap A_2'$. It follows that~$s_{d_1}\neq s_{d_2}$, and we may assume that the 3-set
			\[ S=\{s_{d_1},s_{d_2},s_0\}. \]
			By~\eqref{eq:typeofB}, every~$\cB$-edge~$B$ containing~$z\in R$ contains a vertex~$s\in S$. Such an edge~$B$ already intersects with the~$\cA$-edge~$d_1A_1'$ at~$z$ and intersects with the~$\cA$-edge~$d_2A_2'$ at~$z$, therefore~$B$ contains neither~$s_{d_1}\in A_1'$ nor~$s_{d_2}\in A_2'$. Therefore the only~$S$-vertex~$B$ can contain is~$s_0$. Therefore
			\[ \cs_{\cB}(z)\subseteq \cs_\cB(s_0). \]
			Then by~\refC{cor:xysub},~$(d_1A_1'\setminus \{z\})\cup \{s_0\}\in\cA$. Furthermore, by part~\eqref{eq:onepedal} of the proposition, this~$\cA$-edge does not intersect with~$R$.
			Since~$A_1'$ contains one vertex~$z$ in~$R$, one vertex~$s_{d_1}$ in~$S$, it must miss one of~$P$ and~$Q$, say~$A_1'\cap P=\emptyset$.
			Then~$(d_1A_1'\setminus \{z\})\cup \{s_0\}$,~$xP$,~$yR$ are three disjoint~$\cA$-edges, a contradiction to~$\nu(\cA)=2$.
			Therefore~$A_1'\cap A_2'=\emptyset$ and we complete the proof of the second part.
		\end{proof}

		\begin{proposition}\label{prop:|V|=16}
			As the notation in~\refProp{prop:fourAedges}, $|D|=2$ and then~$|V|=16$.
		\end{proposition}
		\begin{proof}
			We already proved~$|D|\ge 2$. Suppose~$|D|\ge 3$. Using the notation in~\refProp{prop:fourAedges}, first we claim that
			\[ \cB_{xy}=\emptyset. \]
			Otherwise, suppose~$xyd_1d_2\in \cB$ with~$d_1,d_2\in D$. 
			Then~$\tau(\cB_0)\ge 3$, otherwise by~\eqref{eq:tauB0}, a cover~$C$ of~$\cB_0$ together with~$xy$ forms a cover of~$\cB$, which is of size 4 and thus is in~$C_4(\cB)=\cA$. But the intersection of this~$\cA$-edge with~$xyd_1d_2\in\cB$ is~$xy$, a contradiction to the orthogonality. 
			For~$d_3\in D\setminus\{d_1,d_2\}$, since any~$\cA$-edge~$A\in \cs_\cA(d_3)$ is a cover of~$\cB\supseteq \cB_0$, $\tau(\cB_0)\ge 3$,~$V(\cB_0)\subseteq P\cup Q\cup R\cup S=U$, and~$|A\setminus\{d_3\}|=3$, then~$A\setminus\{d_3\}\subseteq U$. Then this~$A$ does not intersect with~$xyd_1d_2\in\cB$, a contradiction.
			
			By~\eqref{eq:csB0u},
			\[ V(\cB_0)=U. \]
			
			Next we claim that for any~$d\in D$ and~$A\in\cs_\cA(d)$, 
			$$|A\cap D|=1.$$ 
			For every~$d\in D$ and~$A\in\cs_\cA(d)$, since~$A\setminus D$ is a cover of~$\cB_0$, by~\eqref{eq:tauB0}, we have~$|A\setminus D|\ge 2$, so~$|A\cap D|\le 2$. Suppose the equality holds, then we may assume that
			$$A=d_1d_2C,$$ 
			where~$d_1,d_2$ are two distinct vertices in~$D$ and~$C\subseteq U=V(\cB_0)$ must be a cover of~$\cB_0$ of size 2. Then by~\eqref{eq:typeofB} and~$\cB_{xy}=\emptyset$,~$xyC\in C_4(\cB)=\cA$. On the other hand, by~\eqref{eq:csBxdcsByd}, for~$d_3\in D\setminus\{d_1,d_2\}$, there exists a~$\cB$-edge~$d_3xrs\in \cs_{\cB_x}(d_3)$. Since~$x$ is already a common vertex of this~$\cB$-edge and the~$\cA$-edge~$xyC$, then~$r,s\not\in C$. But then the intersection of the~$\cB$-edge~$d_3xrs$ with the~$\cA$-edge~$A=d_1d_2C$ is empty, a contradiction to the orthogonality.

			Finally, for distinct~$d_1,d_2,d_3\in D$ and~$A_i\in\cs_\cA(d_i)$ for~$i\in [3]$, the above claim together with~\eqref{eq:twopedals} in~\refProp{prop:pedal} implies that these three~$\cA$-edges are disjoint, a contradiction to~$\nu(\cA)=2$.
		\end{proof}
		
		As the notation in~\refProp{prop:fourAedges}, for~$d\in D$, let
		\begin{equation}\label{eq:def:Gz}
			G_x(d)=\{rs:xdrs\in \cB_x   \},\; G_y(d)=\{pq:ydpq\in\cB_y   \},\; G_x=\cup_{d\in D}G_x(d),\;\text{and}\; G_y=\cup_{d\in D}G_y(d).
		\end{equation}
		Then by~\eqref{eq:csBxdcsByd},
		\begin{equation}\label{eq:GxGynonempty}
			G_x(d)\neq \emptyset\quad \text{and}\quad G_y(d)\neq\emptyset.
		\end{equation}
		\begin{proposition}\label{prop:xyd1d2inB}
			As the notation in~\refProp{prop:fourAedges},   write~$D=\{d_1,d_2\}$. The set~$xyd_1d_2$ is an edge of~$\cB$.
		\end{proposition}
		\begin{proof}
			Let~$K=xyd_1d_2$, since~$C_4(\cA)=\cB$, we only need to prove~$K$ covers~$\cA$. Suppose not, then there exists~$A_*\in\cA$ such that
			\begin{equation}\label{eq:KcapA*}
				K\cap A_*=\emptyset.
			\end{equation}
			Then~$A_*\subseteq V\setminus K=P\cup Q\cup R\cup S=U$. Since~$A_*$ is a cover of~$\cB$ and by~\eqref{eq:typeofB}~$V(\cB_{xy})\subseteq K$, then 
			$$\cB_{xy}=\emptyset.$$
			Since~$A_*\cap xyd_1d_2=\emptyset$ and~$A_*$ is a cover of~$\cB\supseteq \cB_x\cup \cB_y$, then
			\begin{equation}\label{eq:A*coversGxGy}
				\text{$A_*\cap V(G_x\cup G_y)$ is a cover of $G_x\cup G_y$,}
			\end{equation}
			where~$G_x$ and $G_y$ are as~\eqref{eq:def:Gz}.
			Furthermore,
			\begin{equation}\label{eq:tauGxtauGy}
				\min\Big( \tau(G_x),\; \tau(G_y)\Big)\ge 2. 
			\end{equation}
			Otherwise, say~$u\in U$ is a cover of~$G_x$. Since~$\cs_\cB(x)=\cs_{\cB_x\cup \cB_{xy}}(x)=\cs_{\cB_x}(x)$, we have~$\cs_\cB(x)\subseteq \cs_\cB(u)$ and~\refL{lemma:star} implies that the equality holds. But by~\eqref{eq:csB0u}, there exists a~$\cB_0$-edge containing~$u$, which does not contain~$x$ by~\eqref{eq:typeofB}, a contradiction.
			
			Take~$T_1\in G_x(d_1)$ and~$T_2\in G_y(d_2)$. Then~$xd_1T_1$ and~$yd_2T_2$ are disjoint~$\cB$-edges. Since each~$\cA$-edge~$A$ intersects with each of these two~$\cB$-edges once, for~$T=T_1\cup T_2\subseteq U$, we have
			\begin{equation}\label{eq:Aintersect2B}
				|A\cap ( xd_1T_1\cup yd_2T_2   )|=|A\cap K|+|A\cap T|=2.   
			\end{equation}
			Then for the~$\cA$-edge~$A_*$, since~$A_*\cap K=\emptyset$ as~\eqref{eq:KcapA*}, it gives~$|A_*\cap T|=2$.
			
			Since~$T$ does not satisfy the orthogonality requirement,~$T\not\in\cB=C_4(\cA)$, which means that the 4-set~$T$ does not cover~$\cA$. Therefore there is an~$\cA$-edge~$A_{**}$ such that~$A_{**}\cap T=\emptyset$. Then by~\eqref{eq:Aintersect2B},~$|A_{**}\cap K|=2$.
			By~\eqref{eq:csBxdcsByd},~$\cA\perp \cB_x$, and~$\cA\perp \cB_y$, it cannot happen that~$A_{**}$ has one vertex in~$xy$ and one vertex in~$d_1d_2$. Therefore
			$$\text{$A_{**}=xyU_{**}$ or~$d_1d_2U_{**}$ for~$U_{**}\subseteq U=V\setminus K$}$$
			as~\eqref{eq:def:U}.
			Since~$A_{**}$ is a cover of~$\cB\supseteq\cB_0$ and~$x,y,d_1,d_2\not\in U\supseteq V(\cB_0)$, then~$U_{**}$ is a cover of~$\cB_0$, so
			$$C_2(\cB_0)\neq\emptyset.$$ 
			On the other hand, by~\eqref{eq:typeofB} for any~$C\in C_2(\cB_0)$, 
			\begin{equation}\label{eq:2coverofB0}
				\text{both}\quad xyC\quad \text{and}\quad d_1d_2C\quad \text{are in}\quad C_4(\cB)=\cA.
			\end{equation}
			In addition, by orthogonality, each~$\cB_0$-edge meets~$C$ exactly once. By~\eqref{eq:def:Gz},~\eqref{eq:2coverofB0}, and orthogonality,
			\begin{equation}\label{eq:CdoesnotintersectVGxVGy}
				\text{$C$ does not intersect with~$V(G_x)$ or~$V(G_y)$}.
			\end{equation} 
			Otherwise, there are at least two vertices in the intersection of $xyC\in\cA$ with some $xdrs\in\cB_x$ or~$ydpq\in\cB_y$, a contradiction to orthogonality.
			
			Moreover,
			\begin{equation}\label{eq:CformPQorRS}
				\text{$C$ must have one vertex in~$P$ and the other in~$Q$, or have one vertex in~$R$ and the other in~$S$},
			\end{equation}
			otherwise~$xF$ where~$F$ is one of~$P$ and~$Q$ that does not intersect with~$C$,~$yH$ where~$H$ is one of~$R$ and~$S$ that does not intersect with~$C$, and~$d_1d_2C$ are three disjoint~$\cA$-edges, a contradiction to~$\nu(\cA)=2$.

			Next we claim that~$|C_2(\cB_0)|=1$, i.e.,~$U_{**}$ is the unique one.
			Suppose there are distinct~$C_1,C_2\in C_2(\cB_0)$.
			\begin{enumerate}[(i)]
				\item If~$C_1$ and~$C_2$ are disjoint. Since~$V(G_x)\subseteq R\cup S$ and~$V(G_y)\subseteq P\cup Q$ are disjoint, by~\eqref{eq:A*coversGxGy} and~\eqref{eq:CdoesnotintersectVGxVGy},~$A_*\setminus C_i$ is still a cover of~$G_x\cup G_y$ for~$i\in [2]$, which by~\eqref{eq:tauGxtauGy} should have size at least 4. Therefore~$A_*\cap C_i=\emptyset$ for~$i\in [2]$, which together with~\eqref{eq:2coverofB0} and~\eqref{eq:KcapA*} implies that
				$A_*, xyC_1,d_1d_2C_2$ are three disjoint~$\cA$-edges, a contradiction to~$\nu(\cA)=2$.
				\item If $C_1$ and~$C_2$ are intersecting. By symmetry and~\eqref{eq:CformPQorRS}, we may assume that~$C_1=\{p,q\}$ and~$C_2=\{p,q'\}$ for some~$p\in P$ and~$q,q'\in Q$. By~\eqref{eq:csB0u}, there exists a~$\cB$-edge~$B\in\cs_{\cB_0}(q')$. For~$B$ to be covered by~$C_1$, by~\eqref{eq:typeofB} we have~$p\in B$. Therefore~$|B\cap C_2|=2$. But then by~\eqref{eq:2coverofB0},~$B$ meets the~$\cA$-edge~$xyC_2$ at least twice, a contradiction to orthogonality.  
			\end{enumerate}

			By symmetry between~$P\cup Q$ and~$R\cup S$, without loss of generality, we may assume that the only set in~$C_2(\cB_0)$ has the form
			\begin{equation}\label{eq:U**}
				\text{$U_{**}=\{p,q\}$ for some $p\in P$ and $q\in Q$}.
			\end{equation}
			Next we claim that for each~$d_i\in D$, there exists a set~$A_i'\subseteq U$ with~$A_i'\in\lk_\cA(d_i)$. Otherwise, for some~$i$ and every~$A\in\cs_\cA(d_i)$,~$A$ contains two vertices of~$D$ and thus has the form~$d_1d_2C$ for some~$C\subseteq V\setminus D$, which is a cover of~$\cB$. So~$C$ is a cover of~$\cB_0$ and then~$C=U_{**}$. It follows that~$\cs_\cA(d_i)\subseteq \cs_\cA(p)$ and \refL{lemma:star} implies that the equality holds. But by~\eqref{eq:2coverofB0},~$xyU_{**}$ is an~$\cA$-edge which does not contain~$d_i$, a contradiction.
			
			Then we claim that for each~$i\in [2]$ and~$A_i'\in\lk_\cA(d_i)$ with~$A_i'\subseteq U$,
			\begin{equation}\label{eq:Ai'capU**emptyset}
				A_i'\cap U_{**}=\emptyset.
			\end{equation}
			Otherwise, without loss of generality, suppose $$p\in U_{**}\cap A_1'.$$ By~\eqref{eq:csBxdcsByd} and~\eqref{eq:typeofB}, take~$yd_2p'q'\in\cs_{\cB_y}(d_2)$. By~\eqref{eq:CdoesnotintersectVGxVGy}, since~$U_{**}$ does not intersect with~$V(G_y)$, then~$p'\neq p$ and~$q'\neq q$. Furthermore, by~\eqref{eq:onepedal} in~\refProp{prop:pedal},~$A_1'$ intersects with three sets of~$P,Q,R,S$, for the~$\cA$-edge~$d_1A_1'$ to intersect with the~$\cB$-edge~$yd_2p'q'$, since $p\in A_1'$ and~$p\neq p'$, we have 
			$$q'\in A_1'.$$
			On the other hand, by~\eqref{eq:csB0u}, there exists a~$\cB$-edge~$B\in\cs_{\cB_0}(q')$. Since by~\eqref{eq:U**},~$U_{**}\in C_2(\cB_0)$,~$q\in U_{**}$ but $q\not\in B$, then~$p\in B$. But then the~$\cA$-edge~$d_1A_1'$ intersects with~$B$ at~$p$ and~$q'$, a contradiction to the orthogonality.
			
			Then for~$A_i'\in\lk_\cA(d_i)$ with~$A_i'\subseteq U$ and~$i\in [2]$, by~\eqref{eq:2coverofB0},~\eqref{eq:Ai'capU**emptyset}, and~\eqref{eq:twopedals} in~\refProp{prop:pedal},~$xyU_{**},d_1A_1', d_2A_2'$ are three disjoint~$\cA$-edges, a contradiction to~$\nu(\cA)=2$. Therefore we prove that $K=xyd_1d_2$ is a~$\cB$-edge.
		\end{proof}

		\begin{proposition}\label{prop:threedisjointBedges}
			$\nu(\cB)=4$.
		\end{proposition}
		\begin{proof}
			By~\eqref{eq:nuB24}, we only need to find that there are three disjoint~$\cB$-edges.

			By~\refProp{prop:xyd1d2inB}, for $D=\{d_1,d_2\}$, $K=xyd_1d_2$ is a~$\cB$-edge. By~\eqref{eq:typeofB} and~\eqref{eq:csBxdcsByd} of~\refProp{prop:fourAedges}, for each $i\in [2]$, we can choose $\cB$-edges
			\[xd_iX_i\qquad \text{and}\qquad yd_i Y_i,\]
			where $|X_i\cap R|=|X_i\cap S|=1$ and $|Y_i\cap P|=|Y_i\cap Q|=1$.
			
			First, 
			$$X_1\cap X_2=Y_1\cap Y_2=\emptyset.$$
			Indeed, if $u\in X_1\cap X_2$, then every~$A\in\cs_\cA(u)$ already meets both $\{x,d_i\}\cup X_i$ for $i\in [2]$ at~$u$. By orthogonality, $A\cap\{x,d_1,d_2\}=\emptyset$, so~$A$ must contain~$y$ to intersect with~$K\in\cB$ to satisfy the orthogonality. Thus $\cs_\cA(u)\subseteq \cs_\cA(y)$ and~\refL{lemma:star} gives equality, yet one of the~$\cA$-edges $A_3=yR,A_4=yS$ does not contain~$u\in R\cup S$. This proves $X_1\cap X_2=\emptyset$, and the same argument with~$A_1=xP,A_2=xQ$ gives $Y_1\cap Y_2=\emptyset$.
			
			Now $X_1\cup Y_2$ is itself a~$\cB$-edge: this is because the two disjoint $\cB$-edges $xd_1X_1$ and $yd_2Y_2$ have union
			\[K\sqcup(X_1\cup Y_2).\]
			Every $\mathcal A$-edge intersects with this union exactly twice, once in each of the two~$\cB$-edges. Exactly one of these intersections lies in $K$, since $K\in\cB$. Hence every~$\cA$-edge intersects with $X_1\cup Y_2$ exactly once. This 4-set therefore belongs to $C_4(\cA)=\cB$.
			
			Interchanging the indices also gives $X_2\cup Y_1\in\cB$. We have obtained three pairwise disjoint $\cB$-edges
			\[K,\qquad X_1\cup Y_2,\qquad\text{and}\qquad X_2\cup Y_1\]
			as claimed.
		\end{proof}

		\begin{proposition}\label{prop:keyeightAedges}
			There are eight~$\cA$-edges such that every vertex of~$V$ is in exactly two of them.
		\end{proposition}
		\begin{proof}
			By~\refProp{prop:xyd1d2inB}, write~$D=\{d_1,d_2\}$ and~$K=xyd_1d_2$, which is a $\cB$-edge.
			\begin{claim}\label{claim:A'subseteqU}
				For each~$d\in D$ and~$A'\in\lk_\cA(d)$, $A'\subseteq U$.
			\end{claim}
			\begin{proof}[Proof of the claim]
				It follows by the orthogonality between~$\cs_{\cA}(d)$ and~$K\in \cB$ (By~\eqref{eq:def:U}, since~$V\setminus U= \{x,y\}\cup D= K\in\cB$, besides~$d$,~every~$A\in\cs_\cA(d)$ cannot contain another vertex in~$V\setminus U$). 
			\end{proof}
			
			\begin{claim}\label{claim:Gxd1d2}
				For~$G_x$ and~$G_y$ as in~\eqref{eq:def:Gz}, $V(G_z(d_1))\cap V(G_z(d_2))=\emptyset$ for~$z\in \{x,y\}$.
			\end{claim}
			\begin{proof}[Proof of the claim]
				Suppose not. Without loss of generality, we may assume that~$u\in V(G_x(d_1))\cap V(G_x(d_2))$. Then~$u\in R\cup S$. Without loss of generality, we may assume that~$u\in R$. By the definition of~$G_x$ in~\eqref{eq:def:Gz}, there would be a~$\cB_x$ edge~$B_1$ containing~$xd_1u$ and there would be a~$\cB_x$ edge~$B_2$ containing~$xd_2u$. For every~$A\in\cs_\cA(u)$, to satisfy the orthogonality to intersect with~$K$ but avoiding~$x,d_1,d_2$, then~$y\in A$. Therefore~$\cs_\cA(u)\subseteq \cs_\cA(y)$, and by~\refL{lemma:star}, the equality holds. But there is an~$\cA$-edge~$yS$ which does not contain~$u\in R$, a contradiction.
			\end{proof}
			
			By~\eqref{eq:GxGynonempty}, we can choose
			\[p_iq_i\in G_y(d_i),\qquad r_is_i\in G_x(d_i) \qquad \text{for }i\in [2].\]
			\refCl{claim:Gxd1d2} ensures that $p_1\neq p_2,q_1\neq q_2, r_1\neq r_2$, and~$s_1\neq s_2$. Then we may label
			\[P=\{p_1,p_2,p_3\},\]
			and similarly for $Q,R$, and~$S$.
			Consider~$A_1'\in\lk_\cA(d_1)$. By~\refCl{claim:A'subseteqU},~$A_1'\subseteq U$. The $\cA$-edge $d_1A_1'$ already meets the~$\cB$-edges
			\[yd_1p_1q_1\qquad\text{and}\qquad xd_1r_1s_1\]
			at~$d_1$. Therefore
			\begin{equation}\label{eq:oneindexempty}
				A_1'\cap\{p_1,q_1,r_1,s_1\}=\emptyset. 
			\end{equation}
			On the other hand, to meet the~$\cB$-edges
			\[yd_2p_2q_2\qquad \text{and}\qquad xd_2r_2s_2,\]
			it must satisfy
			\begin{equation}\label{eq:twoindex1}
				|A_1'\cap\{p_2,q_2\}|=1\qquad\text{and}\qquad |A_1'\cap\{r_2,s_2\}|=1.
			\end{equation}
			Thus~$A_1'$ has two index-$2$ vertices, one in each of~$P\cup Q$ and~$R\cup S$. The third vertex of~$A_1'$ cannot have index~$1$ by~\eqref{eq:oneindexempty} nor index~$2$ by~\eqref{eq:twoindex1}. Hence the third vertex has index~$3$. Similarly, every~$A_2'\in\lk_\cA(d_2)$ has two index-$1$ vertices and one index-$3$ vertex.
			
			From each~$A'\in\lk_\cA(d_1)$, retain its two index-\(2\) vertices. By~\eqref{eq:twoindex1} these pairs form a bipartite graph~$H_1$ with sides
			\[\{p_2,q_2\}\qquad\text{and}\qquad \{r_2,s_2\}.\]
			If~$H_1$ had no matching of size 2, K\"onig’s theorem would give a cover of~$H_1$ of size one, i.e., a vertex~$u\in U$ contained in every pair. By~\refCl{claim:A'subseteqU} it implies~$\cs_\cA(d_1)\subseteq \cs_\cA(u)$, and~\refL{lemma:star} implies that the equality holds. But one of~$xP,xQ,yR,yS\in\cA$, which contains~$u\in U=P\cup Q\cup R\cup S$, does not contain~$d_1$, a contradiction. 
			Thus by interchanging the labels, we may assume there are~$A_{1,1}',A_{1,2}'\in\lk_\cA(d_1)$ such that~$p_2r_2\subseteq A_{1,1}'$ and~$q_2s_2\subseteq A_{1,2}'$. By~\eqref{eq:onepedal} in~\refProp{prop:pedal}, the third vertex of~$A_{1,1}'$ is an index-$3$ vertex in~$Q\cup S$ and the third vertex of~$A_{1,2}'$ is an index-$3$ vertex in~$P\cup R$. Therefore~$A_{1,1}'\cap A_{1,2}'=\emptyset$. By symmetry, similarly we can prove that there exist disjoint~$A_{2,1}',A_{2,2}'\in\lk_\cA(d_2)$.
			Then by~\eqref{eq:twopedals} of~\refProp{prop:pedal}, $A_{1,1}', A_{1,2}', A_{2,1}', A_{2,2}'$ are mutually disjoint and thus cover $4\times 3=12$ vertices of~$U=P\cup Q\cup R\cup S$, a set of size 12. Therefore each vertex of~$V$ is in exactly two of the eight~$\cA$-edges
			\[ xP,\quad xQ,\quad yR,\quad yS,\quad d_1A_{1,1}',\quad d_1A_{1,2}',\quad d_2A_{2,1}',\quad d_2A_{2,2}', \]
			which completes the proof.
		\end{proof}

		\begin{lemma}\label{lemma:nuA2nuB4thenGammaA14}
			For a $(4,4)$-loom $(\cA,\cB)$ with~$\nu(\cA)=2$ and~$\nu(\cB)=4$, we have~$\Gamma_\cA=14$.
		\end{lemma}
		\begin{proof}
			It is enough to prove that~$\Gamma_\cA\ge 14$, because~$\Gamma_\cA\neq 15$ (otherwise $\nu(\cA)=3$) and~$\Gamma_\cA\neq 16$ (otherwise $\nu(\cA)=4$). Suppose for a contradiction that~$\Gamma_\cA\le 13$.
			Let~$B_1,\dots, B_4$ be four disjoint~$\cB$-edges. By~\eqref{eq:|V|=16whennuB=4},~$|V|=16$.
			For a pair of disjoint~$\cA$-edges~$(X,Y)$, let
			\[ U=U(X,Y):=V\setminus(X\cup Y).  \]
			Then by orthogonality, on~$U$, the multiset consisting of all the pairs of the form~$B\cap U$ for~$B\in\cB$ is a multigraph, which we denote by~$G=G(X,Y)$. For each~$e$ in the multiset~$E(G)$, let~$B_e$ be the~$\cB$-edge such that
			\[ B_e\cap U =e. \]

			\begin{assertion}\label{ass:propertyofthegraphG}
				$G$ has a perfect matching, the independence number $\alpha(G)\le 3$, and~$G$ has an odd cycle.
			\end{assertion}
			\begin{proof}[Proof of the assertion]
				The four pairs $B_1\cap U,\dots, B_4\cap U$ form a perfect matching. Since a cover of~$G$ is a cover of~$\cB$, then~$\tau(G)\ge\tau(\cB)=4$. Furthermore, the equality cannot hold, otherwise a cover~$S$ of~$G$ that is of size 4 is a cover of~$\cB$. Then~$S\in C_4(\cB)=\cA$, which is disjoint from~$X$ and~$Y$,  a contradiction to~$\nu(\cA)=2$. Therefore~$\tau(G)\ge 5$. Since~$\tau(G)+\alpha(G)=|V(G)|=|U|=8$, it follows that~$\alpha(G)\le 3$. For the last part, suppose~$G$ has no odd cycle, then~$G$ is bipartite and thus one side is of size at least~$|U|/2=4$ that is independent, a contradiction to~$\alpha(G)\le 3$.
			\end{proof}

			For any~$F\subseteq G$, let
			\[ O(F)=O(X,Y,F):=\{v\in V\mid |\{e\in E(F):v\in B_e\}| \text{ is odd} \} . \]
			Let~$O_Z(F)=O_Z(X,Y,F):=O(F)\cap Z$ for~$Z\in \{X,Y,U\}$. Note that
			\[  O_U(F)=\{v\in U\mid \deg_F(v) \text{ is odd}  \}. \]
			In particular, if each vertex of~$F$ has even degree, then $O_U(F)=\emptyset$ and
			\begin{equation}\label{eq:OFunionforadimissibleF}
				O(F)=O_X(F)\cup O_Y(F).
			\end{equation}

			\begin{assertion}\label{ass:EFAcapOF}
				For every~$F\subseteq G$ and~$A\in\cA$,
				\[  |E(F)|\equiv |A\cap O(F)| \pmod 2. \]
				In particular, when~$|E(F)|$ is odd, then $|A\cap O(F)|$ is odd.
			\end{assertion}
			\begin{proof}[Proof of the assertion]
				\begin{align*}
					|E(F)|\stackrel{\text{by orthogonality}}{=}\sum_{e\in E(F)}|A\cap B_e|=\sum_{e\in E(F)}\sum_{v\in A}\mathbf{1}_{\{v\in B_e \} }=\sum_{v\in A}\left(\sum_{e\in E(F)}\mathbf{1}_{\{v\in B_e \} }\right)\\
					\equiv \sum_{v\in A\cap O(F)}1=|A\cap O(F)|\pmod 2.
				\end{align*}
			\end{proof}
			
			We call~$F\subseteq G$ \emph{admissible} (with respect to~$(X,Y)$) if~$|E(F)|$ is odd and each vertex of~$F$ has even degree.
			
			\begin{assertion}\label{ass:sizeofOXFOYF}
				For every admissible~$F$,
				\[ |O_X(F)|=|O_Y(F)|=3.  \]
			\end{assertion}
			\begin{proof}[Proof of the assertion]
				By~\refAss{ass:EFAcapOF} and taking~$A\in\{X,Y\}$, it follows that $|O_X(F)|=|X\cap O(F)|, |O_Y(F)|=|Y\cap O(F)|\in \{1,3\}$. 
				
				If $|O_X(F)|=|O_Y(F)|=1$, then by~\eqref{eq:OFunionforadimissibleF}, $|O(F)|=2$ and by~\refAss{ass:EFAcapOF},~$O(F)$ is a cover of~$\cA$ since the intersection of it with every~$\cA$-edge is odd (non-zero). It contradicts~$\tau(\cA)=4$.
				
				If one of $|O_X(F)|$ and~$|O_Y(F)|$, say~$|O_X(F)|$, is 1, and the other is 3, then by a similar argument as above,~$O(F)\in C_4(\cA)=\cB$. But $|Y\cap O(F)|=|O_Y(F)|=3$, a contradiction to the orthogonality.
			\end{proof}
			
			We call a vertex~$p\in X\cup Y$ \emph{active} (with respect to~$(X,Y)$) if there exists~$P\subseteq U=V\setminus (X\cup Y)$ such that~$pP\in\cA$ and we call such~$P$ a \emph{witness} (of~$p$).
			
			\begin{assertion}\label{ass:equivalentconditionforbeingactive}
				$p\in X\cup Y$ is active if and only if $p\in O(F)$ for every admissible~$F$.
			\end{assertion}
			\begin{proof}[Proof of the assertion]
				For~$(\Rightarrow)$, if~$p$ is active, let~$P\subseteq U$ satisfy~$pP\in\cA$. Then by~\refAss{ass:EFAcapOF},~$|pP\cap O(F)|$ is odd for every admissible~$F$. By~\eqref{eq:OFunionforadimissibleF}, $O(F)\subseteq X\cup Y$. While~$pP\cap(X\cup Y)=\{p\}$, it follows that~$pP\cap O(F)=\{p\}$, so~$p\in O(F)$.
				
				For $(\Leftarrow)$, given $p\in X\cup Y$ satisfying that $p\in O(F)$ for every admissible~$F$, for every~$e\in E(G)$, let 
				\[ h(e)=\mathbf{1}_{\{p\not\in B_e \} }. \]
				Note that for admissible~$F$,
				\begin{equation}\label{eq:numberisodd}
					|\{e\in E(F)\mid h(e)=0\}|=|\{e\in E(F)\mid p\in B_e \}|
				\end{equation}
				is odd by~$p\in O(F)$. 
				
				The first observation is that for an odd cycle~$C$, there is an even number of edges~$e\in E(C)$ satisfying~$h(e)=1$, because
				\[|E(C)|=(\sum_{e\in E(C):h(e)=1}+\sum_{e\in E(C):h(e)=0})1,  \]
				which together with~\eqref{eq:numberisodd} as~$C$ is admissible and~$|E(C)|$ is odd implies the first observation.
				
				The second observation is that given an even cycle~$D$, there is an even number of edges~$e\in E(D)$ with~$h(e)=1$.
				To prove this, take an odd cycle~$C$ in~$G$, the existence of which is guaranteed by~\refAss{ass:propertyofthegraphG}, and consider the symmetric difference graph~$F=C\triangle D$. Then
				\[ |E(F)|\equiv |E(C)|+|E(D)|\equiv 1 \pmod 2\]
				and
				\[  \deg_F(v)\equiv \deg_C(v)+\deg_D(v)\equiv 0 \pmod 2.  \]
				Therefore~$F$ is admissible.
				Then by a similar argument as before, since $$|E(F)|=(\sum_{e\in E(F):h(e)=1}+\sum_{e\in E(F):h(e)=0})1,$$ we have
				\[ |\{e\in E(F)\mid h(e)=1 \}|  \]
				is even. By~$D=F\triangle C$ and the first observation, we have that
				\[ |\{e\in D\mid h(e)=1\}|=|\{e\in F\mid h(e)=1\}|+|\{e\in C\mid h(e)=1\}|-2|\{e\in F\cap C\mid h(e)=1\}|  \]
				is even, which proves the second observation.

				Then for each connected component of~$G$, we pick a vertex~$v_0$ and set~$g(v_0)=0$. For each vertex~$v$ in the same connected component as~$v_0$, we choose a path~$R$ from~$v_0$ to~$v$ and set
				\[g(v)\equiv g(v_0)+h[R] \pmod 2.  \]
				This is well-defined, because if there are two paths~$R_1$ and~$R_2$ from~$v_0$ to~$v$, then~$R_1\triangle R_2$ is an edge-disjoint union of cycles and then by the first and the second observations,
				\[ h[R_1]-h[R_2]\equiv h[R_1\triangle R_2]\equiv 0\pmod 2 \]
				so 
				\[ g(v_0)+h[R_1]\equiv g(v_0)+h[R_2] \pmod 2. \]

				Consider the four disjoint~$\cB$-edges~$B_1,\dots, B_4$, say~$p\in B_1$. Let~$B_i\cap U=\{u_i,u_i'\}$ for $i\in [4]$. Then~$g(u_1)\equiv g(u_1')+h(u_1u_1')\equiv g(u_1')\pmod 2$.
				For $i\in\{2,3,4\}$, since~$p\not\in B_{u_iu_i'}=B_i$, $g(u_i')\equiv g(u_i)+h(u_iu_i')\not\equiv g(u_i)\pmod 2$ and for each~$i\in \{2,3,4\}$ we take~$P$ consisting of the vertex in $\{u_i,u_i'\}$ with~$g$-value not equal to~$g(u_1)$ modulo 2.
				Then~$pP$ is a cover of~$\cB$: for every~$B\in\cB$, if~$p\in B$, then~$B$ is covered by~$pP$; if~$p\not\in B$, then the two endpoints of~$B\cap U$ have distinct~$g$-values modulo 2, so one of them must be in the 3-set~$P$, in which case~$B$ is covered by~$P$. Therefore~$pP\in C_4(\cB)=\cA$ and we have proved that~$p$ is active by finding the witness~$P$.
			\end{proof}
			\begin{assertion}\label{ass:atleasttwoactive}
				For every $Z\in \{X,Y\}$,  
				$$|\{z\in Z\mid z\in O_Z(F) \text{ for every admissible~$F$}\}|\ge 2.$$ 
			\end{assertion}
			\begin{proof}[Proof of the assertion]
				Suppose not, say there exist three distinct vertices~$x_1,x_2,x_3\in X$ and admissible~$F_1,F_2,F_3$ such that $x_i\not\in O_X(F_i)$ for each~$i\in [3]$.
				
				Then $F:=F_1\triangle F_2\triangle F_3$ is admissible. In addition, 
				\[ O_X(F_1\triangle F_2\triangle F_3)=O_X(F_1)\triangle O_X(F_2)\triangle O_X(F_3). \]
				To see this, for~$x\in X$, let~$E_x:=\{e\in E(G)\mid B_e\cap X=\{x\}\}$. Note that $x\in O_X(F)$ iff $|E_x\cap F|$ is odd iff the number of~$i\in [3]$ such that $|E_x\cap F_i|$ is odd is odd iff $x$ is in an odd number of $O_X(F_i)$ for $i\in [3]$ iff $x\in O_X(F_1)\triangle O_X(F_2)\triangle O_X(F_3)$.
				
				Since~$x_i\not\in O_X(F_i)$ and $|O_X(F_i)|=3$ by \refAss{ass:sizeofOXFOYF}, then $O_X(F_i)=X\setminus\{x_i\}$ for $i\in [3]$. Then the vertex~$x_4\in X\setminus\{x_1,x_2,x_3\}$ is in an odd number of~$O_X(F_i)$ for~$i\in [3]$, and by the above argument, we have~$x_4\in O_X(F)$. But $x_1,x_2,x_3\not\in O_X(F)$ since each of them is in an even number of~$O_X(F_i)$ for~$i\in [3]$. It contradicts~$|O_X(F)|=3$ given by~\refAss{ass:sizeofOXFOYF}.
			\end{proof}

			\begin{assertion}\label{ass:PQintatone}
				Given~$Z\in\{X,Y\}$,    for two distinct active~$p,q\in Z$ and their respective witnesses $P,Q\subseteq U$,
				\begin{equation}\label{eq:intofwitnesses}
					|P\cap Q|=1.
				\end{equation}
			\end{assertion}
			\begin{proof}[Proof of the assertion]
				$|P\cap Q|\neq 0$, otherwise~$X,Y,pP,qQ$ are four~$\cA$-edges whose union has size~$8+6=14$, a contradiction to the assumption~$\Gamma_\cA\le 13$.
				
				$U\setminus (P\cup Q)$ is an independent set in~$G$, otherwise for~$e\in E(G)$ with~$e\subseteq (U\setminus (P\cup Q))$, for~$B_e\in\cB$ to intersect with~$pP,qQ\in\cA$, we have $p,q\in B_e$, but then $pq\subseteq B_e\cap Z$, a contradiction to the orthogonality. Therefore by \refAss{ass:propertyofthegraphG}, $|U\setminus(P\cup Q)|\le \alpha(G)\le 3$, which implies that $|P\cup Q|\ge 5$. So $|P\cap Q|=1$.
			\end{proof}
			
			\begin{assertion}\label{ass:exactlytwoactive}
				For every $Z\in\{X,Y\}$, there are exactly two active vertices in~$Z$.
			\end{assertion}
			\begin{proof}[Proof of the assertion]
				For ease of notation, we shall prove the claim for $Z=X$ and then the conclusion for~$Y$ follows by symmetry.    By~\refAss{ass:equivalentconditionforbeingactive} and~\refAss{ass:atleasttwoactive}, there are at least two active vertices in~$Z$. Suppose for a contradiction that there are three active vertices $x_1,x_2,x_3\in X$, whose witnesses are~$P_1,P_2,P_3$, respectively.
				We cannot have $P_1,P_2,P_3$ intersect at a common vertex, otherwise $x_1P_1,x_2P_2,x_3P_3,Y$ are four~$\cA$-edges covering $3+7+4=14$ vertices, a contradiction to~$\Gamma_\cA\le 13$. Then by~\refAss{ass:PQintatone}, the vertices in $P_i\cap P_j$ for $1\le i<j\le 3$ are distinct.
				For brevity, let~$J_i=x_iP_i$ for~$i\in [3]$ and let~$J_4=X$. Let~$v_{ij}$ be the vertex in~$J_i\cap J_j$ for~$i\neq j$. (For example,~$x_1=v_{14}$). Note that these six~$v$-vertices are distinct. Let~$s_i\in J_i$ be the vertex in~$J_i\setminus (\cup_{j\neq i}J_j)$ for $i\in [4]$. Then $s_1,s_2,s_3\in U$.
				
				The first observation is that for any~$i\neq j$, there exists $$B_{ij}\in\cs_\cB(v_{ij})\setminus \cs_\cB(v_{k\ell})$$ for~$k\ell =[4]\setminus (ij)$. Otherwise~$\cs_\cB(v_{ij})\subseteq  \cs_\cB(v_{k\ell})$ and by~\refC{cor:xysub}, $(J_i\setminus \{v_{ij}\})\cup\{v_{k\ell}\}\in \cA$, which together with~$J_j$ and~$Y$ forms three disjoint~$\cA$-edges, a contradiction to~$\nu(\cA)=2$.
				In addition,~$B_{ij}$ already intersects with~$J_i$ and~$J_j$ at~$v_{ij}$, to intersect with~$J_k$, $J_\ell$, and~$Y$, since~$v_{k\ell}\not\in B_{ij}$, by orthogonality,
				\begin{equation}\label{eq:formofBij}
					B_{ij}=\{v_{ij}, s_k, s_\ell, y_{ij} \} 
				\end{equation}
				for some~$y_{ij}\in Y$.

				The second observation is that for every~$i\in [4]$ and distinct~$j_1,j_2\in [4]\setminus\{i\}$,
				\[  y_{ij_1}\neq y_{ij_2}. \]
				Otherwise, assume~$[4]\setminus\{i\}=j_1j_2j_3$ and $y_{ij_1}=y_{ij_2}$ for some~$i$. Then by~\eqref{eq:formofBij},
				\[ B_{ij_1}\triangle B_{ij_2}\triangle B_{ij_3}=\{v_{ij_1}, v_{ij_2}, v_{ij_3}, y_{ij_3} \}.  \]
				For every~$A\in\cA$, 
				\[ A\cap ( B_{ij_1}\triangle B_{ij_2}\triangle B_{ij_3})=  (A\cap B_{ij_1})\triangle (A\cap B_{ij_2})\triangle (A\cap B_{ij_3}) \]
				has odd (then non-zero) size. Therefore $ B_{ij_1}\triangle B_{ij_2}\triangle B_{ij_3}\in C_4(\cA)=\cB$. But this~$\cB$-edge intersects with~$J_i$ at three vertices~$v_{ij_1}, v_{ij_2}, v_{ij_3}$, a contradiction to the orthogonality.
				
				The third observation is that for distinct $i,j\in [4]$ and~$k\ell=[4]\setminus (ij)$, if $y_{ij}=y_{k\ell}=y$, then the vertex~$y\in Y$ is not active. Otherwise assume~$M\subseteq U$ is a witness of~$y$. Then the~$\cA$-edge $yM$ already intersects with~$B_{ij}$ and~$B_{k\ell}$ at~$y$, so by~\eqref{eq:formofBij}, $(yM)\cap \{s_1,s_2,s_3,s_4\}=\emptyset$. For~$yM$ to intersect with the remaining four~$\cB$-edges~$B_{ik},B_{i\ell}, B_{jk}, B_{j\ell}$, by the second observation, we have that the distinct vertices~$v_{ik},v_{i\ell}, v_{jk}, v_{j\ell}$ are in the 3-set~$M$, a contradiction.

				Therefore by the second observation, for the six~$\cB$-edges~$B_{ij}$, only two having the disjoint index sets can share the same~$Y$-vertex, and there are only four~$Y$-vertices. Therefore at least two $Y$-vertices appear twice. By the third observation, the~$Y$-vertices appearing twice are inactive, and by~\refAss{ass:equivalentconditionforbeingactive}--\refAss{ass:atleasttwoactive}, there are at most two inactive vertices in~$Y$.
				Therefore there are exactly two $Y$-vertices such that each appears twice in a pair of the~$\cB$-edges, and the index sets of the two pairs of~$\cB$-edges are disjoint. In particular, for~$y_{14}, y_{24}, y_{34}$, exactly two of them are the~$Y$-vertices that appear twice, and then the third observation implies that at most one of the three vertices is active.

				On the other hand, by~\eqref{eq:formofBij},~$F=\{s_2s_3,s_1s_3,s_1s_2  \}$ is admissible and~$O_Y(F)=\{y_{14},y_{24}, y_{34} \}$. By~\refAss{ass:equivalentconditionforbeingactive} and~\refAss{ass:atleasttwoactive}, at least two vertices of the three vertices are active, a contradiction to the above argument.
			\end{proof}
			
			Let~$x_1,x_2$ be the two active vertices in~$X$, then by the definition of witness, there exists~$A_{x_i}\in \cs_\cA(x_i)$ for~$i\in [2]$ such that~$|A_{x_i}\cap X|=|\{x_i\}|=1$ for~$i\in [2]$ and by~\refAss{ass:PQintatone},~$|A_{x_1}\cap A_{x_2}|=1$. In addition, each of~$X,A_{x_1}, A_{x_2}$ is disjoint from~$Y$. For each~$J\in\{X,A_{x_1}, A_{x_2}\}$, let
			\[ A_Y(J)=\{ y\in Y\mid \text{there exists $A\in\cA$ such that $A\cap Y=\{y\}$ and~$A\cap J=\emptyset$}  \}.  \]
			In other words,~$A_Y(J)$ is the set of active vertices in~$Y$ with respect to~$(J,Y)$. By~\refAss{ass:exactlytwoactive},~$|A_Y(J)|=2$. After renaming~$\{X,A_{x_1},A_{x_2}\}$ by~$\{J_1,J_2,J_3\}$, since~$Y$ has size 4, then at least two of~$A_Y(J_1), A_Y(J_2), A_Y(J_3)$ intersect. Without loss of generality, we assume that~$A_Y(J_1)\cap A_Y(J_2)\neq \emptyset$ and
			\[ y^*\in A_Y(J_1)\cap A_Y(J_2). \]
			Since~$y^*\in Y$ is active with respect to~$(J_1,Y)$, then there exists~$A_{y^*}\in\cs_\cA(y^*)$ such that
			\begin{equation*}
				A_{y^*}\cap Y=\{y^*\}\quad \text{and} \quad A_{y^*}\cap J_1=\emptyset.
			\end{equation*}
			Furthermore, we have
			\begin{equation}\label{eq:Ay*capJ2}
				A_{y^*}\cap J_2\neq \emptyset,
			\end{equation}
			otherwise $(A_{y^*}\cup Y)\cap (J_1\cup J_2)=\emptyset$ and then
			the four~$\cA$-edges $A_{y^*}, Y,J_1,J_2$ cover
			$7+7=14$ vertices, a contradiction to~$\Gamma_\cA\le 13$.
			
			We may write
			\[ J_2=\{z_{12}, z_{23}, s_1,s_2   \} \]
			where~$\{z_{12}\}=J_1\cap J_2$,~$\{z_{23}\}=J_2\cap J_3$, and~$\{s_1,s_2\}\cap (J_1\cup J_3\cup Y)=\emptyset$.
			
			Consider the pair~$(J_2,Y)$ of disjoint~$\cA$-edges. $z_{12},z_{23}\in J_2$ are active with respect to~$(J_2,Y)$, witnessed by~$J_1\setminus\{z_{12}\}$ and~$J_3\setminus\{z_{23}\}$, respectively. Then by~\refAss{ass:exactlytwoactive},~$s_1,s_2$ are not active  with respect to~$(J_2, Y)$. Then by~\refAss{ass:equivalentconditionforbeingactive} and~\refAss{ass:sizeofOXFOYF}, there exist admissible~$F_1,F_2\subseteq G(J_2,Y)$ such that
			\[ O_{J_2}(J_2,Y,F_1)=\{z_{12},z_{23}, s_1\} \quad \text{and}\quad O_{J_2}(J_2,Y,F_2)=\{z_{12}, z_{23}, s_2\}.   \]
			On the one hand, since~$y^*\in Y$ is active with respect to~$(J_2,Y)$ and~$A_{y^*}\cap Y=\{y^*\}$, then by~\refAss{ass:equivalentconditionforbeingactive},
			$$A_{y^*}\cap O_Y(J_2,Y,F_1)=A_{y^*}\cap O_Y(J_2,Y,F_2)=\{y^*\}.$$
			On the other hand, since~$A_{y^*}\cap J_1=\emptyset$,~$z_{12}\not\in A_{y^*}$. 
			Therefore by~\eqref{eq:OFunionforadimissibleF}
			\begin{equation*}
				\begin{split}
					|A_{y^*}\cap O(J_2,Y,F_1)|&=|A_{y^*}\cap O_{J_2}(J_2,Y,F_1)|+|A_{y^*}\cap O_Y(J_2,Y,F_1)|=\mathbf{1}_{\{z_{23}\in A_{y^*}\} }+\mathbf{1}_{\{s_1\in A_{y^*} \} }+|\{y^*\}|,\\
					|A_{y^*}\cap O(J_2,Y,F_2)|&=\mathbf{1}_{\{z_{23}\in A_{y^*} \} }+\mathbf{1}_{\{s_2\in A_{y^*} \}}+1,
				\end{split}
			\end{equation*}
			and by~\refAss{ass:EFAcapOF}, both are odd. Therefore~$s_1\in A_{y^*}$ iff $z_{23}\in A_{y^*}$ iff $s_2\in A_{y^*}$. Since by~\eqref{eq:Ay*capJ2},~$A_{y^*}\cap J_2\neq\emptyset$ and~$z_{12}\not\in A_{y^*}$, we have~$s_1,z_{23}, s_2\in A_{y^*}$ and thus
			\[  A_{y^*}=\{ y^*,s_1,z_{23}, s_2  \}. \]
			
			Now consider the pair~$(J_3,Y)$ of disjoint~$\cA$-edges. By~\refAss{ass:exactlytwoactive}, assume~$y_1,y_2\in Y$ are active with respect to~$(J_3,Y)$ and~$y_3,y_4\in Y$ are not active. Then by~\refAss{ass:equivalentconditionforbeingactive} and~\refAss{ass:sizeofOXFOYF}, there are admissible~$F_1',F_2'\subseteq G(J_3,Y)$ such that
			\[ O_Y(J_3,Y,F_1')=\{y_1,y_2,y_3\}\quad \text{and}\quad O_Y(J_3,Y,F_2')=\{y_1,y_2,y_4\}.  \]
			Then $O_Y(F_1')\cup O_Y(F_2')=Y$. Therefore for~$y^*\in Y$, there exists an admissible~$F'\subseteq G(J_3,Y)$ such that $y^*\in O_Y(J_3,Y,F')$. Since~$z_{23}\in J_3$ is active with respect to $(J_3,Y)$ witnessed by~$J_2\setminus\{z_{23}\}$, then~$z_{23}\in O_{J_3}(J_3,Y,F')$ by~\refAss{ass:equivalentconditionforbeingactive}. Since~$s_1,s_2\in J_2\setminus (Y\cup J_3)$, then~$s_1,s_2\not\in O_Y(J_3,Y,F')\cup O_{J_3}(J_3,Y,F')$. Therefore by~\eqref{eq:OFunionforadimissibleF},
			\[ A_{y^*}\cap O(J_3,Y,F') =\{y^*,z_{23}\},  \]
			which is of even size, a contradiction to~\refAss{ass:EFAcapOF}. Therefore we cannot have~$\Gamma_\cA\le 13$.
		\end{proof}
		
		\begin{remark}\label{rmk:nuA=2nuB=4}
			Therefore for a $(4,4)$-loom $(\cA,\cB)$ with~$\nu(\cA)=2$, by~\eqref{eq:nuB24},~$\nu(\cB)\in \{2,4\}$. If~$\nu(\cB)=4$, then $|V|=16$ by~\eqref{eq:|V|=16whennuB=4} and~\refL{lemma:nuA2nuB4thenGammaA14} implies that~$\Gamma_\cA=14$. \refProp{prop:keyeightAedges} gives eight~$\cA$-edges such that each vertex of~$V$ is in exactly two of them, and~\refL{lemma:fractionalmatching4} proves that~$\nu^*(\cA)=4$. This proves~\refT{thm:main4} and part~\eqref{eq:casebbb} of~\refT{thm:structures44} when $\nu(\cA)=2$ and~$\nu(\cB)=4$ as promised in~\refS{subsec:nu=4}.   
		\end{remark}

		If~$\nu(\cA)=\nu(\cB)=2$, then~\refProp{prop:threedisjointBedges} implies that~$\Gamma_\cA\le 13$, otherwise suppose that $\Gamma_\cA\ge 14$.~$\Gamma_\cA\not\in\{15,16\}$ which requires~$\nu(\cA)\ge 3$, so~$\Gamma_\cA=14$, but then~\refProp{prop:threedisjointBedges} implies that~$\nu(\cB)=4$, a contradiction.

		\item   By symmetry,
		\begin{remark}\label{rmk:nuA=4nuB=2}
			when $\nu(\cB)=2$ and~$\nu(\cA)=4$, we have~$|V|=16$,~$\Gamma_\cB=14$, and there exist eight $\cB$-edges covering each vertex of~$V$ exactly twice, which implies that~$\nu^*(\cB)=4$. This proves~\refT{thm:main4} and part~\eqref{eq:caseccc} of~\refT{thm:structures44} when $\nu(\cB)=2$ and~$\nu(\cA)=4$ as promised in~\refS{subsec:nu=4}.
		\end{remark}

		If~$\nu(\cA)=\nu(\cB)=2$, then~$\Gamma_\cB\le 13$.
		
		\item Next we shall exclude the case when $\nu(\cA)=2$ and $\max(\Gamma_\cA,\Gamma_\cB)\le 13$.
		
		The following is a quick observation about a representative 4-tuple~$\cA_4$ of~$\cA$ with respect to the disjoint~$B_1,B_2\in \cB$ (recall the definition of representative 4-tuple of~$\cA$ below~\refProp{prop:extendtopm}).
		
		\begin{proposition}\label{prop:dnotcomparable}
			For a representative 4-tuple~$\cA_4$ of~$\cA$ which has the maximum number of vertices over all the representative 4-tuples of~$\cA$,
			if~$a_w\ge 2$ for some $w\in W$, then for every~$d\in D$, $\cs_\cB(w)$ and~$\cs_\cB(d)$ are not comparable, i.e., neither~$\cs_\cB(d)\subseteq \cs_\cB(w)$ nor $\cs_\cB(w)\subseteq \cs_\cB(d)$, where~$a_w$ is as~\eqref{eq:def:aw},~$W$ is as~\eqref{eq:def:W}, and~$D$ is as~\eqref{eq:def:D}.
		\end{proposition}
		\begin{proof}
			Suppose not. Since~$a_w\ge 2$, without loss of generality, we may assume that~$A_1,A_2\in\cA_4$ both contain~$w$. Then by~\refC{cor:xysub},~$(A_1\setminus \{w\})\cup \{d\}\in\cA$, which together with~$A_2$,~$A_3$, and~$A_4$ still forms a representative 4-tuple of~$\cA$ (since~$w,d\in V\setminus(B_1\cup B_2)$) covering more vertices than the original~$\cA_4$, a contradiction to the maximum assumption of~$\cA_4$.
		\end{proof}

		The following result states that if~$\Gamma_\cB\le 13$, then there exists a representative 4-tuple of~$\cA$ covering at least 13 vertices.
		\begin{proposition}\label{prop:GAge13}
			For a~$(4,4)$-loom~$(\cA,\cB)$, if~$\nu(\cA)=\nu(\cB)=2$ and~$\Gamma_\cB\le 13$, then there exists a representative $4$-tuple of~$\cA$ with respect to the disjoint~$\cB$-edges~$B_1$ and~$B_2$ such that the vertex set of the~$4$-tuple has size at least~$13$. In particular,~$\Gamma_\cA\ge 13$.
		\end{proposition}
		\begin{proof}
			For the fixed two disjoint $\cB$-edges~$B_1,B_2$, and $W=V\setminus(B_1\cup B_2)$ as~\eqref{eq:def:W},~\refProp{prop:|V|ge16} gives~$|W|\ge 8$.
			\refProp{prop:extendtopm} proves that each edge of~$R_\cA=(\partial_2(\cA))[B_1\cup B_2]$ can be extended to a perfect matching.
			For any representative 4-tuple~$\cA_4$ of~$\cA$ consisting of 4~$\cA$-edges~$A_1,\dots, A_4$, write
			\begin{equation}\label{eq:def:A4form}
				A_i=R_i(\cA_4)\cup T_i(\cA_4)
			\end{equation}
			for each~$i\in [4]$, where~$R_i:=A_i\cap( B_1\cup B_2)$ and~$T_i:= A_i\cap W$.
			Recall that~$R_1,\dots, R_4$ is a perfect matching in~$R_\cA$. So
			\[
			\left|\cup_{1\le i\le 4} A_i\right|
			=8+\left|\cup_{1\le i\le 4}T_i\right|.
			\]
			Thus our task is to find a representative 4-tuple~$\cA_4$ of~$\cA$ with
			\begin{equation}\label{eq:unionTige5}
				|V(\cA_4)|\ge 13,\quad \text{or equivalently,}\quad  |\cup_{1\le i\le 4}T_i|\ge 5.
			\end{equation}
			Suppose not.
			Then for any representative 4-tuple~$\cA_4$,
			\[ |\cup_{1\le i\le 4}T_i|\le 4. \]
			For any \(w\in W\), recall~\eqref{eq:def:aw} that 
			\[a_w=|\{A\in\cA_4:w\in A\}| = |\{i:w\in T_i\}|.
			\]
			For every~$B\in\cB$,~$|B\cap W|\le 3$ (otherwise there would be three disjoint~$\cB$-edges, contradictory to~$\nu(\cB)=2$). Then by~\refProp{prop:propertyofaw}, for every $w\in \cup_{1\le i\le 4}T_i$, $1\le a_w\le 3$, and the set of vertices~$w\in W$ with positive~$a$-value is $\cup_{1\le i\le 4}T_i$, which has size at most 4 by the assumption. To satisfy~$\sum_{w\in W}a_w=8$ as~\eqref{eq:sumaw} in~\refProp{prop:propertyofaw}, the distributions of the positive~$a_w$ can only be
			\begin{equation}\label{eq:distributionofaw}
				(3,3,2),\quad(3,3,1,1),\quad (3,2,2,1),\quad\text{or}\quad  (2,2,2,2).
			\end{equation}
			For every representative~$\cA_4$, recall~\eqref{eq:def:D} that
			\[
			D=V\setminus V(\cA_4)=W\setminus(\cup_{1\le i\le 4}T_i).
			\]
			Then~$a_d=0$ for every~$d\in D$.

			Next we shall exclude the occurrences of all the cases in~\eqref{eq:distributionofaw}, which completes the proof of~\eqref{eq:unionTige5}.
			\begin{enumerate}[(a)]
				\item For the case~$(2,2,2,2)$ in~\eqref{eq:distributionofaw}, by~\eqref{eq:sumaw} of~\refProp{prop:propertyofaw}, for every~$B\in \cB$,~$|B\cap W|\in\{0,2,2+2\}$, but it cannot be~$4$, otherwise it is a~$\cB$-edge disjoint with~$B_1,B_2$, a contradiction to~$\nu(\cB)=2$. Therefore~$H=(\partial_2\cB)\cap\binom{W}{2}$ is a graph on~$W$. Furthermore~$H$ is bipartite with one side
				$$W_2:=\{ w:a_w=2\}$$ 
				of 4 vertices and the other side~$D=W\setminus W_2=V\setminus (B_1\cup B_2\cup W_2)=V\setminus \left(\bigcup\cA_4 \right)$.
				
				Note that for any~$w\in W$, the non-emptiness of~$\cs_\cB(w)$ and~\eqref{eq:sumaw} and the $(2,2,2,2)$ assumption imply that
				\begin{equation}\label{eq:Hdegree2222}
					|N_H(w)|\ge 1. 
				\end{equation}
				Furthermore if~$w$ has only one neighbor~$w_*$ in~$H$, then~$ww_*$ is a connected component (an isolated edge) of~$H$: it is because
				for every~$B\in\cs_\cB(w)$, $|B\cap W|\ge |\{w\}|= 1$ so by the above argument~$|B\cap W|=2$ and thus by the construction of~$H$, the other vertex in the intersection~$B\cap W$ is~$w_*$, which implies that~$\cs_\cB(w)\subseteq \cs_\cB(w_*)$ and~\refL{lemma:star} implies that the equality holds. Therefore any~$\cB$-edge with non-empty intersection with~$ww_*$ must have the intersection to be~$ww_*$. Therefore none of these two vertices is adjacent to other vertices in~$H$.
				
				We claim that
				\begin{equation*}
					\text{there exists a matching in~$H$ covering~$W_2$,}
				\end{equation*}
				which can be verified by Hall's theorem: for any set~$X\subseteq W_2$,
				if~$|X|=1$, then~$|N_H(X)|\ge 1$ by~\eqref{eq:Hdegree2222}; 
				if~$X=\{x,y\}$ of size two, by~\eqref{eq:Hdegree2222} we have~$|N_H(X)|\ge 1$ and we cannot have~$N_H(X)=\{t\}$ of size one, because then~$x$ is of degree 1 in~$H$ and~$xt$ should be an isolated edge in~$H$, a contradiction to~$yt\in H$ (by~\eqref{eq:Hdegree2222});
				if~$|X|=3$, suppose $|N_H(X)|\le 2$. Since~$|D|\ge 4$ by~\refProp{prop:|V|ge16}, it means that there are at least two vertices in~$D$ whose neighbors are in the singleton~$W_2\setminus X$, so each edge from one of the two vertices to the singleton vertex in~$H$ should be an isolated edge by the above argument, a contradiction; if~$X=W_2$, then~$|N_H(W_2)|\ge 4$ follows by~$|D|\ge 4$ and~\eqref{eq:Hdegree2222}.

				Then we can take a matching~$e_1,e_2,e_3,e_4$ in~$H$ covering~$W_2$ and take~$B_j^*\in\cB$ with~$e_j\subseteq B_{j}^*$ for~$j\in [4]$. Let
				\[\cB_4=\{B_j^*\mid j\in [4] \}.\]
				Note that for each~$j\in [4]$,
				\begin{equation}\label{eq:Bj*cap}
					|B_j^*\cap (B_1\cup B_2)|=|B_j^*|-|B_j^*\cap W|=2. 
				\end{equation}
				For~$u\in B_1\cup B_2$, let
				\begin{equation*}
					b_u=|\{j\in [4]: u\in B_j^* \}|=\sum_{1\le j\le 4}\mathbf{1}_{\{u\in B_j^* \}}.
				\end{equation*}
				By a double-counting argument, by~\eqref{eq:Bj*cap}, it follows that
				\begin{equation}\label{eq:sumbu2222}
					\begin{split}
						\sum_{u\in B_1\cup B_2}b_u=\sum_{u\in B_1\cup B_2}\sum_{1\le j\le 4}\mathbf{1}_{ \{u\in B_j^*\}  }=\sum_{1\le j\le 4}\sum_{u\in B_1\cup B_2}\mathbf{1}_{ \{u\in B_j^* \} }\\
						=\sum_{1\le j\le 4}|B_j^*\cap (B_1\cup B_2)|= 4\times  2=8.
					\end{split}
				\end{equation}
				Recalling~\eqref{eq:def:A4form} for each~$i\in [4]$,~$A_i=R_i\cup T_i\in\cA_4\subseteq \cA$, by orthogonality,
				\begin{align*}
					4&=\sum_{j\in [4]}|A_i\cap B_{j}^*|= \sum_{j\in [4]}\sum_{u\in A_i}\mathbf{1}_{ \{ u\in B_j^* \} }
					=\sum_{u\in A_i=R_i\cup T_i}\sum_{j\in [4]}\mathbf{1}_{ \{u\in B_j^* \} }\\
					&=  \sum_{u\in R_i}|\{j\in [4]: u\in B_j^*\}| +\sum_{w\in T_i}|\{j\in [4]: w\in B_j^* \}|.
				\end{align*}
				For~$w\in T_i\subseteq A_i$,~$a_w>0$ and as we are in the $(2,2,2,2)$ case,~$a_w=2$. Thus~$T_i\subseteq W_2$ and each vertex of~$T_i$ is contained in exactly one of the edges in~$\cB_4$ by the matching construction. Therefore $\sum_{w\in T_i}|\{j\in [4]: w\in B_j^* \}|=2$ and then
				\begin{equation*}
					\sum_{u\in R_i}|\{j\in [4]: u\in B_j^*\}| =2.
				\end{equation*}
				Therefore for each~$u\in B_1\cup B_2=\cup_{1\le i\le 4}R_i$,
				\[b_u\in \{0,1,2\} \]
				and they sum up to~$8$ by~\eqref{eq:sumbu2222}.
				Since~$\Gamma_\cB\le 13$ and~$|V(\cB_4)\cap W|=8$, there can be at most 5 vertices in~$B_1\cup B_2$ having positive~$b$-values. Therefore the distribution of the positive~$b$-values on~$B_1\cup B_2$ can only be
				\begin{equation}\label{eq:twocases2222}
					(2,2,2,2) \quad \text{or}\quad (2,2,2,1,1).  
				\end{equation}

				For an arbitrary~$A\in\cA$, by orthogonality
				\[ 4= \sum_{j\in [4]}|A\cap B_{j}^*|=\sum_{j\in [4]}|A\cap (B_1\cup B_2)\cap B_j^*|+\sum_{j\in [4]}|A\cap W\cap B_j^*|. \]
				Since~$|A\cap W|=2$ and the~$B_j^*$'s are disjoint on~$W$, therefore the second summation on the RHS is at most 2 and then the first one should be at least 2, which by a double-counting argument is equivalent to
				\begin{equation}\label{eq:2222forA}
					\sum_{u\in A\cap (B_1\cup B_2)}b_u\ge 2.
				\end{equation}
				Let
				\[U_2=\{u\in B_1\cup B_2\mid b_u=2\}.\]
				
				For the case~$(2,2,2,2)$ in~\eqref{eq:twocases2222}, we have~$|U_2|=4$ and by~\eqref{eq:2222forA},~$U_2$ is a cover of~$\cA$, which implies that
				\[ U_2\in C_4(\cA)=\cB.  \]
				Since each~$\cA$-edge has two vertices in~$B_1\cup B_2$ and by orthogonality one vertex in~$U_2\in\cB$, therefore each~$\cA$-edge also has one vertex in the 4-set~$(B_1\cup B_2)\setminus U_2$. 
				So~$(B_1\cup B_2)\setminus U_2\in C_4(\cA)=\cB$.
				For every~$v\in (B_1\cup B_2)\setminus U_2$, $b_v=0$, which means that~$(B_1\cup B_2)\setminus U_2$ is disjoint from every~$B_j^*\in\cB_4$.
				Note that by~\eqref{eq:Bj*cap}, $B_1^*\in \cB_4$ has two vertices in~$B_1\cup B_2$, and then these two vertices have positive~$b$-value so they are in~$U_2\subseteq B_1\cup B_2$, and there can be at most two other edges in~$\cB_4$ containing one of these two vertices. Thus there exists an edge, say~$B_4^*\in \cB_4$, that does not intersect with~$B_1^*$ in~$B_1\cup B_2$, and by the matching construction,~$B_1^*\cap B_4^*\cap W=\emptyset$. It follows that
				\[ B_1^*,\quad B_4^*, \quad (B_1\cup B_2)\setminus U_2 \]
				are three disjoint~$\cB$-edges, a contradiction to~$\nu(\cB)=2$.

				For the case~$(2,2,2,1,1)$ in~\eqref{eq:twocases2222}, let~$x,y$ be the two vertices in~$B_1\cup B_2$ with~$b$-value 1. In this case~$|U_2|=3$. By~\eqref{eq:2222forA}, each~$\cA$-edge avoiding~$U_2$ must contain both~$x$ and~$y$. Therefore
				\[  xU_2\in C_4(\cA)=\cB. \]
				Each~$\cA$-edge has two vertices in~$B_1\cup B_2$, and by orthogonality, it has one vertex in~$xU_2\in \cB$, therefore it also has one vertex in~$(B_1\cup B_2)\setminus (xU_2)$. Therefore~$(B_1\cup B_2)\setminus (xU_2)\in C_4(\cA)=\cB$.
				Let~$B_x\in\cB_4$ be the~$\cB_4$-edge containing~$x$. By~\eqref{eq:Bj*cap}, the other vertex~$u\in B_1\cup B_2$ of~$B_x\cap (B_1\cup B_2)$ must be in~$U_2$: $u$ cannot be in $(B_1\cup B_2)\setminus (U_2\cup\{x,y\})$ because vertices in this set have $b$-value 0 while~$b_u\ge 1$. $u$ cannot be~$y$ because for~$A_x\in\cA_4$ with~$x\in A_x$, by orthogonality,
				\begin{equation*}
					\begin{split}
						4=\sum_{j\in [4]}|A_x\cap B_j^*|=\sum_{j\in [4]}\sum_{v\in A_x}\mathbf{1}_{\{v\in B_j^*\} }=(\sum_{v\in A_x\cap (B_1\cup B_2)}+\sum_{v\in A_x\cap W})\sum_{j\in [4]}\mathbf{1}_{\{v\in B_j^*\} }\\
						=\sum_{v\in A_x\cap (B_1\cup B_2)}b_v+\sum_{v\in A_x\cap W}\sum_{j\in [4]}\mathbf{1}_{\{v\in B_j^*\}}=\sum_{v\in A_x\cap (B_1\cup B_2)}b_v+2,
					\end{split}
				\end{equation*}
				where the last equality is by~$A_x\cap W\subseteq W_2$, $|A_x\cap W|=2$, and~$(\partial_2(\cB_4))\cap\binom{W}{2}$ is a matching covering~$W_2$ by the construction. Since~$x\in A_x\cap (B_1\cup B_2)$ has~$b_x=1$, then to satisfy~$\sum_{v\in A_x\cap (B_1\cup B_2)}b_v=2$, the other vertex in~$A_x\cap (B_1\cup B_2)$ thus has~$b$-value 1 and is~$y$. Therefore~$y\not\in B_x$, otherwise $xy\subseteq B_x\cap A_x$, a contradiction to the orthogonality. Then there is one other edge in~$\cB_4$ containing~$y$ and at most one other~$\cB_4$-edge containing~$u$. Therefore there exists another~$\cB_4$-edge~$B_*$ not containing~$x$ or~$y$ or~$u$, and we have~$B_*\cap(B_1\cup B_2)\subseteq U_2$. And by the matching construction,~$B_x\cap B_*=\emptyset$. However,
				\[  B_x,\quad  B_*,\quad (B_1\cup B_2)\setminus (xU_2) \]
				are three disjoint~$\cB$-edges, a contradiction to~$\nu(\cB)=2$.

				\item For the case~$(3,3,2)$ in~\eqref{eq:distributionofaw},
				we may assume that~$a_p=a_q=3$ and~$a_r=2$ for~$p,q,r\in W$. Then~$a_d=0$ for all~$d\in D=W\setminus \{p,q,r\}=V\setminus (\cup_{i=1}^4A_i)$. By~\eqref{eq:def:aw} and~\eqref{eq:def:A4form}, we may assume that~$T_4$ is the pair that does not include~$p$, then~$T_4=qr$. Let~$T_3$ be the pair that does not include~$q$, then~$T_3=pr$. Then~$T_1=T_2=pq$.
				Thus by~\eqref{eq:def:A4form} we may assume that
				\begin{equation}\label{eq:A4332}
					A_1=u_1v_1pq, \quad A_2=u_2v_2pq,\quad A_3=u_3v_3pr,\quad\text{and}\quad A_4=u_4v_4qr
				\end{equation}
				for
				\begin{equation}\label{eq:B332}
					B_1=u_1u_2u_3u_4 \quad \text{and}\quad B_2=v_1v_2v_3v_4.  
				\end{equation}
				For every~$B\in \cB$, if~$B\cap W\neq\emptyset$, then by~$\nu(\cB)=2$,~$B\cap W$ has size at most 3 and by~\eqref{eq:sumaw} should have forms
				\begin{equation}\label{eq:Bform332}
					\text{$p$ and two vertices of~$D$, \quad $q$ and two vertices of~$D$, \quad or~$r$ and one vertex of~$D$.}
				\end{equation}
				Furthermore, by~\eqref{eq:Bform332},~\eqref{eq:A4332}, and orthogonality, for every~$B\in\cs_\cB(p)$,~$B\cap u_4v_4\neq\emptyset$ and
				\begin{equation}\label{eq:VstBp332}
					|V(\cs_\cB(p))\cap u_4v_4|=2,
				\end{equation}
				otherwise, say~$V(\cs_\cB(p))\cap u_4v_4=\{u_4\}$ then~$\cs_\cB(p)\subseteq\cs_\cB(u_4)$ and~\refL{lemma:star} implies that the equality holds, which contradicts~$p\not\in B_1=u_1u_2u_3u_4\in\cB$.
				By symmetry, similarly for every~$B\in\cs_\cB(q)$,~$B\cap u_3v_3\neq\emptyset$ and
				\begin{equation}\label{eq:VstBq332}
					|V(\cs_\cB(q))\cap u_3v_3|=2.
				\end{equation}

				For every~$X\in \partial_2(\cs_\cB(p))\cap\binom{D}{2}$ and~$Y\in \partial_2(\cs_\cB(q))\cap \binom{D}{2}$,
				and~$\cB$-edges~$B_3\supseteq pX$,~$B_4\supseteq qY$,
				\[  |B_1\cup B_2\cup B_3\cup B_4|=|B_1\cup B_2|+|qp|+|X\cup Y|\le 13  \]
				by the assumption, therefore~$|X\cup Y|\le 3$, which means that
				\begin{equation}\label{eq:crossint332}
					\text{$\partial_2(\cs_\cB(p))\cap\binom{D}{2}$ and~$\partial_2(\cs_\cB(q))\cap \binom{D}{2}$ are cross-intersecting.}
				\end{equation}
				
				Furthermore,
				\begin{equation}\label{eq:tau332}
					\min\left(    \tau\left(\partial_2\left(\cs_\cB(p)\right)\cap\binom{D}{2}\right),\; \tau\left(\partial_2\left(\cs_\cB(q)\right)\cap\binom{D}{2}\right)\right)>1,
				\end{equation}
				otherwise, say there exists~$d\in D$ such that every pair in~$\partial_2(\cs_\cB(p))\cap\binom{D}{2}$ contains~$d$. Then
				\[ \cs_\cB(p)\subseteq \cs_\cB(d) \]
				and~\refL{lemma:star} implies that the equality holds. Take~$dd_*\in \partial_2(\cs_\cB(p))\cap\binom{D}{2}$. By~\eqref{eq:Bform332} since every~$\cB$-edge in~$\cs_\cB(q)$ does not contain~$p$, then none of them contains~$d$ (by the assumption~$\cs_\cB(p)=\cs_\cB(d)$) and by the cross-intersecting property~\eqref{eq:crossint332}, each of them contains~$d_*$. So~$\cs_\cB(q)\subseteq\cs_\cB(d_*)$ and~\refL{lemma:star} implies that the equality holds. But it contradicts the fact that there exists a~$\cB$-edge in~$\cs_\cB(p)$ containing~$pdd_*$ but not~$q$.
				
				Therefore $\partial_2(\cs_\cB(p))\cap\binom{D}{2}$ is either a triangle, in which case for $\partial_2(\cs_\cB(q))\cap\binom{D}{2}$ to be cross-intersecting, we have
				\[ \left|V\Big(\partial_2(\cs_\cB(p))\cap\binom{D}{2}\Big)\cup V\Big(\partial_2(\cs_\cB(q))\cap\binom{D}{2}\Big)\right|\le 3;  \]
				or $\partial_2(\cs_\cB(p))\cap\binom{D}{2}$ has two disjoint pairs, and for~$\partial_2(\cs_\cB(q))\cap\binom{D}{2}$ to be cross-intersecting, all the pairs in the latter one form a bipartite graph on these two pairs with covering number greater than one, and then by K\"onig's theorem there are two disjoint pairs, which by cross-intersecting implies that all the pairs of the former one are within these four vertices. Therefore
				\[ \left|V\Big(\partial_2(\cs_\cB(p))\cap\binom{D}{2}\Big)\cup V\Big(\partial_2(\cs_\cB(q))\cap\binom{D}{2}\Big)\right|\le 4.  \]
				By~\refProp{prop:|V|ge16},~$|V|\ge 16$ and then~$|D|=|V|-|B_1\cup B_2\cup pqr|\ge 16-11=5$. Thus there exists
				\begin{equation}\label{eq:choiceofd332}
					d_0\in D\setminus \left(V\Big(\partial_2(\cs_\cB(p))\cap\binom{D}{2}\Big)\cup V\Big(\partial_2(\cs_\cB(q))\cap\binom{D}{2}\Big)\right).
				\end{equation}
				By~\eqref{eq:Bform332} it implies that
				\[ \cs_\cB(d_0)\subseteq \cs_\cB(r) \]
				and~\refL{lemma:star} implies that the equality holds.
				By~\eqref{eq:A4332} and orthogonality, there exists a~$\cB$-edge~$B_r$ of the form~$rd_0gh$ where~$g\in u_1v_1$ and~$h\in u_2v_2$.
				We claim that we cannot have $gh=u_1u_2$ or~$gh=v_1v_2$. Otherwise, say~$gh=u_1u_2$, by~\eqref{eq:Bform332},~\eqref{eq:VstBp332} and~\eqref{eq:VstBq332}, we can take~$u_4pd_1d_2\in \cB$ and~$u_3qd_3d_4\in\cB$ with $d_1,d_2,d_3,d_4\in D$. These two~$\cB$-edges together with the~$\cB$-edges~$B_2=v_1v_2v_3v_4$ and~$rd_0u_1u_2$ cover
				$\{u_1,u_2,u_3,u_4,v_1,v_2,v_3,v_4\}\cup\{p,q,r\}\cup\{d_1,d_2,d_3,d_4\}\cup\{d_0\}$, which has size
				at least
				\[ 4\times 2+3+2+1=14 \]
				vertices, where the plus 1 is by~\eqref{eq:choiceofd332}. This contradicts~$\Gamma_\cB\le 13$.
				By renaming the indices if necessary, without loss of generality, we may assume that $g=u_1$ and~$h=v_2$. Then by~\eqref{eq:VstBp332} and~\eqref{eq:VstBq332}, we can take~$u_4pD_{p,U}$ and~$u_3qD_{q,U}$ in~$\cB$ with~$D_{p,U},D_{q,U}\subseteq D$. By~\eqref{eq:choiceofd332} these two~$\cB$-edges together with the~$\cB$-edges~$rd_0u_1v_2$ and~$B_2=v_1v_2v_3v_4$ cover $(u_1u_3u_4)\cup (v_1v_2v_3v_4)\cup (pqrd_0)\cup D_{p,U}\cup D_{q,U}$, which has size at least~$11+|D_{p,U}\cup D_{q,U}|\ge 11+2=13$ and at most~$\Gamma_\cB\le 13$.
				Therefore~$D_{p,U}=D_{q,U}$. Since the choice of such pairs, one from~$\cs_\cB(p)\cap\cs_\cB(u_4)$ and the other from~$\cs_\cB(q)\cap\cs_\cB(u_3)$, is arbitrary, we may assume that they are equal to~$D_U$. Similarly, by~\eqref{eq:VstBp332} and~\eqref{eq:VstBq332}, we can take~$v_4pD_{p,V}$ and~$v_3qD_{q,V}$ in~$\cB$ with~$D_{p,V},D_{q,V}\subseteq D$, which together with $B_1=u_1u_2u_3u_4$ and~$rd_0u_1v_2$ show that~$D_{p,V}=D_{q,V}=D_V$.
				Therefore 
				\[  \partial_2(\cs_\cB(p))\cap\binom{D}{2}=\partial_2(\cs_\cB(q))\cap\binom{D}{2} =\{D_U, D_V\}. \]
				But~\eqref{eq:tau332} implies that~$D_U\cap D_V=\emptyset$, while~\eqref{eq:crossint332} implies that~$D_U\cap D_V\neq\emptyset$, a contradiction. Therefore the case~$(3,3,2)$ cannot occur.

				\item For the case~$(3,2,2,1)$ in~\eqref{eq:distributionofaw}, let four vertices~$p,q,r,s\in W$ satisfy~$a_p=3$,~$a_q=a_r=2$, and~$a_s=1$, and~$a_d=0$ for all~$d\in D=W\setminus \{p,q,r,s\}=V\setminus (\cup_{1\le i\le 4}A_i)$. As~\eqref{eq:def:aw} and~\eqref{eq:def:A4form}, since~$a_p=3$, we may assume that~$p\not\in T_4$. Then there are two possibilities for~$T_4$: either~$qr$ or~$rs$ (the case~$qs$ is equivalent to~$rs$ by renaming~$q$ and~$r$ by symmetry). Once~$T_4$ is determined, the other~$T_i$ can be determined (up to a permutation of the indices). Therefore there are the following two cases.
				\begin{align}
					T_1=pq,\quad T_2=pr, \quad T_3=ps, \quad T_4=qr, \label{eq:3221case1}\\
					\text{or }T_1=pq, \quad T_2=pq,\quad T_3=pr, \quad T_4=rs.\label{eq:3221case2}
				\end{align}

				On the other hand, by~\eqref{eq:sumaw} of~\refProp{prop:propertyofaw}, for every~$B\in\cB$, it satisfies that
				\begin{equation*}
					3\cdot \mathbf{1}_{\{p\in B \}}+2\cdot\mathbf{1}_{ \{q\in B \} }+2\cdot\mathbf{1}_{ \{r\in B\}  }+\mathbf{1}_{\{s\in B \}}=|B\cap W|\le 3,
				\end{equation*}
				where the last inequality is by~$\nu(\cB)=2$ so~$B\cap (B_1\cup B_2)\neq\emptyset$.
				Therefore for every~$B\in\cB$ with~$B\cap W\neq\emptyset$, the possible forms of~$B\cap W$ are
				\begin{align}\label{eq:typeofB3221}
					pd_1d_2,\quad qd_3,\quad  rd_4,\quad qsd_5,\quad rsd_6,\quad \text{or } s,
				\end{align}
				for some ~$d_1,\dots, d_6\in D$ with~$d_1\neq d_2$. Furthermore,
				\begin{equation}\label{eq:int3221nonempty}
					\cap_{T\in \partial_2(\cs_\cB(p))\cap\binom{D}{2}}T=\emptyset.
				\end{equation}
				Otherwise, say vertex~$d$ is in the intersection. Then~$\cs_\cB(p)\subseteq\cs_\cB(d)$, a contradiction to~\refProp{prop:dnotcomparable} (recall that in the negation of~\eqref{eq:unionTige5}, $\cup_{1\le i\le 4}A_i$ has the maximum number of $8+4=12$ vertices over all representative 4-tuples of~$\cA$).

				It follows that~$qsd_5$ and~$rsd_6$ in~\eqref{eq:typeofB3221} are impossible: suppose there exists~$B_q\in\cs_\cB(q)$ such that~$qsd_5\subseteq B_q$. Then for any~$B_p\in\cs_\cB(p)$, by~\eqref{eq:typeofB3221}, the union of~$B_1,B_2,B_q,B_p$ has size~$8+|pqs|+|B_p\cap D\cup\{d_5\}|\le 13$. Since~$|B_p\cap D|=2$, it follows that~$d_5\in\cap_{T\in \partial_2(\cs_\cB(p))\cap\binom{D}{2}} T$, a contradiction to~\eqref{eq:int3221nonempty}. Similarly, suppose there exists~$B_r\in\cs_\cB(r)$ such that~$rsd_6\subseteq B_r$, taking any~$B_p\in\cs_\cB(p)$ and considering~$B_1,B_2,B_r,B_p$, a similar argument as above implies that~$d_6\in\cap_{T\in \partial_2(\cs_\cB(p))\cap\binom{D}{2}} T$, a contradiction to~\eqref{eq:int3221nonempty}.
				Therefore the only possible forms of non-empty~$B\cap W$ are 
				\begin{align}\label{eq:onlytypeofB3221}
					pd_1d_2,\quad qd_3,\quad rd_4,\quad \text{or } s,
				\end{align}
				for some~$d_1,d_2,d_3,d_4\in D$ with~$d_1\neq d_2$. It follows that for every~$B\in\cs_\cB(s)$,
				\begin{equation}\label{eq:BcapW3221}
					B\cap W=\{s\}.
				\end{equation}
				\begin{enumerate}[(i)]
					\item For case~\eqref{eq:3221case1}, for every~$\cB$-edge~$B\in\cs_\cB(s)$, since~$s\in T_3$ and $s\not\in T_1\cup T_2\cup T_4$, by~\eqref{eq:BcapW3221} and~\eqref{eq:def:A4form}, for~$B$ to meet with~$A_1,A_2,A_4$, the 3-set~$B\cap (B_1\cup B_2)$ intersects with each of~$R_1,R_2,R_4$ at one vertex. Furthermore, for~$i\in\{1,2,4\}$, 
					\begin{equation}\label{eq:3221case1B}
						V(\cs_\cB(s))\cap R_i=R_i.
					\end{equation}
					Otherwise, say~$V(\cs_\cB(s))\cap R_i=\{u_i\}$. Then~$\cs_\cB(s)\subseteq \cs_\cB(u_i)$ and~\refL{lemma:star} implies that the equality holds. But one of the edges~$B_1,B_2$ contains~$u_i$ but not~$s$, a contradiction. Then for every~$A\in\cs_\cA(s)$, by~\eqref{eq:3221case1B} and orthogonality, the two vertices of~$A\cap(B_1\cup B_2)$ must be~$R_3$. Therefore every~$A\in\cs_\cA(s)$ has the form
					\begin{equation}\label{eq:3221case1A}
						R_3sz_A
					\end{equation}
					for some~$z_A\in W\setminus \{s\}=V\setminus (B_1\cup B_2\cup\{s\})$.
					
					By~\eqref{eq:onlytypeofB3221}, for every~$B\in\cs_\cB(p)$,~$B$ has the form
					\begin{equation}\label{eq:3221case1Bcase1}
						bpd_1d_2
					\end{equation}
					for some~$b\in B_1\cup B_2$ and~$d_1,d_2\in D$. Since by~\eqref{eq:3221case1}, $p\in T_3\subseteq A_3$, by orthogonality,~$b\not\in A_3$ and thus by~\eqref{eq:def:A4form},~$b\not\in R_3$. 
					Combining~\eqref{eq:3221case1A} with~\eqref{eq:3221case1Bcase1},  
					since~$(R_3s)\cap V(\cs_\cB(p))=\emptyset$,
					for each~$A\in\cs_\cA(s)$ to intersect with every~$B\in\cs_\cB(p)$, either~$z_A=p$ or~$z_A\in \cap_{T\in \partial_2(\cs_\cB(p))\cap \binom{D}{2}}T$, while the latter is forbidden by~\eqref{eq:int3221nonempty}. Then~$z_A=p$ for every~$A\in\cs_\cA(s)$, which implies that~$\cs_\cA(s)\subseteq \cs_\cA(p)$ and~\refL{lemma:star} implies the equality holds. But~$A_1=R_1pq\in\cs_\cA(p)$ does not contain~$s$, a contradiction.

					\item For case~\eqref{eq:3221case2}, for every~$\cB$-edge~$B\in\cs_\cB(s)$, since~$s\in T_4$ and~$s\not\in T_1\cup T_2\cup T_3$, by~\eqref{eq:BcapW3221} and~\eqref{eq:def:A4form}, for~$B$ to meet with~$A_1,A_2,A_3$, the 3-set~$B\cap (B_1\cup B_2)$ intersects with each of~$R_1,R_2,R_3$ at one vertex. Furthermore, for~$i\in\{1,2,3\}$, 
					\begin{equation}\label{eq:3221case2B}
						V(\cs_\cB(s))\cap R_i=R_i.
					\end{equation}
					Otherwise, say~$V(\cs_\cB(s))\cap R_i=\{u_i\}$. Then~$\cs_\cB(s)\subseteq \cs_\cB(u_i)$ and~\refL{lemma:star} implies that the equality holds. But one of the edges~$B_1,B_2$ contains~$u_i$ but not~$s$, a contradiction. Then for every~$A\in\cs_\cA(s)$, by~\eqref{eq:3221case2B} and orthogonality, the two vertices of~$A\cap(B_1\cup B_2)$ must be~$R_4$. Therefore every~$A\in\cs_\cA(s)$ has the form
					\begin{equation}\label{eq:3221case2A}
						R_4sz
					\end{equation}
					for some~$z\in W\setminus \{s\}=V\setminus (B_1\cup B_2\cup\{s\})$.
					
					By~\eqref{eq:onlytypeofB3221}, for every~$B\in\cs_\cB(r)$,~$B$ has the form
					\begin{equation}\label{eq:3221case2Bcase1}
						b_1b_2rd_3
					\end{equation}
					for some~$b_1,b_2\in B_1\cup B_2$ and~$d_3\in D$. Since by~\eqref{eq:3221case2}, $r\in T_3\subseteq A_3$ and~$r\in T_4\subseteq A_4$, by orthogonality,~$b_1,b_2\not\in A_3\cup A_4$ and thus by~\eqref{eq:def:A4form},~$b_1,b_2\not\in R_3\cup R_4$. Therefore~$b_1,b_2\in R_1\cup R_2$.  
					Then take an arbitrary~$\cA$-edge~$A\in\cs_\cA(s)$ of the form~$R_4sz$ as~\eqref{eq:3221case2A}, to satisfy the orthogonality between this edge and all the~$\cB$-edges in~$\cs_\cB(r)$ of the form~$b_1b_2rd_3$ as~\eqref{eq:3221case2Bcase1}, since~$(R_4s)\cap (b_1b_2rd_3)=\emptyset$, then either~$z=r$ or for every~$B\in\cs_\cB(r)$,~$z=d_3\in D$. If the latter occurs, then~$\cs_\cB(r)\subseteq \cs_\cB(z)$ for~$z\in D$, a contradiction to~\refProp{prop:dnotcomparable}. 
					For the former one, since the choice of~$A\in\cs_\cA(s)$ is arbitrary,~$z=r$ implies that~$\cs_\cA(s)\subseteq\cs_\cA(r)$ and~\refL{lemma:star} implies that the equality holds. But for~$A_3\in\cA$, $r\in A_3$ and~$s\not\in A_3$, a contradiction.
				\end{enumerate}

				\item  For the case~$(3,3,1,1)$ in~\eqref{eq:distributionofaw}, we may assume that for the four vertices~$p,q,r,s$,
				\[ a_p=a_q=3\quad \text{and}\quad a_r=a_s=1.  \]
				By~\eqref{eq:sumaw} in~\refProp{prop:propertyofaw}, for any~$B\in \cB$,
				\[ 3\cdot \mathbf{1}_{\{p\in B \}}+3\cdot \mathbf{1}_{ \{q\in B \}  } +\mathbf{1}_{\{r\in B \}   }+\mathbf{1}_{ \{s\in B\}  }=|B\cap W|\le 3. \]
				Therefore for every~$B\in \cB$ with~$B\cap W\neq \emptyset$, the~$B\cap W$ has the form
				\begin{equation}\label{eq:Bform3311}
					pd_1d_2, \text{ \quad or \quad} qd_3d_4,\text{\quad or \quad $\{r,s\}$,\quad or \quad $\{r\}$,} \text{\quad  or \quad $\{s\}$}
				\end{equation}
				for some~$d_1,d_2,d_3,d_4\in D$ with~$d_1\neq d_2$ and~$d_3\neq d_4$.
				On the other hand, by~\eqref{eq:def:aw} and~\eqref{eq:def:A4form}, we may assume that~$p\not\in T_4$. Therefore~$T_4=rs$ or~$qs$ ($qr$ is also possible, which becomes $qs$ upon exchanging~$r,s$). Thus there are the following two cases:
				\begin{align}
					T_1=pq,\quad T_2=pq,\quad T_3=pq,\quad T_4=rs,\label{eq:case3311case1}\\
					\text{or } T_1=pq,\quad T_2=pq,\quad T_3=pr,\quad T_4=qs.\label{eq:case3311case2}
				\end{align}
				\begin{enumerate}[(i)]
					\item 
					For the case~\eqref{eq:case3311case1}, 
					since~$rs=T_4\subseteq A_4$, by orthogonality, in~\eqref{eq:Bform3311}, $rs$ cannot occur. Thus for every~$B\in \cB$ with~$B\cap W\neq \emptyset$, the~$B\cap W$ has the form
					\begin{equation}\label{eq:Bform3311case1}
						pd_1d_2, \text{\quad or \quad} qd_3d_4,\text{\quad or \quad $\{r\}$,} \text{\quad  or \quad $\{s\}$}
					\end{equation}
					for some~$d_1,d_2,d_3,d_4\in D$ with~$d_1\neq d_2$ and~$d_3\neq d_4$.
					Then for any~$B\in\cs_\cB(r)$, 
					since by~\eqref{eq:case3311case1},~$r$ is already in~$T_4\subseteq A_4$, we have~$B\cap (B_1\cup B_2)\subseteq R_1\cup R_2\cup R_3$, and by orthogonality, to intersect  with~$A_1,A_2,A_3$,~$B$ must intersect with each of the disjoint sets~$R_1,R_2,R_3$ at one vertex. Furthermore, for each~$i\in [3]$,
					\[  V(\cs_\cB(r))\cap R_i=R_i.  \]
					Otherwise, $\cs_\cB(r)\subseteq \cs_\cB(u_i)$ for some~$u_i\in R_i$ and~\refL{lemma:star} implies that the equality holds. But one of~$B_1,B_2$ contains only~$u_i$ and not~$r$, a contradiction. Therefore for any~$A\in\cs_\cA(r)$, since~$|A\cap (B_1\cup B_2)|=2$, by orthogonality to~$\cs_\cB(r)$, we have
					\[A\cap (B_1\cup B_2)=R_4. \]
					Therefore every~$A\in\cs_\cA(r)$ has the form
					\begin{equation}\label{eq:csArformcase1}
						R_4rz
					\end{equation}
					with~$z\in W\setminus\{r\}$.
					By~\eqref{eq:Bform3311case1}, every~$B\in\cs_\cB(s)$ has the form
					\[ b_1b_2b_3s  \]
					with~$b_1,b_2,b_3\in B_1\cup B_2$.
					For such a~$\cB$-edge to intersect with~$A_1,A_2,A_3$ each at once, we have~$b_1b_2b_3\subseteq R_1\cup R_2\cup R_3$, which is disjoint from~$R_4$. Therefore for such a~$\cB$-edge to intersect with every~$\cA$-edge in~$\cs_\cA(r)$, by~\eqref{eq:csArformcase1} and $(R_4r)\cap(b_1b_2b_3s)=\emptyset$, we have
					\[ z=s, \]
					which implies that $\cs_\cA(r)\subseteq \cs_\cA(s)$. Then~\refL{lemma:star} implies that the equality holds. So by~\eqref{eq:csArformcase1} the only~$\cA$-edge containing~$r$ or~$s$ is~$R_4rs$. Assume~$B_1=u_1u_2u_3u_4$ and~$B_2=v_1v_2v_3v_4$ and~$R_i=u_iv_i$ for~$i\in [4]$. It follows that
					\[ \cs_\cA(r)\subseteq \cs_\cA(u_4) \quad\text{and}\quad \cs_\cA(s)\subseteq \cs_\cA(v_4).  \]
					Then by~\refC{cor:xysub},
					$(B_1\setminus\{u_4\})\cup \{r\}$ and~$(B_2\setminus\{v_4\})\cup \{s\}$ are in~$\cB$ and they are disjoint. Furthermore, for any~$B\in\cs_\cB(p)$, by~\eqref{eq:Bform3311case1},~$B=b_1pd_1d_2$ for~$b_1\in B_1\cup B_2=\cup_{i=1}^4R_i$ and~$d_1,d_2\in D=W\setminus\{p,q,r,s \}$. By orthogonality, since~$p$ is already in~$A_1\cap A_2\cap A_3$, then~$b_1\not\in \cup_{i=1}^3R_i\subseteq \cup_{i=1}^3A_i$, therefore~$b_1\in R_4$. It follows that any~$B\in\cs_\cB(p)$ is disjoint with $(B_1\setminus\{u_4\})\cup \{r\}$ and~$(B_2\setminus\{v_4\})\cup \{s\}$, a contradiction to~$\nu(\cB)=2$.

					\item For the case~\eqref{eq:case3311case2}, given the disjoint~$\cB$-edges~$B_1=u_1u_2u_3u_4$ and~$B_2=v_1v_2v_3v_4$, assume that there are no representative 4-tuples of~$\cA$ of the type~$(3,3,2),(3,2,2,1)$ or~$(2,2,2,2)$, the cases of which are already excluded in the above arguments.

					For every~$B\in\cs_\cB(p)$, by~\eqref{eq:Bform3311},~$|B\cap(B_1\cup B_2)|=1$ and let~$b_{p,B}$ be the vertex. Since~$p\in A_1\cap A_2\cap A_3$ by~\eqref{eq:case3311case2}, by orthogonality,~$b_{p,B}\not\in R_1\cup R_2\cup R_3$ and thus~$b_{p,B}\in R_4$.
					Furthermore,
					\begin{equation}\label{eq:AcscBp3311}
						V(\cs_\cB(p))\cap R_4=R_4.  
					\end{equation}
					Otherwise, without loss of generality, say the intersection is~$\{u_4\}$. Then~$\cs_\cB(p)\subseteq \cs_\cB(u_4)$ and~\refL{lemma:star} implies that the equality holds. But~$B_1\in \cs_\cB(u_4)$ and~$p\not\in B_1$, a contradiction.
					By orthogonality, it implies that
					\begin{equation}\label{eq:csApavoidsR4}
						V(\cs_\cA(p))\cap R_4=\emptyset.
					\end{equation}
					By symmetry, similarly we have
					\begin{equation}\label{eq:csAqavoidsR4}
						V(\cs_\cB(q))\cap R_3=R_3 \quad \text{and}\quad   V(\cs_\cA(q))\cap R_3=\emptyset.
					\end{equation}

					For every~$d\in D$ and every~$B\in\cs_\cB(d)$, by~\eqref{eq:Bform3311}, $B\cap \{p,q,r,s\}\subseteq \{p,q\}$. Furthermore, by~\refProp{prop:dnotcomparable}, for every~$d\in D$,
					\begin{equation}\label{eq:cscBd3311case2}
						V(\cs_\cB(d))\cap\{p,q\}=\{p,q\},
					\end{equation}
					and by~\eqref{eq:Bform3311}, for every~$B\in\cs_\cB(d)$,~$|B\cap (B_1\cup B_2)|=1$ and denote the vertex by~$b_{d,B}$. Since such~$B$ either contains~$p$ or~$q$, and by~\eqref{eq:case3311case2}~$p\in A_1\cap A_2\cap A_3$ and~$q\in A_1\cap A_2\cap A_4$, by orthogonality, if~$p\in B$, then~$b_{d,B}\in R_4$; if~$q\in B$, then $b_{d,B}\in R_3$.

					Take an arbitrary~$d\in D$ and~$A_d\in\cs_\cA(d)$. Let~$R_{d,A_d}=A_d\cap(B_1\cup B_2)$, which is of size two. By~\refProp{prop:extendtopm}, there exists a representative 4-tuple~$\cA_{4*}$ of~$\cA$ that contains~$A_d$. Furthermore, the intersections of the four~$\cA$-edges with~$B_1\cup B_2$ form a perfect matching~$M$ extending~$R_{d,A_d}$.

					\begin{claim}
						$M$ cannot contain both~$R_3$ and~$R_4$.
					\end{claim}
					\begin{proof}[Proof of the claim]
						Otherwise a representative containing~$A_d, R_3pr,R_4qs$ (and another~$\cA$-edge whose intersection with~$B_1\cup B_2$ is the remaining pair of~$M$) covers $B_1\cup B_2\cup\{p,q,r,s,d\}$, a set of 13, a contradiction to the assumption of the negation of~\eqref{eq:unionTige5}.
					\end{proof}

					\begin{claim}
						$M$ cannot contain exactly one of~$R_3$ and~$R_4$.
					\end{claim}
					\begin{proof}
						Suppose not, without loss of generality, we may assume~$M$ contains exactly one, say~$R_3$. Then we can check the distribution of~$a_w(\cA_{4*})$ for~$w\in W$, which should satisfy the rule around~\eqref{eq:distributionofaw},
						and see which vertex~$w$ could have $a$-value 3. 
						
						First,~$a_p(\cA_{4*})\neq 3$, because if there were three~$\cA$-edges in the new representative containing~$p$, then by~\eqref{eq:csApavoidsR4} their intersections with~$B_1\cup B_2$ should be a perfect matching on~$(B_1\cup B_2)\setminus R_4$. Thus the other~$\cA$-edge in the representative should have~$R_4$ as its intersection with~$B_1\cup B_2$, a contradiction to~$R_4\not\in M$.

						$a_r(\cA_{4*})\neq 3$: because by~\eqref{eq:Bform3311}, for every~$B\in\cs_\cB(r)$, $|B\cap W|\le 2$. If $a_r(\cA_{4*})=3$, then by~\eqref{eq:sumaw} in~\refProp{prop:propertyofaw} such~$B$ should have~$|B\cap W|\ge 3$, a contradiction.
						
						Similarly,~$a_s(\cA_{4*})\neq 3$.

						For every~$d\in D$,~$a_d(\cA_{4*})\neq 3$: if for some~$d_0\in D$,~$a_{d_0}(\cA_{4*})=3$, by the arguments around~\eqref{eq:cscBd3311case2}, there exist~$\cB$-edges~$B_{d_0,p}\in\cs_\cB(d_0)$ containing~$p$ and~$B_{d_0,q}\in\cs_\cB(d_0)$ containing~$q$. And by~\eqref{eq:Bform3311},~$B_{d_0,p}\cap (B_1\cup B_2)=\{b_{d_0,p}\}$ has size 1, and by~$A_i\perp B_{d_0,p}$ and~$p\in A_i$ for~$i\in [3]$, we have $b_{d_0,p}\in R_4$.
						Similarly,~$B_{d_0,q}\cap (B_1\cup B_2)=\{b_{d_0,q}\}$ with $b_{d_0,q}\in R_3$.
						
						Then for every~$A\in\cs_\cA(d_0)$, by orthogonality~$A\cap (B_1\cup B_2)$ has size 2.
						Suppose~$a_{d_0}(\cA_{4*})=3$ and assume without loss of generality that~$d_0\in A_{i*}$ for~$A_{i*}\in\cA_{4*}$ and~$i\in [3]$. By~$A_{i*}\perp B_{d_0,p}$ and~$A_{i*}\perp B_{d_0,q}$ for~$i\in [3]$, $\cup_{i\in [3]}(A_{i*}\cap (B_1\cup B_2))=(B_1\cup B_2)\setminus\{b_{d_0,p}, b_{d_0,q}\}$, which by the perfect matching condition forces that~$b_{d_0,p}b_{d_0,q}\in M$. But since $b_{d_0,p}\in R_4$ and~$b_{d_0,q}\in R_3$, it contradicts~$R_3\in M$.
						Therefore the number of~$w\in W$ with~$a_w(\cA_{4*})=3$ is at most 1 (for~$w=q$), a contradiction to the assumption that the distribution of the non-zero~$a$-values of~$\cA_{4*}$ can only be~$(3,3,1,1)$.
					\end{proof}

					Now we have shown that 
					\[M\cap\{R_3,R_4\}=\emptyset,\]
					and by the assumption that the distribution of the non-zero~$a$-values of~$\cA_{4*}$ can only be~$(3,3,1,1)$, let~$x,y$ be two distinct vertices in~$W$ satisfying~$a_x(\cA_{4*})=a_y(\cA_{4*})=3$.
					Then
					\[ p\not\in\{x,y\}\quad \text{and}\quad q\not\in\{x,y\}. \]
					To see this, if there were three edges~$A_{i*}$ (for~$i\in [3]$) in~$\cA_{4*}$ containing~$p$, then by orthogonality and~\eqref{eq:AcscBp3311}, $R_i(\cA_{4*})\cap R_4=\emptyset$ for~$i\in [3]$. It forces~$R_4\in M$ of~$\cA_{4*}$, a contradiction to the above conclusion. Similarly, by~\eqref{eq:csAqavoidsR4},~$q\not\in\{x,y\}$.
					Next we observe that
					\[  r\not\in \{x,y\} \quad \text{and}\quad s\not\in\{x,y\}.  \]
					Suppose not, say~$r\in \{x,y\}$. By~\eqref{eq:sumaw} in~\refProp{prop:propertyofaw}, for every~$B\in \cs_\cB(r)$,~$|B\cap W|\ge a_r(\cA_{4*})=3$, which contradicts~\eqref{eq:Bform3311}.
					Therefore
					\[x,y\in D. \]
					Then by the argument below~\eqref{eq:cscBd3311case2}, there exist~$B_{x,p}\in\cs_\cB(x)$ containing~$x$ and~$p$ and a vertex~$b_{x,p}\in R_4$, $B_{x,q}\in\cs_\cB(x)$ containing~$x$ and~$q$ and a vertex~$b_{x,q}\in R_3$,~$B_{y,p}\in\cs_\cB(y)$ containing~$y$ and~$p$ and a vertex~$b_{y,p}\in R_4$, and $B_{y,q}\in\cs_\cB(y)$ containing~$y$ and~$q$ and a vertex~$b_{y,q}\in R_3$.

					For the three~$\cA$-edges~$A_{i*}$ in~$\cA_{4*}$ containing~$x$, by orthogonality, they do not contain~$b_{x,p}$ nor~$b_{x,q}$. The perfect matching condition then forces~$b_{x,p}b_{x,q}\in M$. Similarly~$b_{y,p}b_{y,q}\in M$.
					Let~$T_{x},T_y\subseteq W$ satisfy that
					\[  b_{x,p}b_{x,q}T_x,  b_{y,p}b_{y,q}T_y\in\cA_{4*}.\]
					If~$b_{x,p}b_{x,q}\neq b_{y,p}b_{y,q}$, then they are disjoint as they are in the perfect matching~$M$. Furthermore,
					\begin{equation}\label{eq:bxpbxqbypbyq}
						b_{x,p}b_{x,q}b_{y,p}b_{y,q}=R_3\cup R_4.
					\end{equation}
					Therefore by~\eqref{eq:case3311case2} and the above argument, the four~$\cA$-edges
					\begin{equation}\label{eq:newrep}
						R_1pq, \quad R_2pq, \quad  b_{x,p}b_{x,q}T_x, \quad b_{y,p}b_{y,q}T_y 
					\end{equation}
					also form a representative 4-tuple of~$\cA$. By~\eqref{eq:csApavoidsR4},~\eqref{eq:csAqavoidsR4},~\eqref{eq:bxpbxqbypbyq}, and orthogonality, it follows that
					\[ (T_x\cup T_y)\cap \{p,q\}=\emptyset. \]
					(For example, say~$p\in T_x$, then $\{p,b_{x,p}\}\subseteq (b_{x,p}b_{x,q}T_x)\cap B_{x,p}$, a contradiction to the orthogonality.) 
					
					Since we assume that each representative 4-tuple of~$\cA$ has at most 12 vertices, it follows that~$T_x=T_y$. But the distribution of non-zero~$a$-value of the representative~\eqref{eq:newrep} is (2,2,2,2), a case that has been excluded.
					
					Thus~$b_{x,p}b_{x,q}=b_{y,p}b_{y,q}$. It follows that for three~$R_{i*}\in M\setminus\{b_{x,p}b_{x,q} \}$,~$R_{i*}xy\in\cA_{4*}$, and then~$b_{x,p}b_{x,q}x'y'$ is the other edge in~$\cA_{4*}$ and by~$a_x(\cA_{4*})=a_y(\cA_{4*})=3$,~$\{x,y\}\cap \{x',y'\}=\emptyset$. It is then reduced to the case~\eqref{eq:case3311case1}, which we have excluded.
				\end{enumerate}
			\end{enumerate}
			Therefore we prove that there exists a representative 4-tuple of~$\cA$ having at least 13 vertices, so~$\Gamma_\cA\ge 13$.
		\end{proof}
		
		Therefore in the following we may assume that $\Gamma_\cA=13$ and there exists a representative 4-tuple~$\cA_4$ of~$\cA$ (with respect to the disjoint~$\cB$-edges~$B_1$ and~$B_2$) attaining this, i.e.,~$|V(\cA_4)|=13$. By~\eqref{eq:def:aw} and a similar argument as~\eqref{eq:GammaA14}, it follows that
		\begin{equation*}
			\sum_{v\in V(\cA_4)}(a_v-1)=16-13=3.
		\end{equation*}
		$(\partial_2\cA_4)[B_1\cup B_2]$ is a perfect matching, which means that each vertex~$v$ in~$B_1\cup B_2$ has~$a_v=1$. And by~\eqref{eq:sumaw} in~\refProp{prop:propertyofaw}, each~$w\in W$ has~$a_w\le 3$ by the constraint~$\nu(\cB)=2$. The distribution of the vertices in~$V(\cA_4)$ with~$a$-value greater than 1 is either $(3,2)$ or~$(2,2,2)$. Then we may assume that the four~$\cA$-edges~$A_1,\dots, A_4$ in~$\cA_4$ have the following forms.
		\begin{align}
			xyP,\quad xyQ,\quad xR,\quad S,\label{eq:32case1}\\
			xP,\quad xQ,\quad xyR,\quad yS,\label{eq:32case2}\\
			xzP,\quad xzQ,\quad yR,\quad yS, \label{eq:222case1}\\
			xP,\quad xzQ,\quad yzR,\quad yS,\label{eq:222case2}\\
			xyP,\quad xzQ,\quad yzR,\quad S,\label{eq:222case3}
		\end{align}
		where in each case~$P,Q,R,S\subseteq V\setminus D$ are disjoint and the sizes are determined.
		The rule to get such forms is that when~$a_x=3$ and~$a_y=2$, we put down~$x$ first and then put down~$y$. Similarly for the case~$a_x=a_y=a_z=2$.
		
		By orthogonality between~$A_i$ and~$B_j$ for~$i\in [4]$ and~$j\in [2]$, and on~$B_1\cup B_2$,~$A_i$'s form a perfect matching, in the following for~$j\in [2]$, we always assume that
		\begin{equation*}
			B_j = p_jq_jr_js_j,
		\end{equation*}
		where~$p_j\in P, q_j\in Q,r_j\in R,s_j\in S$. (Since~$B_1$ is disjoint from~$B_2$, these eight vertices are distinct.)
		
		We shall exclude all the possibilities in~\eqref{eq:32case1}--\eqref{eq:222case3}.
		
		\begin{proposition}\label{prop:32case1}
			Case~\eqref{eq:32case1} cannot occur.
		\end{proposition}
		\begin{proof}
			Suppose not. In~\eqref{eq:32case1}, since~$xy\subseteq A_1$, by orthogonality there does not exist a~$\cB$-edge containing both~$x$ and~$y$.
			For any~$B\in\cB$, since~$B\perp A_i$ for~$i\in [4]$, 
			\begin{equation}\label{eq:Bform32case1}
				\begin{split}
					&\text{if $B$ contains neither~$x$ nor~$y$, then $B$ has the form~$pqrs$ for some~$p\in P$,~$q\in Q$,~$r\in R$,~$s\in S$;}\\
					&\text{if $B\in\cs_\cB(x)$, then~$B$ has the form~$xsd_1d_2$ for some~$s\in S$,~$d_1,d_2\in D$;}\\
					&\text{if~$B\in \cs_\cB(y)$, then~$B$ has the form~$yrsd_3$ for some~$r\in R, s\in S,d_3\in D$.}
				\end{split}
			\end{equation}
			Thus for each~$d\in D$ and~$B\in\cs_\cB(d)$, either~$x\in B$ or~$y\in B$. By~\refProp{prop:dnotcomparable},
			\begin{equation}\label{eq:csBd32case1}
				V(\cs_\cB(d))\cap\{x,y\}=\{x,y\}.
			\end{equation}
			Then by orthogonality, it implies that for each~$A\in\cs_\cA(d)$,
			\begin{equation}\label{eq:xynotinA32case1}
				x,y\not\in A.
			\end{equation}
			Furthermore, for any such~$A$,~$|A\cap D|\le 2$ as by orthogonality and~$D\subseteq V\setminus (B_1\cup B_2)$,~$|A\cap (B_1\cup B_2)|=2$, and the equality cannot hold. Otherwise, say~$d_1\neq d$ is also in~$A$. Then 
			$$A=dd_1b_1b_2$$
			with~$b_1,b_2\in B_1\cup B_2$.
			Note that
			\[ A_*=xyb_1b_2 \]
			is a cover of~$\cB$: for every~$\cB$-edge, if it contains a vertex~$d\in D$, then it contains either~$x$ or~$y$ by~\eqref{eq:Bform32case1}; if it does not, then it is covered by the~$b_1b_2$ part of~$A$, which is then also covered by~$A_*$. Thus by the loom property,
			$A_*\in C_4(\cB)=\cA$. By~\refProp{prop:|V|ge16}, $|D|\ge 16-|V(\cA_4)|=16-13=3$. Take~$d_*\in D\setminus\{d,d_1\}$ and by~\eqref{eq:csBd32case1} we can take~$B_{d_*}\in\cs_\cB(d_*)$ with~$y\in B_{d_*}$. By~$A_*\perp B_{d_*}$,~$b_1,b_2\not\in B_{d_*}$, and by~\eqref{eq:Bform32case1}, $B_{d_*}\cap D=\{d_*\}$ so~$d,d_1\not\in B_{d_*}$. Therefore the~$\cA$-edge~$dd_1 b_1b_2$ does not intersect with~$B_{d_*}$, a contradiction.
			
			Therefore for every~$d\in D$ and~$A\in\cs_\cA(d)$,
			\[  |A\cap D|=1.\]
			By~\eqref{eq:Bform32case1}, take~$B_x\in\cs_\cB(x)$ with~$B_x=xsd_1d_2$. By~\eqref{eq:32case1}, since~$B_x\perp A_4$, we have
			\[s\in A_4.\] 
			By~\refProp{prop:|V|ge16}, we can take~$d_3\in D\setminus\{d_1,d_2\}$, and then take an arbitrary~$A_{d_3}\in\cs_\cA(d_3)$. By~\eqref{eq:xynotinA32case1},~$x\not\in A_{d_3}$. For~$A_{d_3}$ to intersect with~$B_x=xsd_1d_2$, since~$x,d_1,d_2\not\in A_{d_3}$, we have~$s\in A_{d_3}$. It follows that
			\[ \cs_\cA(d_3)\subseteq \cs_\cA(s) \]
			and \refL{lemma:star} implies that the equality holds. But~$s\in A_4$ and by~\eqref{eq:32case1},~$d_3\not\in A_4$, a contradiction.
		\end{proof}
		
		\begin{proposition}
			Case~\eqref{eq:32case2} cannot occur.
		\end{proposition}
		\begin{proof}
			The proof is similar to that of excluding~\eqref{eq:32case1}. Suppose not. In~\eqref{eq:32case2}, since~$xy\subseteq A_3$, by orthogonality, there does not exist a~$\cB$-edge containing both~$x$ and~$y$.                                                                                    
			For any~$B\in\cB$, since~$B\perp A_i$ for~$i\in [4]$, 
			\begin{equation}\label{eq:Bform32case2}
				\begin{split}
					&\text{if $B$ contains neither~$x$ nor~$y$, then $B$ has the form~$pqrs$ for some~$p\in P$,~$q\in Q$,~$r\in R$,~$s\in S$;}\\
					&\text{if $B\in\cs_\cB(x)$, then~$B$ has the form~$xsd_1d_2$ for some~$s\in S$,~$d_1,d_2\in D$;}\\
					&\text{if~$B\in \cs_\cB(y)$, then~$B$ has the form~$ypqd_3$ for some~$p\in P, q\in Q,d_3\in D$.}
				\end{split}
			\end{equation}
			Thus for each~$d\in D$ and~$B\in\cs_\cB(d)$, either~$x\in B$ or~$y\in B$. By~\refProp{prop:dnotcomparable},
			\begin{equation}\label{eq:csBd32case2}
				V(\cs_\cB(d))\cap\{x,y\}=\{x,y\}.
			\end{equation}
			Then by orthogonality, it implies that for each~$A\in\cs_\cA(d)$,
			\begin{equation}\label{eq:xynotinA32case2}
				x,y\not\in A.
			\end{equation}
			Furthermore, for any such~$A$,~$|A\cap D|\le 2$ as~$|A\cap (B_1\cup B_2)|=2$, and the equality cannot hold. Otherwise, say~$d_1\neq d$ is also in~$A$. Then
			$$A=dd_1b_1b_2$$ 
			with~$b_1,b_2\in B_1\cup B_2$.
			Note that
			\[ A_*=xyb_1b_2 \]
			is a cover of~$\cB$: for every~$\cB$-edge, if it contains a vertex~$d\in D$, then it contains either~$x$ or~$y$ by~\eqref{eq:Bform32case2}; if it does not, then it is covered by the~$b_1b_2$ part of~$A$, which is then also covered by~$A_*$. Thus by the loom property,
			$A_*\in C_4(\cB)=\cA$. By~\refProp{prop:|V|ge16}, $|D|\ge 16-13=3$. Take~$d_*\in D\setminus\{d,d_1\}$ and by~\eqref{eq:csBd32case2} we can take~$B_{d_*}\in\cs_\cB(d_*)$ with~$y\in B_{d_*}$. By~$A_*\perp B_{d_*}$,~$b_1,b_2\not\in B_{d_*}$, and by~\eqref{eq:Bform32case2}, $B_{d_*}\cap D=\{d_*\}$ so~$d,d_1\not\in B_{d_*}$. Therefore the~$\cA$-edge~$dd_1 b_1b_2$ does not intersect with~$B_{d_*}$, a contradiction.
			
			Therefore for every~$d\in D$ and~$A\in\cs_\cA(d)$,
			\[  |A\cap D|=1.\]
			By~\eqref{eq:Bform32case2}, take~$B_x\in\cs_\cB(x)$ with~$B_x=xsd_1d_2$. By~\eqref{eq:32case2}, since~$B_x\perp A_4$, we have
			\[s\in A_4.\] 
			By~\refProp{prop:|V|ge16}, we can take~$d_3\in D\setminus\{d_1,d_2\}$, and then take an arbitrary~$A_{d_3}\in\cs_\cA(d_3)$. By~\eqref{eq:xynotinA32case2},~$x\not\in A_{d_3}$. For~$A_{d_3}$ to intersect with~$B_x=xsd_1d_2$, since~$x,d_1,d_2\not\in A_{d_3}$, we have~$s\in A_{d_3}$. It follows that
			\[ \cs_\cA(d_3)\subseteq \cs_\cA(s) \]
			and \refL{lemma:star} implies that the equality holds. But~$s\in A_4$ and by~\eqref{eq:32case2},~$d_3\not\in A_4$, a contradiction.
		\end{proof}

		\begin{proposition}
			Case~\eqref{eq:222case1} cannot occur.
		\end{proposition}
		\begin{proof}
			Suppose not.
			In~\eqref{eq:222case1}, since~$xz\subseteq A_1$, by orthogonality, there does not exist a~$\cB$-edge containing both~$x$ and~$z$. 
			For any~$B\in \cB$, since~$B\perp A_i$ for~$i\in [4]$, 
			\begin{equation*}
				\begin{split}
					&\text{if~$B$ contains neither~$x$ nor~$z$, then~$B$ has the form~$pqrs$ or~$pqyd$;}\\
					&\text{if~$B$ contains $x$, then~$B$ has the form $xyd_1d_2$ or~$xrsd_3$;}\\
					&\text{if~$B$ contains $z$, then~$B$ has the form $zyd_1d_2$ or~$zrsd_3$,   }\\
				\end{split}
			\end{equation*}
			where in each case, it holds for some~$p\in P,q\in Q,r\in R,s\in S$, and $d,d_1,d_2,d_3\in D$.
			While~$xyd_1d_2$ and~$zyd_1d_2$ cannot occur, as~$\nu(\cB)=2$ and they are disjoint from~$B_1,B_2\in \cB$. Therefore
			in~\eqref{eq:222case1}, for~$B\in \cB$, 
			\begin{equation}\label{eq:Bform222case1}
				\begin{split}
					&\text{if~$B$ contains neither~$x$ nor~$z$, then~$B$ has the form~$pqrs$ or~$pqyd$;}\\
					&\text{if~$B$ contains $x$, then~$B$ has the form~$xrsd$;}\\
					&\text{if~$B$ contains $z$, then~$B$ has the form~$zrsd$,  }\\
				\end{split}
			\end{equation}
			where in each case, it holds for some~$p\in P,q\in Q,r\in R,s\in S,d\in D$.

			\begin{claim}\label{claim:AcapDcupPQ}
				For every~$A\in\cA$,
				\begin{equation}\label{eq:AcapDcupP}
					|A\cap (D\cup P)|\le 2
				\end{equation}
				and
				\begin{equation}\label{eq:AcapDcupQ}
					|A\cap (D\cup Q)|\le 2.
				\end{equation}
			\end{claim}
			\begin{proof}[Proof of the claim]
				Note that~$D\cup P=V\setminus (A_2\cup A_3\cup A_4)$, and for every~$A\in \cA$,
				\[  |A\cup (\cup_{2\le i\le 4}A_i)|=|A\cap (V\setminus \cup_{2\le i\le 4}A_i)|+|\cup_{2\le i\le 4}A_i|=|A\cap (D\cup P)|+|\cup_{2\le i\le 4}A_i|, \]
				which is at most~$\Gamma_\cA=|A_1\cup(\cup_{2\le i\le 4}A_i)|=|A_1\cap(D\cup P)|+|\cup_{2\le i\le 4}A_i|=|P|+|\cup_{2\le i\le 4}A_i|$, 
				therefore
				\begin{equation*}
					|A\cap (D\cup P)|\le |P|=2.
				\end{equation*}
				Similarly, for every~$A\in\cA$, since~$|A\cup A_1\cup A_3\cup A_4|\le |\cup_{1\le i\le 4}A_i|$, therefore 
				\begin{equation*}
					|A\cap (D\cup Q)|\le |Q|= 2.
				\end{equation*}
			\end{proof}

			\begin{claim}\label{claim:Adavoidsxyz}
				For every~$d\in D$, there exists~$A_d\in\cs_\cA(d)$ such that
				\begin{equation}\label{eq:Aavoidsxyz222case1}
					A_d\cap \{x,y,z\}=\emptyset.
				\end{equation}
			\end{claim}
			\begin{proof}[Proof of the claim]
				For every~$d\in D$, since~$\cs_\cB(d)\neq \emptyset$, by~\eqref{eq:Bform222case1}, all the~$\cB$-edges containing~$d$ also contain~$x,y,$ or~$z$. Therefore~$|V(\cs_\cB(d))\cap \{x,y,z\}|\ge 1$.    By~\refProp{prop:dnotcomparable}, the size of the intersection cannot be one, therefore~$|V(\cs_\cB(d))\cap \{x,y,z\}|\ge 2$.
				If the intersection has size three, then we are done by the orthogonality between~$\cs_\cB(d)$ and~$\cs_\cA(d)$. If the size of the intersection is two, let~$w\in \{x,y,z\}$ be the vertex that is not in the intersection. Suppose for every~$A\in\cs_\cA(d)$,~$A\cap \{x,y,z\}\neq \emptyset$, then by~$\cs_\cB(d)\perp \cs_\cA(d)$, we have~$\cs_\cA(d)\subseteq \cs_\cA(w)$ and~\refL{lemma:star} implies that the equality holds. But one of the $\cA$-edges in the representative~$\cA_4$ (see~\eqref{eq:222case1}) contains~$w$ and does not contain~$d$, a contradiction.
			\end{proof}

			\begin{claim}
				For each~$d\in D$ and~$A\in\cs_\cA(d)$, 
				\begin{equation}\label{eq:AdcapPcupQ}
					|A\cap (P\cup Q)|\le 1.
				\end{equation}
			\end{claim}
			\begin{proof}[Proof of the claim]
				By~\eqref{eq:AcapDcupP} and~\eqref{eq:AcapDcupQ}, for such~$A$, there exist at most one vertex of~$P$ and at most one vertex of~$Q$. Suppose~$A$ contains one of each. By~$A\perp B_1$ and~$A\perp B_2$, after relabelling the indices of~$B_1$ and~$B_2$ if necessary, we may assume that
				\[ d,p_1,q_2\in A. \]
				Then by orthogonality, 
				\begin{equation}\label{eq:apropertyofB322case1}
					\text{no $\mathcal B$-edge can contain both~$p_1,q_2$.}    
				\end{equation}
				Let
				\[C=xzp_2q_1. \]
				Note that~$C$ is a cover of~$\cB$: for any~$\cB$-edge containing neither~$x$ nor~$z$, by~\eqref{eq:Bform222case1}, it contains one vertex of~$P$ and one vertex of~$Q$, and then by~\eqref{eq:apropertyofB322case1}, it must be~$p_1q_1$, $p_2q_1$, or $p_2q_2$, which is covered by~$C$. Thus by the loom property,~$C\in C_4(\cB)=\cA$. Then by orthogonality, it follows that no~$\cB$-edge can contain both~$p_2,q_1$.
				Then by~\eqref{eq:Bform222case1},
				\[  \cs_\cB(p_2)=\cs_\cB(q_2), \]
				and then by~\refC{cor:xysub},~$(A\setminus\{q_2\})\cup\{p_2\}\in\cA$, which is an~$\cA$-edge containing~$d,p_1,p_2$, a contradiction to~\eqref{eq:AcapDcupP}.
			\end{proof}

			\begin{claim}\label{claim:222case1AcapDle1}
				For every~$A\in\cA$,
				\begin{equation*}
					|A\cap D|\le 1.
				\end{equation*}
			\end{claim}
			\begin{proof}[Proof of the claim]
				Suppose not. Assume~$A\in\cA$  satisfies that~$|A\cap D|\ge 2$ and by~\eqref{eq:AcapDcupP}, the equality holds. Let~$A\cap D=\{d_1,d_2\}$. Then by~\eqref{eq:AcapDcupP} and~\eqref{eq:AcapDcupQ},
				\[A\cap (P\cup Q)=\emptyset. \]
				By orthogonality, the other two vertices of~$A$ are in~$B_1\cup B_2$. So~$A\cap (\{y\}\cup P\cup Q)=\emptyset$. For~$A$ to intersect with every~$\cB$-edge in~$\cs_\cB(y)$ of the form~$pqyd$ by~\eqref{eq:Bform222case1}, it follows that~$V(\cs_\cB(y))\cap D\subseteq \{d_1,d_2\}$ and \refProp{prop:dnotcomparable} implies that the equality holds, i.e.,
				\begin{equation}\label{eq:starBycapDd1d2}
					V(\cs_\cB(y))\cap D=\{d_1,d_2\}. 
				\end{equation}
				By~\refProp{prop:|V|ge16},~$|D|\ge 3$ so there exists~$d_3\in D\setminus\{d_1,d_2\}$. Let~$A_{d_3}\in\cs_\cA(d_3)$ be the~$\cA$-edge guaranteed by~\refCl{claim:Adavoidsxyz}. In particular,~$y\not\in A_{d_3}$. If~$|A_{d_3}\cap D|\ge 2$, then by~\eqref{eq:AcapDcupP} and~\eqref{eq:AcapDcupQ}, $A_{d_3}\cap (P\cup Q)=\emptyset$. Then to intersect with~$\cB$-edges in~$\cs_\cB(y)$ of the form~$pqyd$, by~\eqref{eq:starBycapDd1d2},~$d_1,d_2\in A_{d_3}$. In addition to~$d_3\in A_{d_3}$, it forces~$|A_{d_3}\cap D|\ge 3$, a contradiction to~\eqref{eq:AcapDcupP}.
				So
				\[ A_{d_3}\cap D=\{d_3\}. \]
				Since~$y\not\in A_{d_3}$ by the construction, for~$A_{d_3}$ to intersect with the~$\cB$-edges in~$\cs_\cB(y)$ of the form~$pqyd$, by~\eqref{eq:starBycapDd1d2}, then one vertex of~$pq$ should be in~$A_{d_3}$.
				So~$|A_{d_3}\cap (P\cup Q)|=1$ as the constraint in~\eqref{eq:AdcapPcupQ} and let~$t$ be the vertex in the intersection. It follows that
				\[\cs_\cB(y)\subseteq \cs_\cB(t)\]
				and~\refL{lemma:star} implies that the equality holds. But one of the disjoint~$\cB$-edges~$B_1$ and~$B_2$ contains~$t$ but not~$y$, a contradiction.
			\end{proof}

			\begin{claim}
				We have
				\begin{equation}\label{eq:VcscBycapD}
					V(\cs_\cB(y))\cap D=D, 
				\end{equation}
				i.e.,
				for every~$d\in D$, there exists~$B_d\in \cs_\cB(d)$ such that~$y\in B_d$.
			\end{claim}
			\begin{proof}[Proof of the claim]
				Suppose there exists~$d_*\in D\setminus V(\cs_\cB(y))$. By~\eqref{eq:Aavoidsxyz222case1}, there exists~$A_{d_*}\in \cs_\cA(d_*)$ such that
				\[  A_{d_*}\cap\{x,y,z\}=\emptyset. \]
				By~\refCl{claim:222case1AcapDle1}, we have
				\[ A_{d_*}\cap D=\{d_*\}. \]
				Then for each~$B\in\cs_\cB(y)$, which has the form~$pqyd$ as~\eqref{eq:Bform222case1},~$B$ cannot intersect with~$A_{d_*}$ at~$d_*$ or~$y$, since $d_*\not\in V(\cs_\cB(y))$ and by the choice of~$A_{d_*}$,~$y\not\in A_{d_*}$. Thus to satisfy~$B\perp A_{d_*}$, by~\eqref{eq:AdcapPcupQ}, the intersection must be the vertex of~$A_{d_*}\cap (P\cup Q)$, and we denote this vertex by~$t$. It implies that
				\[ \cs_\cB(y)\subseteq \cs_\cB(t) \]
				and~\refL{lemma:star} implies that the equality holds. But~$t\in B_1\cup B_2$ and~$y$ is not, a contradiction.
			\end{proof}

			Therefore
			\[ V(\cs_\cB(y))\cap D=D,  \]
			which has size at least 3 by~\refProp{prop:|V|ge16}.
			Choose distinct~$d_1,d_2,d_3\in D$. For each~$i\in [3]$, take~$A_{d_i}\in\cs_\cA(d_i)$ as~\eqref{eq:Aavoidsxyz222case1} so that
			\[ A_{d_i}\cap \{x,y,z\}=\emptyset.  \]
			Furthermore, by~\refCl{claim:222case1AcapDle1}, we have
			\[ |A_{d_i}\cap D|=|\{d_i\}|=1. \]

			Then each~$A_{d_i}$ has exactly one vertex~$t_i\in P\cup Q$: at most one by~\eqref{eq:AdcapPcupQ}, and at least one because it has to intersect with the~$\cB$-edge of the form~$pqyd_j$ with~$j\neq i$ guaranteed by~\eqref{eq:VcscBycapD} and~\eqref{eq:Bform222case1}.
			
			By~\eqref{eq:VcscBycapD} and~\eqref{eq:Bform222case1}, there exists~$B_{d_i}\in\cs_\cB(d_i)$ such that~$y,d_i\in B_{d_i}$, which then does not contain~$t_i$ by orthogonality (since~$d_i\in A_{d_i}$).  For~$j\neq i$, since~$A_{d_j}$ does not contain~$d_i,y$, to intersect with~$B_{d_i}$ of the form~$pqyd_i$, the intersection must be one vertex in~$A_{d_j}\cap (P\cup Q)$, which is~$t_j$. Thus~$B_{d_i}$ contains~$t_j$ for~$j\neq i$. It implies that~$t_1,t_2,t_3\in P\cup Q$ are distinct. Thus two of them are both in~$P$ or both in~$Q$ and for some~$i_0\in [3]$,~$B_{d_{i_0}}$ contains both of them. It is a contradiction to the possible forms of~$\cB$-edges listed in~\eqref{eq:Bform222case1}.
		\end{proof}

		\begin{proposition}
			Case~\eqref{eq:222case2} cannot occur.
		\end{proposition}
		\begin{proof}
			Suppose not. We may assume that~$P=\{p_1,p_2,p_3\}$, $Q=\{q_1,q_2\}$,~$R=\{r_1,r_2\}$, and~$S=\{s_1,s_2,s_3\}$, and~$B_i=p_iq_ir_is_i$ for~$i\in [2]$.

			For any~$B\in\cB$, since~$B\perp A_i$ for~$i\in [4]$ in~\eqref{eq:222case2} and~$x,z\in A_2$ and~$y,z\in A_3$, by orthogonality
			\begin{equation}\label{eq:Bform222case2}
				\begin{split}
					&\text{if~$B$ contains none of~$x,y,z$, then~$B$ has the form~$pqrs$; }\\
					&\text{if~$B$ contains~$x$ (so not~$z$) but not~$y$, then~$B$ has the form $xdrs$;}\\
					&\text{if~$B$ contains~$y$ (so not~$z$) but not~$x$, then~$B$ has the form~$pqyd$;}\\
					&\text{if~$B$ contains~$z$ (so not~$x,y$), then~$B$ has the form~$pzsd$,}
				\end{split}
			\end{equation}
			where for each case, it holds for some~$p\in P,q\in Q, r\in R,s\in S, d\in D$.
			And the last possibility is that if~$B$ contains both~$x$ and~$y$, then~$B$ should have the form~$xyd_1d_2$ for some~$d_1,d_2\in D$. But this cannot happen because such~$B$ is disjoint from~$B_1$ and~$B_2$ and~$\nu(\cB)=2$.

			\begin{claim}\label{claim:Adavoidsxyz222case2}
				For every~$d\in D$, there exists~$A_d\in \cs_\cA(d)$ such that~$A_d\cap \{x,y,z\}=\emptyset$.
			\end{claim}
			\begin{proof}[Proof of the Claim]
				The proof is similar to that of~\refCl{claim:Adavoidsxyz}.
			\end{proof}
			
			\begin{claim}\label{claim:AcapDcupQR}
				For every~$A\in\cA$,
				\begin{equation*}
					|A\cap (D\cup Q)|\le 2 \quad \text{and}\quad |A\cap (D\cup R)|\le 2.
				\end{equation*}
			\end{claim}
			\begin{proof}[Proof of the claim]
				The proof is similar to that of~\refCl{claim:AcapDcupPQ}.
			\end{proof}
			
			\begin{claim}\label{eq:AcapD222case2}
				For every~$A\in\cA$,
				\[  |A\cap D|\le 1. \]
			\end{claim}
			\begin{proof}
				Suppose not and there exists~$A_*\in\cA$ with~$|A_*\cap D|\ge 2$. Then by~\refCl{claim:AcapDcupQR}, the equality holds. Since~$A_*\perp B_i$ for~$i\in [2]$, thus one of the other two vertices of~$A_*$ is in~$B_1$ and the other is in~$B_2$. Furthermore, by~\refCl{claim:AcapDcupQR},~$A_*\cap Q=A_*\cap R=\emptyset$. We cannot have that~$A_*\cap(B_1\cup B_2)$ is contained in $\{p_1,p_2\}$ or~$\{s_1,s_2\}$: if the former occurs, then~$A_*$, $A_2=xzQ$, and~$A_4=yS$ are disjoint~$\cA$-edges, a contradiction to~$\nu(\cA)=2$; if the latter occurs, then~$A_*$, $A_1=xP$, and~$A_3=yzR$ are disjoint~$\cA$-edges, a contradiction to~$\nu(\cA)=2$. Thus~$A_*$ has the form
				\begin{equation}\label{eq:A*form222case2}
					p_*s_*(A_*\cap D)
				\end{equation}
				for~$p_*\in \{p_1,p_2\}$ and~$s_*\in\{s_1,s_2\}$.
				Since one of~$\{p_*,s_*\}$ should be in~$B_1$ and the other should be in~$B_2$ by orthogonality, without loss of generality, after relabelling~$B_1$ and~$B_2$, we may assume that~$p_*=p_1$ and~$s_*=s_2$.

				Since~$|D|\ge 3$ by~\refProp{prop:|V|ge16}, we can take~$d_*\in D\setminus (A_*\cap D)$. It follows that 
				\begin{equation}\label{eq:Ad*avoidsp*s*}
					\text{for every~$A\in \cs_\cA(d_*)$,\; $A\cap\{p_*,s_*\}=\emptyset$.}
				\end{equation}
				Otherwise, suppose some $A\in\cs_\cA(d_*)$ contains~$p_*$, then by orthogonality every~$B\in\cs_\cB(d_*)$ does not contain~$p_*$. Then for these~$\cB$-edges to intersect with~$A_*$, since each of such~$\cB$-edges contains only one vertex in~$D$ by~\eqref{eq:Bform222case2}, we have each of such~$\cB$-edges must contain~$s_*=s_2$. So~$\cs_\cB(d_*)\subseteq \cs_\cB(s_2)$ and \refL{lemma:star} implies that the equality holds. While~$s_2\in B_2$ but~$d_*\not\in B_2$, a contradiction. Similarly if some~$A\in\cs_\cA(d_*)$ contains~$s_*$, then~$\cs_\cB(d_*)\subseteq\cs_\cB(p_*)$, which also leads to a contradiction.
				
				Then for~$d_*$, we can take~$A_{d_*}\in\cs_\cA(d_*)$ satisfying that
				\begin{equation}\label{eq:Ad*avoidsxyz222case2}
					A_{d_*}\cap \{x,y,z\}=\emptyset,
				\end{equation}
				the existence of which is guaranteed by~\refCl{claim:Adavoidsxyz222case2}. Furthermore, by~\eqref{eq:Ad*avoidsp*s*},
				\begin{equation}\label{eq:Ad*avoidsp*s*2}
					A_{d_*}\cap \{p_*,s_* \}=\emptyset.
				\end{equation}
				If $|A_{d_*}\cap D|\ge 2$, similarly as the above argument for~$A_*$, we have~$A_{d_*}=p_2s_1(A_{d_*}\cap D)$. But then
				\[  |A_*\cup A_{d_*}\cup A_2\cup A_3|\ge |(A_*\cap D)\cup\{p_1,s_2 \}\cup \{d_*\}\cup \{p_2,s_1\} \cup \{x,y,z\}\cup Q\cup R  |=14, \]
				a contradiction to~$\Gamma_\cA =13$.
				Therefore
				\begin{equation}\label{eq:Ad*capDsize1222case2}
					A_{d_*}\cap D=\{d_*\}. 
				\end{equation}
				Then by~\eqref{eq:A*form222case2},~\eqref{eq:Ad*avoidsp*s*2}, and~\eqref{eq:Ad*capDsize1222case2}, it follows that~$A_*$ and~$A_{d_*}$ are disjoint. Since~$\nu(\cA)=2$ and~$A_*$ is disjoint from~$A_2$ and~$A_3$, then~$A_{d_*}\cap A_2\neq\emptyset$ and~$A_{d_*}\cap A_3\neq \emptyset$. By~\eqref{eq:Ad*avoidsxyz222case2}, there exist~$q_{d_*}\in Q$ and~$r_{d_*}\in R$ that are contained in~$A_{d_*}$. The fourth vertex of~$A_{d_*}$ is not in~$B_1\cup B_2=\{p_1,p_2\}\cup Q\cup R\cup \{s_1,s_2\}$  by orthogonality and the fact that~$A_{d_*}$ already contains two vertices of~$Q\cup R\subseteq B_1\cup B_2$.~$A_{d_*}$ does not contain any vertex of~$\{x,y,z\}$ by~\eqref{eq:Ad*avoidsxyz222case2} or any other vertex of~$D$ other than~$d_*$ by~\eqref{eq:Ad*capDsize1222case2}, therefore the fourth vertex, denoted by~$t_{d_*}$, can only be in~$\{p_3,s_3\}$.
				
				If~$t_{d_*}=p_3$, then
				\[  |A_*\cup A_{d_*}\cup A_2\cup A_4|=| (A_*\cap D)\cup\{p_1\}\cup \{d_*, r_{d_*}, p_3\}\cup \{x,y,z\}\cup Q\cup S    | =14. \]
				If~$t_{d_*}=s_3$, then
				\[ |A_*\cup A_{d_*}\cup A_1\cup A_3|=| (A_*\cap D)\cup\{s_2\}\cup \{d_*, q_{d_*}, s_3\}\cup \{x,y,z\}\cup P\cup R    | =14.   \]
				Both contradict~$\Gamma_\cA=13$. This completes the proof of the claim.
			\end{proof}

			For every~$d\in D$ and every~$A\in\cs_\cA(d)$ with~$A\cap \{x,y,z\}=\emptyset$, by~\refCl{eq:AcapD222case2},~$A\cap D=\{d\}$ and by orthogonality $|A\cap (B_1\cup B_2)|=2$. Thus the fourth vertex of~$A$ is in~$V\setminus (D\cup B_1\cup B_2\cup  \{x,y,z\})=\{p_3,s_3\}$.
			Therefore for every~$d\in D$ and~$A\in\cs_\cA(d)$ with $A\cap \{x,y,z\}=\emptyset$,~$A$ has the form
			\begin{equation}\label{eq:AcscAdform222case2}
				dtH_A,
			\end{equation}
			where~$|H_A\cap B_1|=|H_A\cap B_2|=1$ and~$t\in\{p_3,s_3\}$.

			\begin{claim}\label{claim:p3ds3dnonempty}
				There exist a~$\cB$-edge containing both~$p_3$ and a vertex of~$D$, and a~$\cB$-edge containing both~$s_3$ and a vertex of~$D$.
			\end{claim}
			\begin{proof}[Proof of the claim]
				For the first part, suppose not. Then by~\eqref{eq:Bform222case2},~$p_1p_2 R$ is a cover of~$\cB$, which is then an~$\cA$-edge. But~$p_1p_2R, A_2=xzQ,A_4=yS$ are three disjoint~$\cA$-edges, a contradiction to~$\nu(\cA)=2$.
				
				For the second part, suppose not. Then similarly, by~\eqref{eq:Bform222case2},~$s_1s_2Q$ is a cover of~$\cB$, which is then an~$\cA$-edge and disjoint with~$A_1,A_3$, a contradiction to~$\nu(\cA)=2$.
			\end{proof}

			For every~$B_{p_3,D}\in \cB$ containing~$p_3$ and a vertex~$d_{p_3}$ of~$D$ and every~$B_{s_3,D}\in \cB$ containing~$s_3$ and a vertex~$d_{s_3}$ of~$D$, $$d_{p_3}\neq d_{s_3},$$ 
			otherwise by~\eqref{eq:AcscAdform222case2} an~$\cA$-edge containing this~$D$-vertex would intersect with~$B_{p_3,D}$ or~$B_{s_3,D}$ twice, a contradiction to the orthogonality.
			
			Furthermore,
			\[  B_{p_3,D}\cap \{x,y,z\} = B_{s_3,D}\cap \{x,y,z\}, \]
			which by~\eqref{eq:Bform222case2}, the intersection is~$\{z\}$. Otherwise~$B_{p_3,D}\cup B_{s_3,D}\cup B_1\cup B_2$ contains~$P\cup Q\cup R\cup S\cup \{d_{p_3}, d_{s_3} \}$ and two vertices in~$(B_{p_3,D}\cap \{x,y,z\}) \cup  (B_{s_3,D}\cap \{x,y,z\})$, which are 14 vertices, a contradiction to~$\Gamma_\cB \le 13$.
			
			It implies that every~$\cB$-edge that contains a vertex of~$D$ and a vertex of~$\{p_3,s_3\}$  also contains~$z$. Therefore by~\eqref{eq:Bform222case2}, it follows that for every~$B\in\cB$,
			\begin{equation}\label{eq:Bform222case2new}
				\begin{split}
					&\text{if $B$ contains $x$, then~$B$ has the form~$xdrs$ for some~$r\in R, s\in\{s_1,s_2\}, d\in D$;}\\
					&\text{if $B$ contains $y$, then~$B$ has the form~$pqyd$ for some~$p\in\{p_1,p_2\}, q\in Q, d\in D$.}
				\end{split}
			\end{equation}
			
			We fix a~$\cB$-edge~$B_{s_3}$ containing~$s_3$ and a vertex~$d_{s_3}\in D$, which is possible by \refCl{claim:p3ds3dnonempty}, and by above argument and~\eqref{eq:Bform222case2},~$B_{s_3}$ has the form
			\begin{equation}\label{eq:Bs3form}
				B_{s_3}=p_{s_3}d_{s_3}zs_3
			\end{equation}
			for some~$p_{s_3}\in P$.
			
			By~\refCl{claim:Adavoidsxyz222case2}, there exists~$A_{d_{s_3}}\in\cs_\cA(d_{s_3})$ with~$A_{d_{s_3}}\cap\{x,y,z\}=\emptyset$, and by~$A_{d_{s_3}}\perp B_{s_3}$, we have~$s_3\not\in A_{d_{s_3}}$. Therefore by~\eqref{eq:AcscAdform222case2},~$A_{d_{s_3}}$ has the form
			\begin{equation}\label{eq:Ads3form}
				A_{d_{s_3}}= d_{s_3} p_3 H_{A_{d_{s_3}}},
			\end{equation}
			where $|H_{A_{d_{s_3}}}\cap B_1|=|H_{A_{d_{s_3}}}\cap B_2|=1$.
			
			There exists~$A_{d_{s_3}*}\in\cs_\cA(d_{s_3})$ not containing~$p_3$, otherwise~$\cs_\cA(d_{s_3})\subseteq\cs_\cA(p_3)$ and~\refL{lemma:star} implies that the equality holds, which contradicts~$p_3\in A_1=xP$ but~$d_{s_3}\not\in A_1$.
			Since~$A_{d_{s_3}*}\perp B_{s_3}$, by~\eqref{eq:Bs3form}, it follows that~$z,s_3\not\in A_{d_{s_3}*}$. Since by orthogonality, $|A_{d_{s_3}*}\cap (B_1\cup B_2)|=2$, by~\refCl{eq:AcapD222case2} the fourth vertex of~$A_{d_{s_3}*}$ can only be in~$V\setminus (D\cup P\cup Q\cup R\cup S\cup\{z\})=\{x,y\}$.
			We can write this fourth vertex as~$w_{d_{s_3}}$ and let~$w'_{d_{s_3}}$ be the vertex in~$\{x,y\}\setminus\{w_{d_{s_3}} \}$. Let
			\[  T_x=R\cup \{s_1,s_2\} \quad \text{and}\quad T_y=\{p_1,p_2\}\cup Q. \]
			Note that~$T_x$ and~$T_y$ are disjoint.
			
			For every~$B\in\cs_\cB(w_{d_{s_3}})$, 
			by~$B\perp A_{d_{s_3}*}$ and~$d_{s_3}, w_{d_{s_3}}\in A_{d_{s_3}*}$, we have~$d_{s_3}\not\in B$; since \(w_{d_{s_3}}\in\{x,y\}\),~\eqref{eq:Bform222case2new} gives \(p_3\notin B\). Then since~$B\perp A_{d_{s_3}}$ and~$A_{d_{s_3}}=d_{s_3}p_3 H_{A_{d_{s_3}}}$ as~\eqref{eq:Ads3form}, the intersection of~$B$ and~$A_{d_{s_3}}$ is in~$H_{A_{d_{s_3}}}\subseteq B_1\cup B_2$. On the other hand, by~\eqref{eq:Bform222case2new}, the two vertices of~$B\cap (B_1\cup B_2)$ are in~$T_{w_{d_{s_3}}}$. Therefore the intersection of~$B$ and~$A_{d_{s_3}}$ is in~$T_{w_{d_{s_3}}}\cap H_{A_{d_{s_3}}}$. If $T_{w_{d_{s_3}}}\cap H_{A_{d_{s_3}}}$ had only one vertex~$b$, then $\cs_\cB(w_{d_{s_3}})\subseteq\cs_\cB(b)$ and~\refL{lemma:star} implies the equality holds, which contradicts the fact that one of~$B_1,B_2$ contains~$b$ but not~$w_{d_{s_3}}$.
			Therefore 
			\begin{equation}\label{eq:HAdsubTw}
				H_{A_{d_{s_3}}}\subseteq T_{w_{d_{s_3}}}.
			\end{equation}
			On the other hand, there exists~$B_{w'}\in \cs_\cB(w'_{d_{s_3}})$ not containing~$d_{s_3}$, otherwise~$\cs_\cB(w'_{d_{s_3}})\subseteq \cs_\cB(d_{s_3})$ and \refL{lemma:star} implies that the equality holds, which contradicts~$B_{s_3}=p_{s_3}d_{s_3}zs_3$ as~\eqref{eq:Bs3form} contains~$d_{s_3}$ but not~$w'_{d_{s_3}}$.
			This~$B_{w'}$ does not contain~$p_3$ by~\eqref{eq:Bform222case2new}, and has two vertices in~$T_{w'_{d_{s_3}}}$, which is disjoint with~$T_{w_{d_{s_3}}}$. But then this~$B_{w'}$ is disjoint with
			\[ A_{d_{s_3}}= d_{s_3}p_3 H_{A_{d_{s_3}}}  \]
			by~\eqref{eq:Ads3form} and~\eqref{eq:HAdsubTw}, a contradiction to the orthogonality.
		\end{proof}

		\begin{proposition}\label{prop:222case3}
			Case~\eqref{eq:222case3} cannot occur.
		\end{proposition}
		\begin{proof}
			Suppose not. Then for each~$B\in \cB$, since every two vertices of~$x,y,z$ are in some~$A_i$ for~$i\in [3]$, then by orthogonality,~$B$ cannot contain two of them. Therefore by~$B\perp A_i$ for each~$i\in [4]$
			\begin{equation}\label{eq:Bform222case3}
				\begin{split}
					&\text{if $B$ contains none of~$x,y,z$, then~$B$ has the form~$pqrs$;}\\
					&\text{if $B$ contains $x$, then~$B$ has the form~$xrsd$;}\\
					&\text{if $B$ contains $y$, then~$B$ has the form~$yqsd$;}\\
					&\text{if $B$ contains $z$, then~$B$ has the form~$zpsd$;}
				\end{split}
			\end{equation}
			where in each case, it holds for some~$p\in P,q\in Q,r\in R, s\in S, d\in D$. Write~$S=\{s_1,s_2,s_3,s_4\}$.

			\begin{claim}\label{claim:AcapDcupC}
				For every $A\in\cA$, for each~$C\in \{P,Q,R\}$,
				\[   |A\cap (D\cup C)|\le 2. \]
			\end{claim}
			\begin{proof}[Proof of the claim]
				The proof is similar to that of~\refCl{claim:AcapDcupPQ}.
			\end{proof}

			\begin{claim}\label{claim:Adavoidsxyz222case3}
				For every~$d\in D$, there exists~$A_d\in\cs_\cA(d)$ such that
				\[ A_d\cap \{x,y,z\}=\emptyset. \]
			\end{claim}
			\begin{proof}[Proof of the claim]
				The proof is similar to that of~\refCl{claim:Adavoidsxyz}.
			\end{proof}

			\begin{claim}\label{claim:AcapDle1222case3}
				For every~$A\in\cA$,~$|A\cap D|\le 1$.
			\end{claim}
			\begin{proof}[Proof of the claim]
				Suppose there exists~$A_*\in\cA$ such that~$|A_*\cap D|\ge 2$. By~\refCl{claim:AcapDcupC}, the equality holds and the other two vertices are in~$S$ to satisfy~$|A_*\cap B_1|=|A_*\cap B_2|=1$. Therefore
				\[ A_*=d_1d_2s_1s_2 \]
				for some distinct~$d_1,d_2\in D$. By~\refProp{prop:|V|ge16},~$|D|\ge 3$ so there exists~$d_3\in D\setminus\{d_1,d_2\}$. By~\refCl{claim:Adavoidsxyz222case3}, there exists~$A_{d_3}\in\cs_\cA(d_3)$ satisfying~$A_{d_3}\cap\{x,y,z\}=\emptyset$.
				Take~$B_{d_3}\in\cs_\cB(d_3)$, since by~\eqref{eq:Bform222case3},~$d_3$ is the only~$D$-vertex in~$B_{d_3}$ and since~$B_{d_3}$ intersects with~$A_*=d_1d_2s_1s_2$, we have~$s_1$ or~$s_2$ is in~$B_{d_3}$. Then by~$A_{d_3}\perp B_{d_3}$, one of~$s_1$ and~$s_2$ is thus not in~$A_{d_3}$.
				Suppose~$|A_{d_3}\cap D|\ge 2$, then by a similar argument for~$A_*$ as above, both~$s_1,s_2$ are in~$A_{d_3}$, a contradiction.
				Therefore
				$$A_{d_3}\cap D=\{d_3\}.$$
				We claim that
				\[ A_{d_3}\cap \{s_1,s_2\}=\emptyset.  \]
				Suppose not. If~$s_1\in A_{d_3}$, then for every~$B\in\cs_\cB(d_3)$ to intersect with~$A_*=d_1d_2s_1s_2$, since~$B$ has only~$d_3$ as the~$D$-vertex by~\eqref{eq:Bform222case3} and since~$A_{d_3}\perp B$, then~$s_2\in B$. Thus $\cs_\cB(d_3)\subseteq\cs_\cB(s_2)$ and~\refL{lemma:star} implies that the equality holds. But~$s_2\in B_2$ and~$d_3\not\in B_2$, a contradiction.
				If~$s_2\in A_{d_3}$, then by symmetry, similarly~$\cs_\cB(d_3)\subseteq\cs_\cB(s_1)$, which also leads to a contradiction.
				
				Thus it follows that~$A_{d_3}$ is disjoint from~$A_*=d_1d_2s_1s_2$. Since~$A_1=xyP,A_2=xzQ,A_3=yzR$ are disjoint from~$A_*$ and~$\nu(\cA)=2$, these three~$\cA$-edges in~$\cA_4$ must intersect with~$A_{d_3}$, and there is one vertex in the intersections in each of~$P,Q,R$ (since~$A_{d_3}\cap \{x,y,z\}=\emptyset$). But by orthogonality,~$A_{d_3}$ has exactly two vertices in~$B_1\cup B_2\supseteq P\cup Q\cup R$, a contradiction.
			\end{proof}

			\begin{claim}\label{claim:nods1s2s3ords1s2s4}
				There does not exist an $\cA$-edge of the form~$ds_1s_2s_3$ or~$ds_1s_2s_4$ for some~$d\in D$.
			\end{claim}
			\begin{proof}[Proof of the Claim]
				Relabelling~$s_3$ and~$s_4$ if it is necessary, without loss of generality, we may assume that there exists~$A_0=d_0s_1s_2s_3\in\cA$ for some~$d_0\in D$. Then by~\eqref{eq:Bform222case3}, each~$B\in\cs_\cB(d_0)$ has some vertex in~$S$ and by~$B\perp A_0$, the vertex cannot be~$s_1,s_2,s_3$ as~$B$ already intersects with~$A_0$ at~$d_0$, so the vertex must be~$s_4$. Therefore~$\cs_\cB(d_0)\subseteq\cs_\cB(s_4)$ and~\refL{lemma:star} implies that the equality
				\begin{equation}\label{eq:cscBd0=cscBs4222case3}
					\cs_\cB(d_0)=\cs_\cB(s_4)
				\end{equation}
				holds.
				
				First, we claim that for every~$d_*\in D\setminus\{d_0\}$ and every~$A\in\cs_\cA(d_*)$,
				\[ s_4\not\in A. \]
				Suppose not and~$A_*$ is a counterexample. By~\refCl{claim:AcapDle1222case3},~$d_0\not\in A_*$. Then by~\eqref{eq:cscBd0=cscBs4222case3} and~\refC{cor:xysub},~$(A_*\setminus\{s_4\})\cup\{d_0\}\in\cA$ having two vertices~$d_*,d_0\in D$, which is contradictory to~\refCl{claim:AcapDle1222case3}.
				
				By~\refCl{claim:Adavoidsxyz222case3}, for every~$d_*\in D\setminus\{d_0\}$, there exists~$A_{d_*}\in\cs_\cA(d_*)$ such that~$A_{d_*}\cap \{x,y,z\}=\emptyset$. Since~$A_{d_*}\perp B_j$ for~$j\in [2]$,~$A_{d_*}$ has one vertex in~$B_1$ and one in~$B_2$. The fourth vertex of~$A_{d_*}$ is thus in~$V\setminus (B_1\cup B_2\cup D\cup\{x,y,z\})=\{s_3,s_4\}$, and by the above argument, it cannot be~$s_4$ and thus must be~$s_3$. So~$A_{d_*}$ has the form
				\[ d_*s_3H_{A_{d_*}}, \]
				where~$|H_{A_{d_*}}\cap B_j|=1$ for~$j\in [2]$.

				On the other hand, for every~$B\in\cs_\cB(d_0)$, by~\eqref{eq:Bform222case3},~$B\cap\{x,y,z\}\neq \emptyset$, and by~\refProp{prop:dnotcomparable},~$|V(\cs_\cB(d_0))\cap \{x,y,z\}|\ge 2$. Let~$c,c'\in\{x,y,z\}$ be two distinct vertices in this intersection, and let~$B_c,B_{c'}\in\cs_\cB(d_0)$ contain~$c,c'$, respectively. By~\eqref{eq:cscBd0=cscBs4222case3}, both of these~$\cB$-edges contain~$s_4$, so they have the form
				\[ B_c=d_0cs_4t \quad\text{and}\quad B_{c'}=d_0c's_4t'  \]
				for some~$t,t'\in P\cup Q\cup R$ by~\eqref{eq:Bform222case3}.
				Furthermore, since~$c\neq c'$, by~\eqref{eq:Bform222case3},~$t\neq t'$. For these two~$\cB$-edges to intersect with~$A_{d_*}=d_*s_3H_{A_{d_*}}$ for each~$d_*\in D\setminus\{d_0\}$, it follows that
				\[ H_{A_{d_*}}=\{t,t'\} \]
				for every~$d_*\in D\setminus\{d_0\}$.
				By~\refProp{prop:|V|ge16} so~$|D|\ge 3$, there exist two distinct~$d_*,d_{**}\in D\setminus\{d_0\}$ and two~$\cA$-edges of the form
				\[ A_{d_*}=d_*s_3tt' \quad \text{and}\quad A_{d_{**}}=d_{**}s_3tt'.   \]
				But then for any~$B\in\cs_\cB(d_*)$, by~$B\perp A_{d_*}$,~$B\cap \{  s_3,t,t' \}=\emptyset$. By~\eqref{eq:Bform222case3},~$B\cap D=\{d_*\}$, so~$d_{**}\not\in B$, which means that~$B\cap A_{d_{**}}=\emptyset$, a contradiction to the orthogonality.
			\end{proof}
			
			\begin{claim}\label{claim:Adform222case3}
				For every~$d\in D$, there exists~$A_d\in\cs_\cA(d)$ such that~$A_d\cap \{x,y,z\}=\emptyset$ and~$A_d$ is of the form
				\[  A_d=dtH_{A_d} \]
				for some~$t\in\{s_3,s_4\}$ and~$|H_{A_d}\cap B_j|=1$ for each~$j\in [2]$ and~$H_{A_d}\neq \{s_1,s_2\}$.
			\end{claim}
			\begin{proof}[Proof of the Claim]
				The proof follows from~\refCl{claim:Adavoidsxyz222case3}, \refCl{claim:AcapDle1222case3}, $A_d\perp B_j$ for $j\in [2]$, and~\refCl{claim:nods1s2s3ords1s2s4}.
			\end{proof}

			\begin{claim}\label{claim:aspeicialAdk}
				There exists~$d_k\in D$ and~$A_{d_k}\in\cs_\cA(d_k)$ such that~$A_{d_k}\cap\{x,y,z\}=\emptyset$ and~$A_{d_k}$ is of the form
				\[ A_{d_k}=d_ktH_{A_{d_k}} \]
				for some~$t\in\{s_3,s_4\}$ and $|H_{A_{d_k}}\cap B_j|=1$ for each~$j\in [2]$ and~$H_{A_{d_k}}\subseteq P\cup Q\cup R$.
			\end{claim}
			\begin{proof}[Proof of the claim]
				First we note that for distinct~$d,d'\in D$ and~$A_d\in\cs_\cA(d), A_{d'}\in\cs_\cA(d')$ guaranteed by~\refCl{claim:Adform222case3}, if~$A_d=dtH_{A_d}$ and~$A_{d'}=d'tH_{A_{d'}}$ have the same~$t\in \{s_3,s_4\}$, then $$H_{A_d}\cap H_{A_{d'}}=\emptyset:$$ 
				they are not the same, otherwise because every~$B\in\cs_\cB(d)$ does not intersect with~$tH_{A_d}$ and~$B\cap D=\{d\}$ by~\eqref{eq:Bform222case3}, then such~$B$ does not intersect with~$A_{d'} = d'tH_{A_d}$, a contradiction to the orthogonality; they do not intersect at exactly one vertex~$b$, otherwise for every~$B\in\cs_\cB(d)$, as~$d$ is already in~$B\cap A_d$, then~$(B\setminus\{d\})\cap (tH_{A_d})=\emptyset$. Then for~$B$ to intersect with~$A_{d'}$,~$B$ must contain the other vertex~$b'$ in~$H_{A_{d'}}\setminus\{b\}$. Therefore~$\cs_\cB(d)\subseteq \cs_\cB(b')$ and~\refL{lemma:star} implies that the equality holds, which contradicts the fact that the vertex~$b'$ is in~$B_1$ or~$B_2$, but~$d$ is not.
				
				By~\refProp{prop:|V|ge16},~$|D|\ge 3$ so there exist three distinct~$d_1,d_2,d_3\in D$ and we take~$A_{d_1},A_{d_2},A_{d_3}$ guaranteed by~\refCl{claim:Adform222case3}. Suppose, for a contradiction, that all of~$H_{A_{d_i}}$ for~$i\in [3]$ intersect with~$\{s_1,s_2\}$. Then these three~$\cA$-edges cannot all contain the same vertex in~$\{s_3,s_4\}$, since otherwise~$H_{A_{d_i}}$'s are disjoint, while~$|\{s_1,s_2\}|=2$. Then after relabelling the indices between~$s_3$ and~$s_4$, the indices between~$B_1$ and~$B_2$, or the indices in~$d_1,d_2,d_3$, without loss of generality, we may assume that~$A_{d_1}$ and~$A_{d_2}$ contain~$s_3$ and~$A_{d_3}$ contains~$s_4$, and~$A_{d_1}$ contains~$s_1$ and~$A_{d_2}$ contains~$s_2$. 
				By the assumption,~$A_{d_3}$ contains~$s_1$ or~$s_2$. If~$s_1\in A_{d_3}$, then it is disjoint from~$A_{d_2}$, because~$A_{d_3}=d_3s_4s_1b_2$ for some~$b_2\in B_2\setminus\{s_2\}$ and~$A_{d_2}=d_2s_3s_2b_1$ for some~$b_1\in B_1\setminus \{s_1\}$. Then~$A_{d_3},A_{d_2}$ are disjoint from one of~$A_1=xyP,A_2=xzQ,A_3=yzR$ since~$b_1,b_2$ are in at most two of~$P,Q,R$, a contradiction to~$\nu(\cA)=2$. If~$s_2\in A_{d_3}$, then it is disjoint from~$A_{d_1}$ and similarly we can get a contradiction to~$\nu(\cA)=2$.
				
				Therefore for some~$i\in [3]$, there exists~$A_{d_i}\in\cs_\cA(d_i)$ with~$A_{d_i}\cap\{x,y,z\}=\emptyset$ and~$H_{A_{d_i}}\subseteq P\cup Q\cup R$. Let~$d_k=d_i$ and it completes the proof.
			\end{proof}
			
			We take some~$A_{d_k}\in\cA$ guaranteed by~\refCl{claim:aspeicialAdk}. By~\refCl{claim:AcapDcupC},~$H_{A_{d_k}}$ intersects with two of~$P,Q,R$. By swapping the indices of~$B_1$ and~$B_2$ and swapping the indices of~$s_3$ and~$s_4$ if it is necessary (noting that the results in the proof of this proposition stay unchanged), we may assume that~$A_{d_k}$ is of one of the following forms:
			\begin{equation}\label{eq:Adkform}
				d_ks_3 p_1q_2,\quad d_ks_3p_1r_2,\quad d_ks_3q_1r_2.
			\end{equation}
			
			\begin{claim}\label{claim:Bwedge}
				For every~$w\in \{x,y,z\}$, there exist~$B\in\cs_\cB(w)$ and $d'\in D\setminus\{d_k\}$ such that~$d'\in B$.
			\end{claim}
			\begin{proof}[Proof of the Claim]
				Suppose it fails for some~$w\in \{x,y,z\}$. By~\eqref{eq:Bform222case3},~$\cs_\cB(w)\subseteq \cs_\cB(d_k)$ and \refL{lemma:star} implies that the equality holds. But by~\refProp{prop:dnotcomparable}, there exists~$B_0\in\cs_\cB(d_k)$ containing one of~$\{x,y,z\}\setminus\{w\}$, which by~\eqref{eq:Bform222case3} does not contain~$w$, a contradiction to $\cs_\cB(w)= \cs_\cB(d_k)$.
			\end{proof}

			In the following, we fix
			\[ w=w(A_{d_k})\in\{x,y,z\} \]
			depending on the form of~$A_{d_k}$ in~\eqref{eq:Adkform}: we take~$w$ to be~$x,y,z$ in the first, the second, and the third case of~\eqref{eq:Adkform}, respectively.
			
			Let~$B_{w,d'}$ be a~$\cB$-edge given by~\refCl{claim:Bwedge} for some~$d'\in D\setminus\{d_k\}$. By~\eqref{eq:Bform222case3},~$B_{w,d'}$ has the form~$wtsd'$, where by our choice of~$w$,~$t$ is from the one set of~$P,Q,R$ that~$A_{d_k}$ does not intersect with. To intersect with~$A_{d_k}$ as~\eqref{eq:Adkform}, we have~$s=s_3$ so that~$B_{w,d'}$ has the form
			\begin{equation}\label{eq:Bwform222case3}
				wts_3d',\quad \text{which is }\quad    xrs_3d',\quad  yqs_3d', \quad zps_3d'
			\end{equation}
			for some~$r\in R,q\in Q,p\in P$,
			in the first, the second, and the third case of~$A_{d_k}$ as~\eqref{eq:Adkform}, respectively.
			
			Let~$A_{d'}\in\cs_\cA(d')$ be the $\cA$-edge guaranteed by~\refCl{claim:Adform222case3}. Since~$A_{d'}\perp B_{w,d'}$, by~\eqref{eq:Bwform222case3},~$s_3\not\in A_{d'}$. Therefore~$A_{d'}$ has the form
			\begin{equation}\label{eq:Ad'form222case3}
				A_{d'}=d's_4H_{A_{d'}},
			\end{equation}
			where~$|H_{A_{d'}}\cap B_j|=1$ for each~$j\in [2]$ and by~\refCl{claim:Adform222case3},~$H_{A_{d'}}\neq\{s_1,s_2\}$.

			\begin{claim}\label{claim:Bs4BcapDnonempty}
				There exists~$B\in\cs_\cB(s_4)$ such that~$B\cap D\neq \emptyset$.
			\end{claim}
			\begin{proof}[Proof of the Claim]
				Suppose not. Then by~\eqref{eq:Bform222case3}, every~$B\in\cs_\cB(s_4)$ has the form
				\begin{equation}\label{eq:Bs4form222case3}
					pqrs_4
				\end{equation}
				for some~$p\in P,q\in Q, r\in R$.
				By~\eqref{eq:Ad'form222case3},~$H_{A_{d'}}\subseteq A_{d'}$ has at least one vertex~$v\in P\cup Q\cup R$ (since~$H_{A_{d'}}$ cannot be~$\{s_1,s_2\}$). Let~$v'$ be the other vertex than~$v$ in the set of~$P,Q,R$ where~$v$ is in (noting that~$|P|=|Q|=|R|=2$). Every~$B\in\cs_\cB(s_4)$ already intersects with~$A_{d'}$ at~$s_4$ so by orthogonality~$v\not\in B$. Therefore by~\eqref{eq:Bs4form222case3},~$v'\in B$, which means that $\cs_\cB(s_4)\subseteq\cs_\cB(v')$ and \refL{lemma:star} implies that the equality holds. But one of~$B_1,B_2$ contains~$v'$ but not~$s_4$, a contradiction.
			\end{proof}

			\begin{claim}\label{claim:xinBs3Bs4}
				It holds that
				\[ V(\cs_\cB(s_3))\cap D\neq\emptyset\quad\text{and}\quad V(\cs_\cB(s_4))\cap D\neq\emptyset.    \]
				For every~$B_{s_3}\in\cs_\cB(s_3)$ with~$B_{s_3}\cap D\neq \emptyset$ and for every~$B_{s_4}\in\cs_\cB(s_4)$ with~$B_{s_4}\cap D\neq\emptyset$,
				\[w\in B_{s_3} \quad\text{and}\quad w\in B_{s_4}. \]
			\end{claim}
			\begin{proof}[Proof of the Claim]
				The first part follows from the existence of~$\cB$-edges given by~\eqref{eq:Bwform222case3} and~\refCl{claim:Bs4BcapDnonempty}.
				
				For the second part,    for each such~$B_{s_3}$ containing~$d_3$ and~$B_{s_4}$ containing~$d_4$ with~$d_3,d_4\in D$, we have~$d_3\neq d_4$: otherwise for~$A_{d_3}=A_{d_4}\in \cA$ given by~\refCl{claim:Adform222case3}, by~$A_{d_3}\perp B_{s_3}$ and~$A_{d_4}\perp B_{s_4}$ and~$A_{d_3}=A_{d_4}$ already contains~$d_3=d_4$,~$A_{d_3}\cap\{s_3,s_4\}=\emptyset$, a contradiction to the form of~$A_{d_3}$ as~\refCl{claim:Adform222case3}.
				
				Furthermore, by~\eqref{eq:Bform222case3}, each of these two~$\cB$-edges intersects with~$\{x,y,z\}$ at one vertex and their intersections must be the same vertex, otherwise 
				$$|B_1\cup B_2\cup B_{s_3}\cup B_{s_4}|\ge |B_1\cup B_2 \cup (B_{s_3}\cap \{x,y,z\})\cup (B_{s_4}\cap\{x,y,z\})\cup \{s_3,d_3\}\cup\{s_4,d_4\} |=14,$$
				a contradiction to~$\Gamma_\cB\le 13$.
				Therefore by~\eqref{eq:Bwform222case3}, it follows that the common vertex is~$w$, which completes the proof.
			\end{proof}

			In particular, every~$B_{s_4}\in\cs_\cB(s_4)$ with~$B_{s_4}\cap D\neq\emptyset$ (the existence is guaranteed by the above claim) has the form $$wts_4d_{B_{s_4}}$$
			for some~$d_{B_{s_4}}\in D$ by~\eqref{eq:Bform222case3}, where~$t$ is in the set of~$P,Q,R$ that does not intersect with~$A_{d_k}$ by our choice of~$w$. To intersect with~$A_{d_k}$ as~\eqref{eq:Adkform}, we must have~$d_{B_{s_4}}=d_k$ so that
			\begin{equation}\label{eq:ads4Bedge}
				wts_4d_k\in\cB
			\end{equation}
			for some~$t$ as above.
			
			Note that there exists~$A_{d_k}^*\in \cs_\cA(d_k)$ such that~$s_3\not\in A_{d_k}^*$, otherwise $\cs_\cA(d_k)\subseteq \cs_\cA(s_3)$ and \refL{lemma:star} implies that the equality holds, but~$A_4=S$ contains~$s_3$ and does not contain~$d_k$, contradicting the equality.
			Then by orthogonality and~\eqref{eq:ads4Bedge},~$w,s_4\not\in A_{d_k}^*$, and~$s_3\not\in A_{d_k}^*$ by the construction. Besides~$d_k$ and the two vertices in~$A_{d_k}^*\cap (B_1\cup B_2)$, by~\refCl{claim:AcapDle1222case3}, the fourth vertex of~$A_{d_k}^*$ is thus in 
			$$V\setminus(B_1\cup B_2\cup D\cup\{w,s_3,s_4\})= \{x,y,z\}\setminus\{w\},$$ denoted by~$w_{d_k}$.

			For every~$w'\in\{x,y,z\}\setminus\{w\}$, if~$w_{d_k}=w'$, then by orthogonality, every~$B\in\cs_\cB(w')$ does not contain~$d_k$ (by~$w_{d_k}=w'\in A_{d_k}^*$,~$d_k\in A_{d_k}^*$, and~$A_{d_k}^*\perp B$) or~$s_3$ (otherwise by~\eqref{eq:Bform222case3}, $B\cap D\neq\emptyset$, and then by~\refCl{claim:xinBs3Bs4},~$w\in B$, a contradiction to~\eqref{eq:Bform222case3} that~$B$ has at most one vertex from~$\{x,y,z\}$). To intersect with~$A_{d_k}$ as~\eqref{eq:Adkform}, by~\eqref{eq:Bform222case3},~$B$ must and can only contain one fixed vertex, denoted by~$t$, in~$A_{d_k}\cap (B_1\cup B_2)$. Then~$\cs_\cB(w')\subseteq\cs_\cB(t)$ and \refL{lemma:star} implies that the equality holds. But one of~$B_1,B_2$ contains~$t$ and does not contain~$w'$, a contradiction.
		\end{proof}

	\end{itemize}
	
	\begin{proof}[Proof of~\refT{thm:structures44}]
		Parts~\eqref{eq:caseaaa},~\eqref{eq:casebbb}, and~\eqref{eq:caseccc} follow from~\refS{subsec:nu=4}, \refR{rmk:nuA=2nuB=4}, and~\refR{rmk:nuA=4nuB=2}, respectively. \refS{subsec:nu=3} and~\refS{subsec:nu=2} exclude all the other possibilities.
	\end{proof}

	\noindent{\bf AI Disclosure.} 
	This paper was written by the author, who takes full responsibility for its content.
	ChatGPT (OpenAI) was used for proofreading and
	for mathematical discussions. During these discussions, ChatGPT suggested the present proofs of~\refCl{claim:excludeEG=0}, \refL{lemma:nuA2nuB4thenGammaA14}, and \refProp{prop:GAge13}, which simplify the author's original arguments.

	\small
	\bibliographystyle{abbrv}

	\normalsize

\end{document}